\documentclass[10pt]{amsart}

\usepackage[T1]{fontenc}
\ifdefined\XeTeXversion
    \PassOptionsToPackage{no-math}{fontspec}
    \usepackage[CJKmath=true]{xeCJK}
    \defaultCJKfontfeatures{}
\else
    \usepackage[utf8]{inputenc}
\fi
\usepackage[english]{babel}
\usepackage{capt-of}

\usepackage{amsfonts}
\usepackage{amsmath}
\usepackage{amssymb}
\usepackage{amstext}
\usepackage{amsthm}

\usepackage{geometry}
\usepackage{fullpage}

\usepackage[shortlabels]{enumitem}
\usepackage{graphicx}
\usepackage{hyperref}
\usepackage{mathrsfs}
\usepackage{mathtools}

\usepackage{tikz}
\usepackage{tikz-cd}
\usetikzlibrary{arrows,backgrounds,chains,decorations.pathreplacing,patterns,shapes, calc, positioning}

\allowdisplaybreaks

\newtheorem{theorem}{Theorem}[section]
\newtheorem{lemma}[theorem]{Lemma}
\newtheorem{proposition}[theorem]{Proposition}
\newtheorem{corollary}[theorem]{Corollary}

\theoremstyle{definition}
\newtheorem{definition}[theorem]{Definition}
\newtheorem{example}[theorem]{Example}

\theoremstyle{remark}

\theoremstyle{plain}
\newtheorem{claim}{Claim}[theorem]

\title{A combinatorial formula for modified $(q,t)$-Kostka polynomials}

\author{Feng Gu}
\address{Center for Combinatorics, LPMC, Nankai University, Tianjin 300071, P. R. China}
\email{fgu@mail.nankai.edu.cn}
\thanks{}

\author{Peter L. Guo}
\address{Center for Combinatorics, LPMC, Nankai University, Tianjin 300071, P. R. China}
\email{lguo@nankai.edu.cn}
\thanks{Peter Guo is  supported by the National Natural Science Foundation of China (No. 12371329) and the Fundamental Research Funds for the Central Universities (No. 105-63263094).}

\author{Dun Qiu}
\address{Center for Combinatorics, LPMC, Nankai University, Tianjin 300071, P. R. China}
\email{qiudun@nankai.edu.cn}
\thanks{Dun Qiu is supported in part by the National Natural Science Foundation of China (No. 12671390),
the Natural Science Foundation of Tianjin (No. 24JCZDJC01390), and the Fundamental Research Funds for the Central Universities (No. 105-63263093).}

\author{Minhao Zhang}
\address{Center for Combinatorics, LPMC, Nankai University, Tianjin 300071, P. R. China}
\email{carpentercheungmath@gmail.com}
\thanks{}

\date{}



\begin{document}

\begin{abstract}
We give a combinatorial formula for the modified
$(q,t)$-Kostka polynomials $\widetilde K_{\lambda\mu}(q,t)$
as a sum over standard Young tableaux of shape $\lambda$.
To each such tableau $T$ we associate a set $D_\mu(T)$ of
descents in the Young diagram of $\mu$. The exponent of $q$
is obtained from the cocharge of $T$ by subtracting a weighted
sum over $D_\mu(T)$, and the exponent of $t$ is the major index
associated with $D_\mu(T)$.
As a consequence, we obtain a new proof of the Macdonald
positivity conjecture, first proved by Haiman.
\end{abstract}

\maketitle

\section{Introduction}

Let $\mu$ be a partition of $n$ and let $\widetilde H_\mu(X;q,t)$
be the \emph{modified Macdonald polynomial} in the normalization
of Garsia and Haiman \cite{GH}. The \emph{modified
$(q,t)$-Kostka polynomials} $\widetilde K_{\lambda\mu}(q,t)$
are defined by the Schur expansion
\begin{equation}\label{eq:schur-expansion}
    \widetilde H_\mu(X;q,t)
    =
    \sum_{\lambda\vdash n}
    \widetilde K_{\lambda\mu}(q,t)s_\lambda(X).
\end{equation}
For a symmetric function $F$, we write $[s_\lambda]F$ for
the coefficient of $s_\lambda(X)$ in its Schur expansion.
Macdonald \cite{Macdonald} conjectured that
$\widetilde K_{\lambda\mu}(q,t)\in\mathbb Z_{\geq0}[q,t]$.
The fact that they are
polynomials with integer coefficients was proved independently by
Garsia and Remmel \cite{GaRe}, Garsia and Tesler \cite{GT},
Kirillov and Noumi \cite{KN}, Knop \cite{Knop}, Lapointe and
Vinet \cite{LV} and Sahi \cite{Sahi}.
Garsia and Haiman \cite{GH93} constructed a family of bigraded
modules for the symmetric group $S_n$ and conjectured that their
Frobenius characteristics are the modified Macdonald polynomials,
which implies Macdonald's conjecture.
This conjecture was proved by Haiman \cite{Haiman} using the
geometry of the Hilbert scheme of points in the plane.
Gordon \cite{Gordon} gave another proof of Macdonald's
conjecture, based on the work of Ginzburg \cite{Ginzburg} on the
Harish-Chandra $\mathcal D$-module, and Bezrukavnikov and
Finkelberg \cite{BF} proved a generalization to wreath products.
Lapointe, Lascoux and Morse \cite{LLM} conjectured a refinement of
Macdonald's conjecture in terms of $k$-Schur functions; see
Blasiak, Morse, Pun and Summers \cite{BMPS}. The recent preprints
of Bai, Guo, Su and Xiong \cite{BGSX} and of Kato \cite{Kato} prove
this refinement when the $k$-Schur functions are defined through
Catalan functions.

It has been a long-standing problem in algebraic combinatorics
to give a combinatorial interpretation of
$\widetilde K_{\lambda\mu}(q,t)$.
Macdonald \cite{Macdonald} gave such an interpretation
when $\lambda$ is a hook, and Stembridge \cite{Stembridge}
gave an interpretation when $\mu$ is a hook.
For $q=0$, the formula of Lascoux and
Sch\"utzenberger \cite{LS} expresses
$\widetilde K_{\lambda\mu}(0,t)$ as a sum over the semistandard
Young tableaux of shape $\lambda$ and content $\mu$, by means of the
cocharge statistic. 
When $\mu$ has at most two rows or at most two columns,
Fishel \cite{Fishel} gave a formula in terms of rigged
configurations, and Lapointe and Morse \cite{LM} and
Zabrocki \cite{Zab1,Zab2} gave formulas in terms of
statistics on standard Young tableaux.
Haglund, Haiman and Loehr \cite{HHL} also gave
a formula for the case $\mu_1\le2$. Haglund \cite{Haglund04}
conjectured a formula for the case $\mu_1=3$, proved by
Blasiak \cite{Blasiak}. Roberts \cite{Roberts} found
a formula for the case $\mu_1\le3$ and $\mu_2\le2$.
Assaf \cite{Assaf18} later extended this formula to the case
$\mu_2\le2$. Lee, Oh and Rhoades \cite{LOR} and Pak and
Robichaux \cite{PR} also discuss this problem for general $\mu$.

A \emph{filling} of $\mu$ is an assignment of positive integers
to the boxes of its Young diagram. Given a weak composition
$\alpha=(\alpha_1,\ldots,\alpha_k)$ of $n$, we say that a
filling has \emph{content} $\alpha$ if it contains exactly
$\alpha_i$ copies of $i$ for each $i=1,\ldots,k$.
Denote the set of such fillings by $W_\alpha$.
We write $X^\alpha=x_1^{\alpha_1}\cdots x_k^{\alpha_k}$
and $[X^\alpha]F$ for the coefficient of $X^\alpha$ in $F$.

Haglund, Haiman and Loehr \cite{HHL} showed that
\begin{equation}\label{eq:HHL}
    \widetilde H_\mu(X;q,t)
    =
    \sum_{w:\mu\to\mathbb Z_{>0}}
    q^{\operatorname{inv}(w)}
    t^{\operatorname{maj}(w)}
    \prod_{u\in\mu}x_{w(u)}.
\end{equation}
Formula \eqref{eq:HHL} was conjectured by Haglund \cite{Haglund04}.

Our first result gives a similar expression for the
coefficient of $s_\lambda(X)$, for
every $\mu$.
We call a filling \emph{odd} if it satisfies the parity
condition in Definition~\ref{def:odd}.

\begin{theorem}\label{thm:main}
For any two partitions $\lambda,\mu$ of $n$, we have
\begin{equation}\label{eq:main}
    \widetilde K_{\lambda\mu}(q,t)
    =
    \sum_{\substack{
        w\in W_\lambda\\
        w\text{ is odd}
    }}
    q^{\operatorname{inv}(w)}
    t^{\operatorname{maj}(w)}.
\end{equation}
\end{theorem}

The parity condition is a variant of the one in the rule of
Lam \cite{Lam} for the structure constants of Schubert polynomials.
Since each term in \eqref{eq:main} is a monomial with coefficient
$1$, we obtain a new proof of the following theorem of
Haiman \cite{Haiman}, conjectured by Macdonald \cite{Macdonald}.

\begin{corollary}[Haiman]\label{cor:positivity}
For any two partitions $\lambda,\mu$ of $n$, we have
$\widetilde K_{\lambda\mu}(q,t)\in\mathbb Z_{\geq0}[q,t]$.
\end{corollary}

Our proof of Theorem~\ref{thm:main} starts from \eqref{eq:HHL},
which Haglund, Haiman and Loehr \cite{HHL} proved by combinatorial
means. We split the sum in \eqref{eq:HHL} by degree and descent set,
and we show that each part is the Frobenius characteristic of a
module over a semisimple Hecke algebra (Section~\ref{sec:hecke}).
We then prove that the Schur coefficients of each part count odd
fillings (Section~\ref{sec:odd-proof}). 
We use neither the geometry of Hilbert schemes nor Kazhdan--Lusztig
theory, which Grojnowski and Haiman \cite{GrH} used to prove the Schur
positivity of LLT and Macdonald polynomials.

For every $\mu$, the value $\widetilde K_{\lambda\mu}(1,1)$ is
the number of standard Young tableaux of shape $\lambda$; see
Macdonald \cite[Chapter~VI]{MacdonaldBook}. 
This suggests a formula
for $\widetilde K_{\lambda\mu}(q,t)$ as a sum over these tableaux of
monomials in $q$ and $t$, whose exponents are two statistics
depending on $\mu$. Lapointe and Morse \cite{LM} and
Zabrocki \cite{Zab1,Zab2} found formulas of this form when $\mu$ has
at most two rows or at most two columns.
For $\mu=(n)$ such a formula is
classical: $\widetilde K_{\lambda,(n)}(q,t)$ is the sum of
$q^{\operatorname{cocharge}(T)}$ over the standard Young tableaux
$T$ of shape $\lambda$, by a theorem of Lusztig and Stanley; see
Stanley \cite{Stanley}.

Our main result, Theorem~\ref{thm:tableau-formula}, reindexes
the sum in \eqref{eq:main} by the standard Young tableaux
of shape $\lambda$. The weight of the odd filling corresponding
to $T$ is determined by $\operatorname{cocharge}(T)$ and a
descent set $D_\mu(T)$.

We begin with some notation. Let
$\lambda=(\lambda_1,\ldots,\lambda_\ell)$ and
$\mu=(\mu_1,\ldots,\mu_r)$ be partitions of $n\ge1$.
Denote by $\lambda'$ the conjugate of $\lambda$ and write
$[m]=\{1,\ldots,m\}$, with $[0]=\emptyset$.

We use the French convention for Young diagrams, so that
the $i$-th row of $\mu$ from the bottom has $\mu_i$ boxes.
Let $u_1,\ldots,u_n$ be the boxes of $\mu$ in
\emph{reading order}, that is, from left to right in each
row, starting with the top row.
The \emph{reading word} of a filling $w$ is
$w_1w_2\cdots w_n$, where $w_i=w(u_i)$.
Since no conditions are imposed on the entries along rows
or columns, we may identify $W_\alpha$ with the set of
words of content $\alpha$.

We recall the definitions of the two statistics occurring
in \eqref{eq:HHL}.

\begin{definition}\label{def:maj}
For a box $u$ of $\mu$, the \emph{arm} $\operatorname{arm}(u)$
is the number of boxes to its right in the same row, and the
\emph{leg} $\operatorname{leg}(u)$ is the number of boxes
above it in the same column.

For $i\in[n-\mu_1]$, let $u_{r_i}$ be the box immediately
below $u_i$. The \emph{descent set} and the
\emph{weak descent set} of $w$ are given by
\begin{equation}\label{eq:descent-set}
    D(w)=\{i\in[n-\mu_1]:w_i>w_{r_i}\},\quad
    D^+(w)=\{i\in[n-\mu_1]:w_i\ge w_{r_i}\}.
\end{equation}
The \emph{major index} of $w$ is
\begin{equation}\label{eq:maj}
    \operatorname{maj}(w)
    =
    \sum_{i\in D(w)}
    \bigl(\operatorname{leg}(u_i)+1\bigr).
\end{equation}
\end{definition}

\begin{definition}\label{def:inv}
Two boxes $u_i,u_j$ with $i<j$ form an \emph{attacking pair}
if either
\begin{enumerate}[(1),leftmargin=*,itemsep=1pt]
    \item $u_i$ and $u_j$ lie in the same row, or
    \item $u_i$ lies in the row immediately above $u_j$
    and strictly to its right.
\end{enumerate}
An attacking pair $(u_i,u_j)$ is an \emph{inversion pair}
of $w$ if $w_i>w_j$. Let $I(w)$ denote the number of
inversion pairs of $w$. Define
\begin{equation}\label{eq:inv}
    \operatorname{inv}(w)
    =
    I(w)-\sum_{i\in D(w)}\operatorname{arm}(u_i).
\end{equation}
\end{definition}

\begin{definition}\label{def:degree}
The \emph{degree} of a filling $w$ of $\mu$ is defined by
\begin{equation}\label{eq:degree}
    d(w)=I(w)+\sum_{i\in D(w)}(n+1-r_i).
\end{equation}
For $D\subseteq[n-\mu_1]$, let
\begin{equation}\label{eq:degree-shifts}
    c_\mu(D)=\sum_{i\in D}
    \bigl(n+1-r_i+\operatorname{arm}(u_i)\bigr),
    \quad
    a_\mu(D)=\sum_{i\in D}
    \bigl(\operatorname{leg}(u_i)+1\bigr).
\end{equation}
\end{definition}

It will be convenient to let $r_i=n+1$ whenever $u_i$
belongs to the bottom row of $\mu$. In the reading order,
the boxes attacked by $u_i$ are then
$u_{i+1},\ldots,u_{r_i-1}$. Consequently,
\begin{equation}\label{eq:budget}
\begin{aligned}
    d(w)
    &=
    \sum_{i=1}^n
    \#\{j:i<j<r_i,\ w_i>w_j\}
    +\sum_{i\in D(w)}\#\{j:r_i\le j\le n\}\\
    &=
    \#\{(i,j):1\le i<j\le n,\
    w_i>w_{\min(j,r_i)}\}.
\end{aligned}
\end{equation}
In particular, $0\le d(w)\le\binom n2$. By
\eqref{eq:maj}--\eqref{eq:degree-shifts},
\begin{equation}\label{eq:degree-budget}
    \operatorname{inv}(w)=d(w)-c_\mu(D(w)),\quad
    \operatorname{maj}(w)=a_\mu(D(w)).
\end{equation}

A \emph{semistandard Young tableau} is a filling whose entries
increase weakly to the right along rows and strictly upwards
along columns. Denote by $\operatorname{SSYT}(\rho,\alpha)$
the set of semistandard Young tableaux of shape $\rho$ and
content $\alpha$. In particular,
$
    \operatorname{SYT}(\lambda)
    =
    \operatorname{SSYT}(\lambda,(1^n))
$
is the set of standard Young tableaux of shape $\lambda$.

For $T\in\operatorname{SYT}(\lambda)$, let
\[
    \operatorname{Des}(T)
    =
    \{i\in[n-1]:i+1\text{ lies in a higher row than }i\}.
\]
The cocharge statistic goes back to Lascoux and
Sch\"utzenberger \cite{LS}. With our convention for the reading
word, the cocharge of $T$ is given by
\begin{equation}\label{eq:cocharge}
	\operatorname{cocharge}(T)
	=
	\sum_{i\in\operatorname{Des}(T)}(n-i);
\end{equation}
see also Gillespie and Rhoades \cite{GR}.

For each $d$, we first recover the descent sets of the odd
fillings of degree $d$ in \eqref{eq:main}, with multiplicities
(Proposition~\ref{prop:tableau-lists}).

\begin{definition}\label{def:descent-lists}
Fix $\mu\vdash n$ and an integer $0\le d\le\binom n2$.
Consider the partitions of $n$ in decreasing lexicographic order, beginning
with $(n)$. For each $\lambda$, construct a multiset
$\mathcal D_\lambda$ as follows.

\begin{enumerate}[(1),leftmargin=*,itemsep=2pt]
    \item Start with one copy of $D(w)$ for each
    $w\in W_\lambda$ with $d(w)=d$.

    \item For each partition $\rho$ preceding $\lambda$,
    remove $|\operatorname{SSYT}(\rho,\lambda)|$ copies of
    $\mathcal D_\rho$. More precisely, if $D$ occurs $m$
    times in $\mathcal D_\rho$, remove
    $m|\operatorname{SSYT}(\rho,\lambda)|$ copies of $D$.
\end{enumerate}

Let $\mathcal D_\lambda$ be the multiset that remains
after these deletions.
\end{definition}

\begin{example}\label{ex:descent-lists}
Let $\mu=(3,2)$, $d=5$ and $\lambda=(3,1,1)$.
The partitions preceding $\lambda$ are $(5)$, $(4,1)$
and $(3,2)$. There are no words of degree $5$ for the
first two contents. For content $(3,2)$ the only such
word is $21121$, with $D(21121)=\{1\}$. Hence
$\mathcal D_{(3,2)}=[\{1\}]$.

For content $(3,1,1)$ there are three words of degree $5$.
Since $(r_1,r_2)=(3,4)$, we have
\[
\begin{alignedat}{3}
    w&\in\{21131,31121\},
    &\quad D(w)&=\{1\},
    &\quad d(w)&=2+(6-3)=5,\\
    w&=13211,
    & D(w)&=\{2\},
    & d(w)&=3+(6-4)=5.
\end{alignedat}
\]
The four fillings are shown in Figure~\ref{fig:descent-lists}.
The unique semistandard tableau of shape $(3,2)$ and
content $(3,1,1)$ has bottom row $111$ and top row $23$.
We therefore remove one copy of $\mathcal D_{(3,2)}$, that is,
one copy of $\{1\}$, from the list $[\{1\},\{1\},\{2\}]$,
and obtain $\mathcal D_{(3,1,1)}=[\{1\},\{2\}]$.

\begin{center}
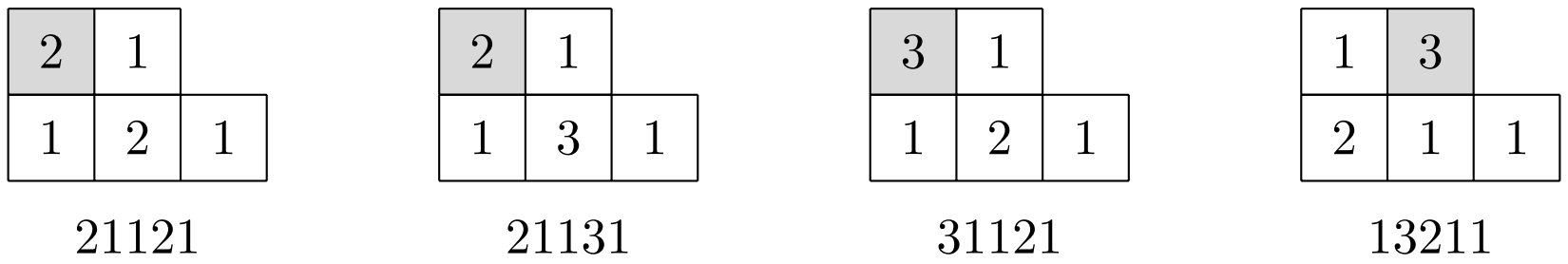

\begin{minipage}{\linewidth}
\centering
\begin{tikzpicture}[scale=.6]
    \foreach \xpos/\ta/\tb/\ba/\bb/\bc/\sa/\sb in {
        0/2/1/1/2/1/1/0,
        5/2/1/1/3/1/1/0,
        10/3/1/1/2/1/1/0,
        15/1/3/2/1/1/0/1
    }{
        \begin{scope}[shift={(\xpos,0)}]
            \ifnum\sa=1 \fill[gray!30] (0,1) rectangle (1,2);\fi
            \ifnum\sb=1 \fill[gray!30] (1,1) rectangle (2,2);\fi
            \draw (0,0) grid (3,1);
            \draw (0,1) grid (2,2);
            \node at (.5,1.5) {$\ta$};
            \node at (1.5,1.5) {$\tb$};
            \node at (.5,.5) {$\ba$};
            \node at (1.5,.5) {$\bb$};
            \node at (2.5,.5) {$\bc$};
            \node at (1.5,-.65) {$\ta\tb\ba\bb\bc$};
        \end{scope}
    }
\end{tikzpicture}
\captionof{figure}{The fillings of $\mu=(3,2)$ of degree $5$ with
content $(3,2)$ or $(3,1,1)$, and their reading words. The shaded
box is the box $u_i$ with $i\in D(w)$.}
\label{fig:descent-lists}
\end{minipage}
\end{center}
\end{example}

\begin{definition}\label{def:tableau-D}
Represent a subset $D$ of $[n-\mu_1]$ by a binary word of
length $n-\mu_1$ whose $i$-th letter is $1$ if $i\in D$
and $0$ otherwise. Order these subsets lexicographically
by their binary words, with $0<1$.

For fixed $\mu$ and $d$, list the members of
$\mathcal D_\lambda$ in this order, with repetitions,
$
    D_1\le D_2\le\cdots\le D_k
$.
Let $T_1,T_2,\ldots,T_k$ be the standard Young tableaux
of shape $\lambda$ and cocharge $d$, arranged in increasing
lexicographic order of their reading words. Define
\[
    D_\mu(T_i)=D_i\quad(1\le i\le k).
\]
\end{definition}

We shall prove in Proposition~\ref{prop:tableau-lists}
that Definition~\ref{def:descent-lists} gives a well-defined
multiset $\mathcal D_\lambda$ and that the two lists in
Definition~\ref{def:tableau-D} have the same length.

\begin{example}\label{ex:tableau-311-32}
Continuing Example~\ref{ex:descent-lists}, we have
$\{2\}<\{1\}$ since $01<10$. The two standard Young tableaux
of shape $(3,1,1)$ and cocharge $5$ are
\[
    T_1=
    \begin{tikzpicture}[scale=.6,baseline=(b1.base)]
        \draw (0,0) grid (3,1);
        \draw (0,1) grid (1,3);
        \node (b1) at (.5,.5) {$1$};
        \node at (1.5,.5) {$2$};
        \node at (2.5,.5) {$5$};
        \node at (.5,1.5) {$3$};
        \node at (.5,2.5) {$4$};
    \end{tikzpicture}\,,
    \qquad
    T_2=
    \begin{tikzpicture}[scale=.6,baseline=(b2.base)]
        \draw (0,0) grid (3,1);
        \draw (0,1) grid (1,3);
        \node (b2) at (.5,.5) {$1$};
        \node at (1.5,.5) {$3$};
        \node at (2.5,.5) {$4$};
        \node at (.5,1.5) {$2$};
        \node at (.5,2.5) {$5$};
    \end{tikzpicture}\,.
\]
Their reading words are $43125$ and $52134$, respectively.
Since $43125<52134$, we obtain
\[
\begin{aligned}
    \operatorname{Des}(T_1)&=\{2,3\},&
    \operatorname{cocharge}(T_1)&=3+2=5,&
    D_\mu(T_1)&=\{2\},\\
    \operatorname{Des}(T_2)&=\{1,4\},&
    \operatorname{cocharge}(T_2)&=4+1=5,&
    D_\mu(T_2)&=\{1\}.
\end{aligned}
\]
\end{example}

The connection between $D_\mu(T)$ and the descent sets
of fillings is given by the following bijection.

\begin{theorem}[$=$~Theorem~\ref{thm:paired-later}]
\label{thm:tableau-bijection}
Let $\mu\vdash n$ and let $\alpha$ be a weak composition of $n$.
\begin{enumerate}[(1),leftmargin=*,itemsep=2pt,beginpenalty=10000]
    \item There is a bijection
    \begin{equation}\label{eq:tableau-map}
        \bigsqcup_{\rho\vdash n}
        \bigl(\operatorname{SSYT}(\rho,\alpha)
        \times\operatorname{SYT}(\rho)\bigr)
        \longrightarrow W_\alpha,\quad
        (S,T)\longmapsto w_\mu(S,T)
    \end{equation}
    such that, for $w=w_\mu(S,T)$,
    \begin{equation}\label{eq:tableau-statistics}
        D(w)=D_\mu(T),\quad
        d(w)=\operatorname{cocharge}(T).
    \end{equation}
    \item If $\alpha=\lambda$ is a partition, the bijection can be chosen so
    that, in addition, $T\mapsto w_\mu(S,T)$ maps $\operatorname{SYT}(\lambda)$
    bijectively onto the odd fillings in $W_\lambda$, where $S$ is the
    unique element of $\operatorname{SSYT}(\lambda,\lambda)$.
\end{enumerate}
\end{theorem}

For $\alpha=\lambda$, the bijection constructed in
Subsection~\ref{sec:tableau-proofs} matches the pairs of shape
$\lambda$ with precisely the odd fillings in $W_\lambda$.
Since $|\operatorname{SSYT}(\lambda,\lambda)|=1$, we may
index the sum in \eqref{eq:main} by $T$ alone.
Equations \eqref{eq:degree-budget} and \eqref{eq:tableau-statistics}
now give our main result.

\begin{theorem}\label{thm:tableau-formula}
For any two partitions $\lambda,\mu$ of $n$, we have
\begin{equation}\label{eq:tableau-formula}
    \widetilde K_{\lambda\mu}(q,t)
    =
    \sum_{T\in\operatorname{SYT}(\lambda)}
    q^{\operatorname{cocharge}(T)-c_\mu(D_\mu(T))}
    t^{a_\mu(D_\mu(T))}.
\end{equation}
Both exponents are nonnegative integers.
\end{theorem}

For instance, the two tableaux in
Example~\ref{ex:tableau-311-32} contribute
$q^{5-2}t=q^3t$ and $q^{5-4}t=qt$, respectively,
to $\widetilde K_{(3,1,1),(3,2)}(q,t)$.

The paper is organized as follows.
In Section~\ref{sec:odd-fillings} we define odd fillings and group
the terms in \eqref{eq:HHL} by degree $d$ and descent set $D$.
This reduces Theorem~\ref{thm:main} to Theorem~\ref{thm:refined},
which computes the Schur coefficients of the generating function
$\mathcal H_{d,D}(X)$ of each group.
In Section~\ref{sec:polynomial-functions} we determine the least
degree of a polynomial function with a given first nonzero position
on fillings with distinct entries. In Section~\ref{sec:hecke} we
use these functions to construct a Hecke module with Frobenius
characteristic $\mathcal H_{d,D}(X)$.
In Section~\ref{sec:odd-proof} we prove Theorem~\ref{thm:refined}
by expressing each Schur coefficient as the rank of a linear map
and showing that this rank counts odd fillings.
In Section~\ref{sec:main-proof} we show that $D_\mu(T)$ is well
defined, construct the bijection of Theorem~\ref{thm:tableau-bijection}
and deduce Theorem~\ref{thm:tableau-formula}.
In Appendix~\ref{sec:interpolation} we prove
Theorem~\ref{thm:first-positions} by polynomial interpolation.

The entire mathematical content of this paper, including
all proofs and examples, has been formalized in Lean~4.
The formalization is available at
\url{https://github.com/qiudun123/qt-kostka}.

\section{Reduction of Theorem~\ref{thm:main}}
\label{sec:odd-fillings}

We first define the odd fillings occurring in \eqref{eq:main}.
We then introduce a refinement of \eqref{eq:HHL} by degree
and descent set, and deduce Theorem~\ref{thm:main} from
Theorem~\ref{thm:refined}.

\subsection{An interpretation of Theorem~\ref{thm:main}}

Fix $\lambda,\mu\vdash n$. Our definition of odd fillings
is a variant of the parity condition in
Lam~\cite{Lam}, with an additional restriction
on the columns of an \emph{incidence table} $A$.

Let $M$ be the least power of $3$ greater than $2n$ and
let $h=M/3$. We refer to the elements of $\mathbb Z/M\mathbb Z$
as \emph{colors}, ordered by their representatives
$0,1,\ldots,M-1$.

\subsubsection{Row indices}
\label{ss:row-indices}

\begin{definition}\label{def:row-flag}
For each color $c$, the rows of $A$ are indexed by the triples
\[
    (O,w,c)\quad(w\in W_\lambda),\quad
    (L,w,c)\quad(w\in W_{(1^n)}),\quad
    (U,w,c)\quad(w\in W_{\lambda'}).
\]
The first coordinate is the \emph{type} of the row.
To a row of type $O$ we associate the descent set $D(w)$,
and to a row of type $L$ or $U$ the weak descent set $D^+(w)$
as in \eqref{eq:descent-set}.
\end{definition}

\begin{example}\label{ex:row-types}
Let $\lambda=(3,1)$ and $\mu=(2,2)$.
For the three rows in Figure~\ref{fig:row-types}, we have
\[
    D(1211)=\{2\},\quad
    D^+(3124)=\{1\},\quad
    D^+(1321)=\{2\}.
\]

\begin{center}
\begin{minipage}{\linewidth}
\centering
\begin{tikzpicture}[scale=.6]
    \foreach \xpos/\ta/\tb/\ba/\bb/\typ in {
        0/1/2/1/1/O,
        4/3/1/2/4/L,
        8/1/3/2/1/U
    }{
        \begin{scope}[shift={(\xpos,0)}]
            \draw (0,0) grid (2,2);
            \node at (.5,1.5) {$\ta$};
            \node at (1.5,1.5) {$\tb$};
            \node at (.5,.5) {$\ba$};
            \node at (1.5,.5) {$\bb$};
            \node at (1,-.65) {$(\typ,\ta\tb\ba\bb,c)$};
        \end{scope}
    }
\end{tikzpicture}
\captionof{figure}{The three types of rows for
$\lambda=(3,1)$ and $\mu=(2,2)$.}
\label{fig:row-types}
\end{minipage}
\end{center}
\end{example}

\begin{definition}\label{def:row-order}
The order $\prec$ on the rows of $A$ is defined as follows.
\begin{enumerate}[(1),leftmargin=*,itemsep=1pt]
    \item Order the rows by decreasing associated set
    in the sense of Definition~\ref{def:tableau-D}.
    Thus, of two distinct sets, the one containing the least
    element of their symmetric difference comes first.

    \item Among rows with the same associated set, those of
    type $O$ precede those of types $L$ and $U$.
    The latter may be taken in any fixed order.

    \item For a row $(O,w,c)$, list the positions of $\ell$
    in $w$ in decreasing order, followed by the positions of
    $\ell-1$ in decreasing order, and so on down to $1$.
    Order the rows of type $O$ with the same descent set
    lexicographically by these lists, breaking ties by
    increasing color.
\end{enumerate}
\end{definition}

\subsubsection{Column indices}
\label{ss:column-indices}

Let $\alpha=(\alpha_1,\ldots,\alpha_k)$ be a weak composition
of $n$. Let $p_0=0$ and $p_i=\alpha_1+\cdots+\alpha_i$.
The $i$-th \emph{block} of $\alpha$ is the interval
\begin{equation}\label{eq:label-block}
    \{j\in[n]:p_{i-1}<j\le p_i\}
    \quad(1\le i\le k).
\end{equation}

\begin{definition}\label{def:admissible-sequence}
A sequence $e=(e_1,\ldots,e_n)$ of nonnegative integers
is \emph{admissible} for $\alpha$ if
\[
    e_{p_{i-1}+1}\le\cdots\le e_{p_i}\le n-p_i
    \quad(\alpha_i>0).
\]
Denote the set of such sequences by $\mathcal E_\alpha$
and write $|e|=e_1+\cdots+e_n$.
\end{definition}

\begin{example}\label{ex:admissible-sequence}
For $\alpha=(2,1,1)$, the defining inequalities are
\[
    0\le e_1\le e_2\le2,\quad
    0\le e_3\le1,\quad e_4=0,
\]
whence $|\mathcal E_{(2,1,1)}|=\binom42\cdot2=12$.
\end{example}

\begin{definition}\label{def:column-cost}
For each color $z$, the columns of $A$ are indexed by
$(L,e,z)$ with $e\in\mathcal E_{(1^n)}$ and
$(U,e,z)$ with $e\in\mathcal E_{\lambda'}$.
Their \emph{costs} are given by
\[
    \operatorname{cost}(L,e,z)=1+|e|,\quad
    \operatorname{cost}(U,e,z)=|e|.
\]
\end{definition}

\subsubsection{Entries of the incidence table}
\label{ss:table-entries}

Label the boxes of $\mu$ by consecutive integers down each
column, beginning with $1$ in the rightmost column and
skipping one integer between successive columns from right
to left. Denote the label of $u$ by $B(u)$.

\begin{example}\label{ex:reading-order}
For $\mu=(3,2)$, we have
$(B(u_1),\ldots,B(u_5))=(6,3,7,4,1)$
(see Figure~\ref{fig:reading-order}).

\begin{center}
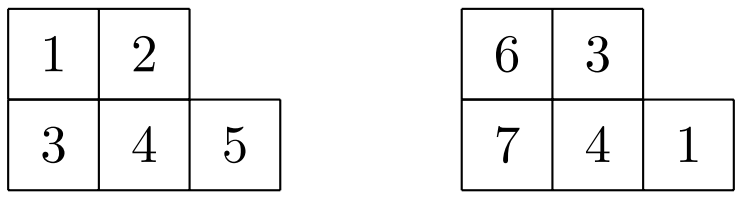

\begin{minipage}{\linewidth}
\centering
\begin{tikzpicture}[scale=.6]
    \foreach \xpos/\ta/\tb/\ba/\bb/\bc in {
        0/1/2/3/4/5,
        5/6/3/7/4/1
    }{
        \begin{scope}[shift={(\xpos,0)}]
            \draw (0,0) grid (3,1);
            \draw (0,1) grid (2,2);
            \node at (.5,1.5) {$\ta$};
            \node at (1.5,1.5) {$\tb$};
            \node at (.5,.5) {$\ba$};
            \node at (1.5,.5) {$\bb$};
            \node at (2.5,.5) {$\bc$};
        \end{scope}
    }
\end{tikzpicture}
\captionof{figure}{The reading order and the labeling $B$
of $\mu=(3,2)$.}
\label{fig:reading-order}
\end{minipage}
\end{center}
\end{example}

Let $w\in W_\alpha$ and $e=(e_1,\ldots,e_n)$.
A \emph{placement} of $e$ on $w$ assigns to the boxes
containing $a$ the entries
$e_{p_{a-1}+1},\ldots,e_{p_a}$ in any order, for each
$a\in[k]$. Equal entries within a block are indistinguishable.

Given a placement of color $s$, write $e(u)$ for the entry
assigned to $u$ and let
\begin{equation}\label{eq:placement-color}
    b=s+\sum_{u\in\mu}B(u)e(u)
    \quad\text{in }\mathbb Z/M\mathbb Z.
\end{equation}
For a row $R=(T,w,c)$ and a column $C$, the entry $A_{R,C}$
is the number of placements specified below with
$c=b$ or $c=b+h$, counted with multiplicity.

Suppose first that $R$ has type $L$ or $U$.
For $C=(T,e,z)$, a column of the same type as $R$, take all
placements of $e$ on $w$ with color $z$. Otherwise $A_{R,C}=0$.

Now suppose that $R$ has type $O$.
We associate to each column $C$ a multiset of pairs
$(f,s)$, where $f$ is a sequence of $n$ nonnegative integers
and $s$ is a color. For $C=(L,e,z)$, the multiset
consists of the single pair $(e,z)$. For $C=(U,e,z)$,
it is obtained in three steps.

\begin{enumerate}[
    label=\textup{Step \arabic*.},
    ref=\arabic*,
    leftmargin=*,
    itemsep=2pt
]
    \item\label{step:rearrange}
    Form the pairs $(e',z)$, where $e'$ runs over the distinct
    rearrangements of $e$ within the blocks of $\lambda'$.

    \item\label{step:sort}
    Starting with the word
    \[
        \rho_\lambda
        =(1,\ldots,\lambda_1)(1,\ldots,\lambda_2)
        \cdots(1,\ldots,\lambda_\ell),
    \]
    repeatedly interchange the leftmost adjacent pair in
    strictly decreasing order until the word is weakly
    increasing. Let $u$ be the number of interchanges, and let
    $i_1,\ldots,i_u$ be the successive
    positions of the left letters of the interchanged pairs.

    \item\label{step:swap}
    For $i=i_u,i_{u-1},\ldots,i_1$ in turn, replace every pair
    $(f,s)$ by all the pairs obtained from it as follows. Let
    $a,a'$ be the entries of $f$ in positions $i,i+1$. The new
    pairs are given by
    \[
    \begin{aligned}
        (a,a';s)&\longmapsto(a',a;s+1),\\
        (a,a';s)&\longmapsto(j,a+a'-j;s+\varepsilon)
        \quad\bigl(\min(a,a')<j\le\max(a,a'),\
        \varepsilon\in\{0,1\}\bigr),
    \end{aligned}
    \]
    where $j$ ranges over the indicated integers and all
    other entries remain unchanged. Different choices are
    counted separately even if they give the same pair.
\end{enumerate}

For either type of column, divide each resulting sequence
into the blocks of $\lambda$. Discard the pair if two entries
in the same block are equal. For each remaining pair, take
all placements of its sequence on $w$ with the indicated color.

\begin{example}\label{ex:incidence-table}
Let $\lambda=(3,1)$, $\mu=(2,2)$ and $C=(U,0210,1)$,
where $0210$ stands for $(0,2,1,0)$. Here $M=9$ and $h=3$.

For $w=1312$, the two placements of $(0,2\mid1\mid0)$
are shown in Figure~\ref{fig:assignments}.

\begin{center}
\begin{minipage}{\linewidth}
\centering
\begin{tikzpicture}[scale=.6]
    \foreach \xpos/\ta/\tb/\ba/\bb/\lab in {
        0/1/3/1/2/{w},
        4/4/1/5/2/{B},
        8/0/0/2/1/{b=4},
        12/2/0/0/1/{b=2}
    }{
        \begin{scope}[shift={(\xpos,0)}]
            \draw (0,0) grid (2,2);
            \node at (.5,1.5) {$\ta$};
            \node at (1.5,1.5) {$\tb$};
            \node at (.5,.5) {$\ba$};
            \node at (1.5,.5) {$\bb$};
            \node at (1,-.65) {$\lab$};
        \end{scope}
    }
\end{tikzpicture}
\captionof{figure}{The filling $1312$, the labeling $B$
and the two placements of $(0,2\mid1\mid0)$.}
\label{fig:assignments}
\end{minipage}
\end{center}

By \eqref{eq:placement-color}, the two values of $b$ are
\[
    1+2\cdot5+2\equiv4,\quad
    1+2\cdot4+2\equiv2\pmod9.
\]
Thus
\[
    A_{(U,1312,c),C}
    =
    \begin{cases}
        1,&c\in\{2,4,5,7\},\\
        0,&\text{otherwise}.
    \end{cases}
\]

For the row $(O,2111,0)$, the rearrangements in
Step~\ref{step:rearrange} are $0210$ and $2010$.
Since
\[
    1231\xrightarrow{3}1213\xrightarrow{2}1123,
\]
Step~\ref{step:swap} applies first at position $2$, giving
\[
\begin{aligned}
    (0210,1)&\longmapsto
    (0120,2),\ (0210,1),\ (0210,2),\\
    (2010,1)&\longmapsto
    (2100,2),\ (2100,1),\ (2100,2).
\end{aligned}
\]
The pair $(2100,2)$ occurs twice, once from the
transposition and once from $(j,\varepsilon)=(1,1)$.

For a pair to survive the final test, the first three
entries of its sequence must be distinct. Since all four
entries are nonnegative and sum to $3$, the first three
must be $0,1,2$ in some order and the last must be $0$.
After the operation at position $3$, the remaining sequences
and their colors, with multiplicities, are
\[
    0120\mapsto(2,3),\quad
    0210\mapsto(1,2,2,3),\quad
    2100\mapsto(2,3,3).
\]

The boxes containing $1$ in $2111$ have labels $1,2,5$.
For each surviving pair of color $s$, the six placements
therefore give the following values of $b-s$ modulo $9$
\[
    \{(2x+y)\bmod9:x,y\in\{1,2,5\},\ x\ne y\}
    =\{0,2,3,4,5,7\}.
\]
For $s=1,2,3$, the condition $b\in\{0,6\}$ selects
$\{5\}$, $\{4,7\}$ and $\{3\}$, respectively. Hence
\[
    A_{(O,2111,0),C}
    =1\cdot1+4\cdot2+4\cdot1=13.
\]
\end{example}

\begin{definition}\label{def:odd}
\label{ss:oddness-test}
A filling $w\in W_\lambda$ is \emph{odd} if there exists
a set $\mathcal S$ of columns of $A$, each of cost at most
$\binom n2-d(w)$, such that
\[
    \sum_{C\in\mathcal S}A_{R,C}
    \equiv
    \begin{cases}
        0,&R\prec(O,w,0),\\
        1,&R=(O,w,0)
    \end{cases}
    \pmod2.
\]
\end{definition}

\subsection{An example}
\label{subsec:odd-example}

Let $\lambda=(3,1)$ and $\mu=(2,2)$.
The words $2111,1211,1121,1112$ have descent sets
$\{1\},\{2\},\emptyset,\emptyset$ and degrees
$3,2,1,0$, respectively.

We verify that $2111$ is odd. Take
\[
    \mathcal S=
    \{(U,0110,0),\ (U,0200,0),\
      (U,0210,1),\ (U,1200,1)\}.
\]
The costs are $2,2,3,3$, with
$\binom42-d(2111)=3$.

By Definition~\ref{def:row-order}, the rows preceding
$(O,2111,0)$ have associated set $\{1,2\}$.
No row of type $O$ has this associated set, as the four
descent sets above show. Since all four selected columns
have type $U$, their entries in every row of type $L$ are
zero. It therefore suffices to consider the rows $(U,v,c)$ with
\[
    v\in\{v\in W_{(2,1,1)}:D^+(v)=\{1,2\}\}
    =\{1312,2311,3121,3211\}.
\]

For each such $v$, the eight values of $b$ obtained
from \eqref{eq:placement-color}, in increasing order, are
\[
\begin{aligned}
    1312,\ 3121&\longmapsto(1,2,4,5,6,6,7,8),\\
    2311&\longmapsto(0,0,1,1,4,4,6,6),\\
    3211&\longmapsto(1,1,3,3,4,4,6,6).
\end{aligned}
\]
Cancelling equal residues in pairs leaves
$\{1,4,7\}\cup\{2,5,8\}$ in the first list and nothing
in the other two. Since both triples are invariant under
addition of $3$ modulo $9$, it follows from
\eqref{eq:placement-color} that
\[
    \sum_{C\in\mathcal S}A_{(U,v,c),C}\equiv0\pmod2.
\]

For the row $(O,2111,0)$, any sequence $(a_1,a_2,a_3,a_4)$
contributing from a column $(U,e,z)\in\mathcal S$ satisfies
\[
    3=0+1+2\le a_1+a_2+a_3
    \le a_1+a_2+a_3+a_4=|e|\le3,
\]
by the distinctness of $a_1,a_2,a_3$ and
Step~\ref{step:swap}. In particular, $|e|=3$ and $a_4=0$.
Thus only the last two columns contribute.

The contribution of $(U,0210,1)$ is $13$ by
Example~\ref{ex:incidence-table}. For $(U,1200,1)$,
applying Step~\ref{step:swap} at position $2$ gives
\[
\begin{aligned}
    (1200,1)&\longmapsto
    (1020,2),\ (1200,1),\ (1200,2),\\
    (2100,1)&\longmapsto
    (2010,2),\ (2100,1),\ (2100,2),
\end{aligned}
\]
where we have omitted the terms beginning with $11$,
as the first two entries are unchanged thereafter.
At position $3$, the condition $a_4=0$ forces $j=2$
for $1020$ and $j=1$ for $2010$, while for $1200$
and $2100$ only the transposition is possible.
Hence each of the four sequences occurs once in each
of the colors $2$ and $3$. By the computation in
Example~\ref{ex:incidence-table}, these colors select two
placements and one placement, respectively, and therefore
\[
    \sum_{C\in\mathcal S}A_{(O,2111,0),C}
    =13+4(2+1)=25.
\]
Thus $2111$ is odd.

The three standard tableaux of shape $(3,1)$ have
cocharges $1,2,3$. By \eqref{eq:cocharge-odd} below,
there is exactly one odd filling of each of these degrees.
Thus the odd fillings are precisely those in
Figure~\ref{fig:odd-fillings-31-22}.

\begin{center}
\begin{minipage}{\linewidth}
\centering
\begin{tikzpicture}[scale=.6]
    \foreach \xpos/\ta/\tb/\ba/\bb/\iv/\mj in {
        0/2/1/1/1/0/1,
        4/1/2/1/1/1/1,
        8/1/1/2/1/1/0
    }{
        \begin{scope}[shift={(\xpos,0)}]
            \draw (0,0) grid (2,2);
            \node at (.5,1.5) {$\ta$};
            \node at (1.5,1.5) {$\tb$};
            \node at (.5,.5) {$\ba$};
            \node at (1.5,.5) {$\bb$};
            \node at (1,-.65) {$(\iv,\mj)$};
        \end{scope}
    }
\end{tikzpicture}
\captionof{figure}{The odd fillings $w$ and their pairs
$(\operatorname{inv}(w),\operatorname{maj}(w))$.}
\label{fig:odd-fillings-31-22}
\end{minipage}
\end{center}

\subsection{A refinement by degree and descent set}
\label{sec:proof-main}

Let $\alpha$ be a weak composition of $n$.
A \emph{refinement} of $w\in W_\alpha$ is a filling
$T\in W_{(1^n)}$ obtained by replacing the occurrences
of each letter $a$ bijectively by the labels in the
$a$-th block of \eqref{eq:label-block}.
The \emph{standardization} $\operatorname{std}(w)$ is
the unique refinement in which the labels of each block
occur in increasing order.

\begin{lemma}\label{lem:standardization}
Let $\alpha$ be a weak composition of $n$ and let $w\in W_\alpha$.
\begin{enumerate}[(1),leftmargin=*,itemsep=2pt,beginpenalty=10000]
    \item As $T$ ranges over all refinements of $w$, we have
    \begin{equation}\label{eq:descent-extrema}
        \min_T D(T)=D(w),\quad \max_T D(T)=D^+(w),
    \end{equation}
    where the minimum and maximum are taken with respect to inclusion.
    \item For the standardization of $w$, we have
    \begin{equation}\label{eq:standardization}
        D(\operatorname{std}(w))=D(w),\quad
        I(\operatorname{std}(w))=I(w),\quad
        d(\operatorname{std}(w))=d(w).
    \end{equation}
\end{enumerate}
\end{lemma}

\begin{proof}
\textup{(1)} Let $T$ be a refinement of $w$ and fix $1\le i<j\le n$.
By \eqref{eq:label-block}, every label in the $a$-th block
is smaller than every label in the $b$-th block whenever $a<b$.
Hence
\[
    w_i<w_j\ \Longrightarrow\ T_i<T_j,\quad
    w_i>w_j\ \Longrightarrow\ T_i>T_j.
\]
In particular, taking $j=r_i$ for $i\in[n-\mu_1]$, we obtain
\[
    D(T)=D(w)\cup
    \{i\in[n-\mu_1]:w_i=w_{r_i},\ T_i>T_{r_i}\}.
\]
Thus $D(w)\subseteq D(T)\subseteq D^+(w)$.

Let $S'$ be the refinement of $w$ in which the labels of
each block occur in decreasing order in the reading word.
If $w_i=w_j$, then $i$ and $j$ receive labels from the same
block. By the definitions of $\operatorname{std}(w)$ and $S'$,
$
    \operatorname{std}(w)_i<\operatorname{std}(w)_j$,
    $S'_i>S'_j$.
It follows that
    $D(\operatorname{std}(w))=D(w)$, $D(S')=D^+(w)$,
which proves \eqref{eq:descent-extrema}.

\textup{(2)} We have also shown that for any $i<j$,
$
    \operatorname{std}(w)_i>\operatorname{std}(w)_j
    \iff w_i>w_j.
$
Applying this equivalence to all attacking pairs gives
$I(\operatorname{std}(w))=I(w)$. Finally, by \eqref{eq:degree},
\[
    d(\operatorname{std}(w))
    =I(\operatorname{std}(w))
      +\sum_{i\in D(\operatorname{std}(w))}(n+1-r_i)
    =I(w)+\sum_{i\in D(w)}(n+1-r_i)
     =d(w).
\]
\end{proof}

\begin{definition}\label{def:refined-H}
For $\mu\vdash n$, $D\subseteq[n-\mu_1]$ and an integer
$0\le d\le\binom n2$, define
\[
    \mathcal H_{d,D}(X)
    =
    \sum_{\substack{
        w:\mu\to\mathbb Z_{>0}\\
        d(w)=d,\ D(w)=D
    }}
    \prod_{u\in\mu}x_{w(u)}.
\]
\end{definition}

For $D(w)=D$, we have
\[
    c_\mu(D)\le d(w)
    =\operatorname{inv}(w)+c_\mu(D)\le\binom n2,
    \quad
    \operatorname{maj}(w)=a_\mu(D)
\]
by \eqref{eq:budget}, \eqref{eq:degree-budget}
and \cite[eq. (18)]{HHL}.
Collecting terms in \eqref{eq:HHL} according to $d(w)$
and $D(w)$ yields
\begin{equation}\label{eq:refined-HHL}
    \widetilde H_\mu(X;q,t)
    =
    \sum_{D\subseteq[n-\mu_1]}
    \sum_{d=c_\mu(D)}^{\binom n2}
    q^{d-c_\mu(D)}t^{a_\mu(D)}
    \mathcal H_{d,D}(X).
\end{equation}

\begin{theorem}\label{thm:refined}
Let $\mu\vdash n$, $D\subseteq[n-\mu_1]$ and
$0\le d\le\binom n2$, with $d$ an integer.
Then $\mathcal H_{d,D}(X)$ is symmetric and,
for every $\lambda\vdash n$,
\begin{equation}\label{eq:refined-schur}
    [s_\lambda]\mathcal H_{d,D}(X)
    =
    \#\{w\in W_\lambda:
    d(w)=d,\ D(w)=D,\ w\text{ is odd}\}.
\end{equation}
\end{theorem}

\begin{proof}[Proof of Theorem~\ref{thm:main}]
Taking the coefficient of $s_\lambda(X)$ in
\eqref{eq:refined-HHL}, we obtain
\[
\begin{aligned}
    \widetilde K_{\lambda\mu}(q,t)
    &=
    \sum_{D\subseteq[n-\mu_1]}
    \sum_{d=c_\mu(D)}^{\binom n2}
    q^{d-c_\mu(D)}t^{a_\mu(D)}
    [s_\lambda]\mathcal H_{d,D}(X)\\
    &=
    \sum_{\substack{
        w\in W_\lambda\\
        w\text{ is odd}
    }}
    q^{d(w)-c_\mu(D(w))}t^{a_\mu(D(w))}\\
    &=
    \sum_{\substack{
        w\in W_\lambda\\
        w\text{ is odd}
    }}
    q^{\operatorname{inv}(w)}t^{\operatorname{maj}(w)},
\end{aligned}
\]
where the second equality follows from
\eqref{eq:refined-schur} and the last from
\eqref{eq:degree-budget}.
\end{proof}

Sections~\ref{sec:polynomial-functions}--\ref{sec:odd-proof}
are devoted to the proof of Theorem~\ref{thm:refined}.

\section{Polynomial functions on fillings}
\label{sec:polynomial-functions}

We study polynomial functions on fillings of $\mu$ in which
each of $1,\ldots,n$ occurs once. For such a filling $T$ with
descent set $D$, we show in Theorem~\ref{thm:first-positions}
that $d(T)$ is the least integer $d$ such that $T$ is the
first position of a nonzero function in $F_{d,D}$.

\subsection{First positions}
\label{subsec:first-positions}

Let $M=3h$ be as in Section~\ref{sec:odd-fillings}, and let
$\mathbb F_2$ be the field of two elements. Write $\tau$ for
the image of $v$ in the quotient ring
\[
    \Bbbk=\mathbb F_2[v]/(1+v^h+v^{2h}).
\]

\begin{lemma}\label{lem:field}
The ring $\Bbbk$ is a field, and $\tau$ has multiplicative order $M$.
\end{lemma}

\begin{proof}
Write $M=3^a$, so that $h=3^{a-1}$. Let $x$ be a root of
$1+v^h+v^{2h}$ in an algebraic closure of $\mathbb F_2$.
Then $x^M-1=(x^h-1)(1+x^h+x^{2h})=0$. On the other hand,
$x^h\ne1$, since otherwise $1+x^h+x^{2h}=1$.
Every proper divisor of $M$ divides $h$, so $x$ has order $M$.

For $k\ge0$, repeated use of $y^3-1=(y-1)(1+y+y^2)$ gives
\[
    4^{3^k}-1
    =3\prod_{j=0}^{k-1}\bigl(1+4^{3^j}+4^{2\cdot 3^j}\bigr).
\]
Each of the $k$ factors in the product is congruent to $3$
modulo $9$, since $y=4^{3^j}$ satisfies
$y\equiv1\pmod3$ and hence $1+y+y^2=(y-1)^2+3y\equiv3\pmod9$.
Thus the highest power of $3$ dividing $4^{3^k}-1$ is $3^{k+1}$.
In particular,
\[
    4^{3^k}\equiv1\pmod{3^a}\iff k\ge a-1.
\]
Taking $k=a-1$ shows that the order of $4$ modulo $M$ divides
$h=3^{a-1}$. Every proper divisor of $h$ is a power $3^k$
with $k<a-1$, so the order is exactly $h$.

Now $2\equiv-1\pmod 3$,
so $2^m\equiv1\pmod M$ requires $m$ to be even. For $m=2r$,
this congruence is equivalent to $4^r\equiv1\pmod M$, that is,
to $h\mid r$. Thus $2$ has order $2h$ modulo $M$.

Let $p$ be the minimal polynomial of $x$ over $\mathbb F_2$.
For each $i\ge0$, we have $p(x^{2^i})=p(x)^{2^i}=0$.
Since $M$ is odd, we have for $0\le i<j$
\[
    x^{2^i}=x^{2^j}
    \iff M\mid 2^i(2^{j-i}-1)
    \iff 2^{j-i}\equiv1\pmod M
    \iff 2h\mid(j-i).
\]
Thus the $2h$ roots $x^{2^i}$, $0\le i<2h$, are distinct.
Since $p$ divides $1+v^h+v^{2h}$, a monic polynomial of degree
$2h$, the two polynomials coincide. Evaluation at $x$ gives
an isomorphism $\Bbbk\to\mathbb F_2(x)$ sending $\tau$ to $x$.
\end{proof}

\begin{definition}\label{def:first-position}
Let $A$ be a finite totally ordered set. For a nonzero function
$f\colon A\to\Bbbk$, the least and greatest $a\in A$ with
$f(a)\ne0$ are its \emph{first position} and \emph{last position},
respectively. For a subspace $V\subseteq\Bbbk^A$, let
$\operatorname{First}(V)$ and $\operatorname{Last}(V)$ be the
sets of first and last positions of the nonzero functions in $V$.
We take orthogonal complements with respect to the pairing
\begin{equation}\label{eq:orthogonal-complement}
    \langle f,g\rangle=\sum_{a\in A}f(a)g(a).
\end{equation}
\end{definition}

\begin{lemma}\label{lem:first-positions}
Let $U\subseteq V$ be subspaces of $\Bbbk^A$.
\begin{enumerate}[(1),leftmargin=*,itemsep=2pt,beginpenalty=10000]
    \item The numbers of first and last positions satisfy
    \begin{equation}\label{eq:position-count}
        |\operatorname{First}(V)|=|\operatorname{Last}(V)|=\dim V.
    \end{equation}
    \item We have
    \begin{equation}\label{eq:position-inclusions}
        \operatorname{First}(U)\subseteq\operatorname{First}(V),\quad
        \operatorname{Last}(U)\subseteq\operatorname{Last}(V).
    \end{equation}
    \item For the pairing in \eqref{eq:orthogonal-complement},
    \begin{equation}\label{eq:last-orthogonal}
        \operatorname{Last}(V^\perp)=A\setminus\operatorname{First}(V).
    \end{equation}
\end{enumerate}
\end{lemma}

\begin{proof}
\textup{(1)}
Write $\operatorname{First}(V)=\{a_1,\ldots,a_m\}$, where
$a_1<\cdots<a_m$. If $f\in V$ vanishes at all the $a_i$, then
$f=0$, for otherwise its first position would be one of the
$a_i$. Hence the evaluation map
\[
    V\longrightarrow\Bbbk^m,\quad
    f\longmapsto\bigl(f(a_1),\ldots,f(a_m)\bigr)
\]
is injective, and $\dim V\le m$.

For the reverse inequality, choose $f_i\in V$ with first
position $a_i$ for each $i$. Suppose that
$\sum_{i=1}^m c_i f_i=0$ is a nontrivial relation, and let
$j$ be the least index with $c_j\ne0$. For $i>j$ we have
$a_j<a_i$, so $f_i(a_j)=0$. Evaluating at $a_j$ gives
\[
    0=\sum_{i=j}^m c_i f_i(a_j)=c_j f_j(a_j)\ne0,
\]
a contradiction. Thus $f_1,\ldots,f_m$ are linearly independent
and $m\le\dim V$. This proves $|\operatorname{First}(V)|=\dim V$.
Reversing the order on $A$ gives $|\operatorname{Last}(V)|=\dim V$.

\textup{(2)}
Both inclusions follow from $U\subseteq V$ and
Definition~\ref{def:first-position}.

\textup{(3)}
Suppose that $a$ is the first position of $f\in V$ and the
last position of $g\in V^\perp$. For $b<a$ we have $f(b)=0$,
and for $b>a$ we have $g(b)=0$. Thus
\[
    0=\langle f,g\rangle=\sum_{b\in A}f(b)g(b)=f(a)g(a)\ne0.
\]
It follows that $\operatorname{First}(V)$ and
$\operatorname{Last}(V^\perp)$ are disjoint.

The pairing \eqref{eq:orthogonal-complement} is nondegenerate,
since pairing $f$ with the indicator function of $\{a\}$ gives
$f(a)$. By \eqref{eq:position-count},
\[
    |\operatorname{First}(V)|+|\operatorname{Last}(V^\perp)|
    =\dim V+\dim V^\perp=|A|.
\]
The two sets therefore partition $A$.
\end{proof}

\subsection{Fillings with distinct entries}
\label{subsec:fillings-distinct}

Here we define the spaces $F_{d,D}$ and $G_{d,D}$ of functions
on fillings with distinct entries and descent set $D$, and state
the first positions of $F_{d,D}$ in Theorem~\ref{thm:first-positions}.

\begin{definition}\label{def:polynomial-functions}
Let $\Omega=W_{(1^n)}$. For $T\in\Omega$ and $j\in[n]$, denote
by $p_j(T)$ the position of $j$ in the reading word of $T$.
With the labels $B(u)$ from Section~\ref{ss:table-entries}, set
\begin{equation}\label{eq:filling-coordinates}
    x_j(T)=\tau^{B(u_{p_j(T)})},\quad
    \mathbf x(T)=\bigl(x_1(T),\ldots,x_n(T)\bigr).
\end{equation}
For $d\ge0$, let $\mathcal P_d$ be the space of functions on
$\Omega$ of the form $T\mapsto p(\mathbf x(T))$, where
$p\in\Bbbk[x_1,\ldots,x_n]$ has total degree at most $d$.
Set $\mathcal P_d=0$ for $d<0$.
\end{definition}

\begin{definition}\label{def:filling-order}
Order the fillings in $\Omega$ by increasing descent set, as
in Definition~\ref{def:tableau-D}. For a fixed descent set $D$,
list the fillings in $\Omega_D=\{T\in\Omega:D(T)=D\}$ in
decreasing lexicographic order of $(p_n(T),\ldots,p_1(T))$.
\end{definition}

\begin{definition}\label{def:FG}
For $D\subseteq[n-\mu_1]$ and $d\in\mathbb Z$, define two
subspaces of $\Bbbk^{\Omega_D}$ by
\[
\begin{aligned}
    F_{d,D}
    &=\{f|_{\Omega_D}:f\in\mathcal P_d,\ f(T)=0
        \text{ whenever }D(T)<D\},\\
    G_{d,D}
    &=\{f|_{\Omega_D}:f\in\mathcal P_d,\ f(T)=0
        \text{ whenever }D(T)>D\}.
\end{aligned}
\]
\end{definition}

\begin{theorem}\label{thm:first-positions}
Let $\mu\vdash n$ and $D\subseteq[n-\mu_1]$.
For every integer $d$ with $0\le d\le\binom n2$, we have
\begin{equation}\label{eq:first-positions-D}
    \operatorname{First}(F_{d,D})
    =\{T\in\Omega_D:d(T)\le d\}.
\end{equation}
\end{theorem}

For the technical proof of Theorem~\ref{thm:first-positions},
see Appendix~\ref{sec:interpolation}.
The next lemma and Corollary~\ref{cor:FG} show that $F_{d,D}$ and
$G_{\binom n2-d-1,D}$ are orthogonal complements of each other.

\begin{lemma}\label{lem:global-orthogonality}
\leavevmode
\begin{enumerate}[(1),leftmargin=*,itemsep=2pt,beginpenalty=10000]
    \item Let $e_1,\ldots,e_n$ be nonnegative integers with $e_i=e_j$
    for some $i<j$. If $\Gamma\subseteq\Omega$ is closed under
    interchanging the entries $i$ and $j$, then
    \begin{equation}\label{eq:equal-exponents}
        \sum_{T\in\Gamma}\prod_{k=1}^n x_k(T)^{e_k}=0.
    \end{equation}
    \item For every integer $d$ with $-1\le d\le\binom n2$, we have
    \begin{equation}\label{eq:global-orthogonality}
        \mathcal P_{\binom n2-d-1}\subseteq\mathcal P_d^\perp.
    \end{equation}
\end{enumerate}
\end{lemma}

\begin{proof}
\textup{(1)}
The transposition $(i\,j)$ acts on $\Gamma$ by interchanging
the entries $i$ and $j$. Each orbit has size two, since both
entries occur exactly once. By \eqref{eq:filling-coordinates},
the two fillings in an orbit differ only in the order of the
coordinates $x_i(T)$ and $x_j(T)$. These coordinates occur in
the product as $(x_i(T)x_j(T))^{e_i}$, so the two summands
are equal and cancel in characteristic two.

\textup{(2)}
The cases $d=-1$ and $d=\binom n2$ follow from $\mathcal P_{-1}=0$.
Suppose that $0\le d<\binom n2$. For $f\in\mathcal P_d$ and
$g\in\mathcal P_{\binom n2-d-1}$, we have $fg\in\mathcal P_{\binom n2-1}$.
By linearity, it suffices to prove that
\[
    \sum_{T\in\Omega}\prod_{k=1}^n x_k(T)^{e_k}=0
\]
for nonnegative integers $e_1,\ldots,e_n$ with
$e_1+\cdots+e_n<\binom n2$.

The least possible sum of $n$ distinct nonnegative integers
is $0+1+\cdots+(n-1)=\binom n2$. Thus $e_i=e_j$ for some $i<j$,
and the result follows from \eqref{eq:equal-exponents} with
$\Gamma=\Omega$.
\end{proof}

\begin{corollary}\label{cor:FG}
Let $D\subseteq[n-\mu_1]$ and let $d$ be an integer with
$-1\le d\le \binom n2$. With respect to the pairing
\eqref{eq:orthogonal-complement} on $\Bbbk^{\Omega_D}$, we have
\begin{equation}\label{eq:FG-orthogonal}
    F_{d,D}^\perp=G_{\binom n2-d-1,D}.
\end{equation}
\end{corollary}

\begin{proof}
Let $f\in F_{d,D}$ and $g\in G_{\binom n2-d-1,D}$.
By Definition~\ref{def:FG}, choose
$\widetilde f\in\mathcal P_d$ and
$\widetilde g\in\mathcal P_{\binom n2-d-1}$ such that
\[
\begin{aligned}
    \widetilde f|_{\Omega_D}&=f,
    &\widetilde f(T)&=0\quad\text{if }D(T)<D,\\
    \widetilde g|_{\Omega_D}&=g,
    &\widetilde g(T)&=0\quad\text{if }D(T)>D.
\end{aligned}
\]
For $T\notin\Omega_D$, at least one of $\widetilde f(T)$
and $\widetilde g(T)$ is zero. Hence
\[
\begin{alignedat}{2}
    \langle f,g\rangle_{\Omega_D}
    &=\sum_{T\in\Omega_D}\widetilde f(T)\widetilde g(T)\\
    &=\sum_{T\in\Omega}\widetilde f(T)\widetilde g(T)\\
    &=0 &&\quad\text{(by \eqref{eq:global-orthogonality})}.
\end{alignedat}
\]
Thus $G_{\binom n2-d-1,D}\subseteq F_{d,D}^\perp$.

It remains to show that the two spaces have the same dimension.
For $T\in\Omega$, let $(T^c)_i=n+1-T_i$ for $1\le i\le n$.
Write $E^c=[n-\mu_1]\setminus E$ for $E\subseteq[n-\mu_1]$.
Since $T_i>T_j$ if and only if $(T^c)_i<(T^c)_j$, the definition
of a descent and \eqref{eq:budget} give
\[
    D(T^c)=\{i\in[n-\mu_1]:T_i<T_{r_i}\},\quad
    d(T^c)=\#\{(i,j):i<j,\ T_i<T_{\min(j,r_i)}\}.
\]
For $i<j$ we have $i<\min(j,r_i)$, and hence
$T_i\ne T_{\min(j,r_i)}$. It follows that
\begin{equation}\label{eq:complement-degree}
    D(T^c)=D(T)^c,\quad d(T^c)=\binom n2-d(T).
\end{equation}

\begin{claim}\label{clm:FG-switch}
The map $g\mapsto g'$ defined by
\begin{equation}\label{eq:FG-switch}
    g'(T)=g(T^c)\quad(T\in\Omega_{D^c})
\end{equation}
is a linear isomorphism from $G_{\binom n2-d-1,D}$
onto $F_{\binom n2-d-1,D^c}$.
\end{claim}

\begin{proof}[Proof of the claim]
The case $d=\binom n2$ is immediate since both spaces are zero.
Let $d<\binom n2$.

By Definition~\ref{def:FG}, a function $g$ on $\Omega_D$
belongs to $G_{\binom n2-d-1,D}$ if and only if there exists
a polynomial $p\in\Bbbk[x_1,\ldots,x_n]$ of total degree
at most $\binom n2-d-1$ such that
\[
    p(\mathbf x(T))=g(T) \text{ if }D(T)=D,\quad
    p(\mathbf x(T))=0    \text{ if }D(T)>D.
\]

We replace $T$ by $T^c$ in these two equalities.
First, $p_i(T^c)=p_{n+1-i}(T)$, so by
\eqref{eq:filling-coordinates},
\[\mathbf x(T^c)=(x_n(T),x_{n-1}(T),\ldots,x_1(T)).\]
Also, taking complements reverses the lexicographic order
in Definition~\ref{def:tableau-D}, as it interchanges $0$
and $1$ at the first position where the two binary words differ.
Thus \eqref{eq:complement-degree} gives
\[
    D(T^c)=D\iff D(T)=D^c,\quad 
    D(T^c)>D\iff D(T)<D^c.
\]
The two equalities above now read
\[
    p(x_n(T),\ldots,x_1(T))=g'(T)\text{ if }D(T)=D^c,\quad 
    p(x_n(T),\ldots,x_1(T))=0\text{ if }D(T)<D^c.
\]
As $p(x_1,\ldots,x_n)$ runs through the polynomials of total
degree at most $\binom n2-d-1$, so does $p(x_n,\ldots,x_1)$.
Hence, by Definition~\ref{def:FG},
$g\in G_{\binom n2-d-1,D}$ is equivalent to
$g'\in F_{\binom n2-d-1,D^c}$.

The map in \eqref{eq:FG-switch} is linear and its inverse
is given by the same rule,
since $(T^c)^c=T$.
\end{proof}

For $E\subseteq[n-\mu_1]$ and $0\le j\le\binom n2$, we have
\begin{equation}\label{eq:F-dimension}
\begin{alignedat}{2}
    \dim F_{j,E}
    &=|\operatorname{First}(F_{j,E})|
       &&\quad\text{(by \eqref{eq:position-count})}\\
    &=\#\{T\in\Omega_E:d(T)\le j\}
       &&\quad\text{(by \eqref{eq:first-positions-D})}.
\end{alignedat}
\end{equation}
This also holds for $j=-1$, since $F_{-1,E}=0$
and $d(T)\ge0$.

Under the bijection $T\mapsto T^c$ between $\Omega_D$
and $\Omega_{D^c}$, we have
\[
    d(T^c)\le\binom n2-d-1
    \iff \binom n2-d(T)\le\binom n2-d-1
    \iff d(T)>d.
\]
Consequently,
\[
\begin{alignedat}{2}
    \dim G_{\binom n2-d-1,D}
    &=\dim F_{\binom n2-d-1,D^c}
       &&\quad\text{(by Claim~\ref{clm:FG-switch})}\\
    &=\#\left\{T^c\in\Omega_{D^c}:
          d(T^c)\le\binom n2-d-1\right\}
       &&\quad\text{(by \eqref{eq:F-dimension})}\\
    &=\#\{T\in\Omega_D:d(T)>d\}
       &&\quad\text{(by \eqref{eq:complement-degree})}\\
    &=|\Omega_D|-\#\{T\in\Omega_D:d(T)\le d\}\\
    &=|\Omega_D|-\dim F_{d,D}
       &&\quad\text{(by \eqref{eq:F-dimension})}\\
    &=\dim F_{d,D}^\perp.
\end{alignedat}
\]
The last equality follows from the nondegeneracy of
\eqref{eq:orthogonal-complement} on $\Bbbk^{\Omega_D}$.
Together with the inclusion proved above, this gives
$G_{\binom n2-d-1,D}=F_{d,D}^\perp$.
\end{proof}

\section{Hecke modules and the Frobenius characteristic}
\label{sec:hecke}

Throughout this section and the next, fix $D\subseteq[n-\mu_1]$
and let $F_j=F_{j,D}$ and $G_j=G_{j,D}$. We determine the first
positions of $\mathcal I_\alpha(F_j)$ in Theorem~\ref{thm:block-basis}
and use them to identify the generating function $\mathcal H_{d,D}(X)$
of Definition~\ref{def:refined-H} with the Frobenius characteristic
of $F_d/F_{d-1}$ in Theorem~\ref{thm:refined-frobenius}.

\subsection{Two actions of the Hecke algebra}
\label{subsec:hecke-actions}

We first let the Hecke algebra act on functions on fillings in
two ways. The two actions preserve the spaces $F_d$ and $G_d$,
respectively, and are related by the pairing
\eqref{eq:orthogonal-complement} (Proposition~\ref{prop:hecke-actions}).

\begin{definition}\label{def:hecke-algebra}
The Hecke algebra $\mathscr H=\mathscr H_n(\tau)$ is the unital
$\Bbbk$-algebra with generators $T_1,\ldots,T_{n-1}$ and relations
\[
    (T_i-\tau)(T_i+1)=0,\quad T_iT_{i+1}T_i=T_{i+1}T_iT_{i+1},\quad T_iT_j=T_jT_i\quad(|i-j|>1).
\]
\end{definition}

In this section and Section~\ref{sec:odd-proof}, $T_i$ denotes
a generator of $\mathscr H$. We write $T(u_j)$ for the entry
of a filling $T$ in the box $u_j$.

We use finite-dimensional left modules. Mathas \cite{Mathas} works
with right modules; we turn a right module into a left module by
setting $T_i\cdot v=vT_i$, using the anti-involution of $\mathscr H$
that fixes each generator.

Recall that $\Omega=W_{(1^n)}$. For a filling $T\in\Omega$ of
shape $\mu$, let $s_iT$ be obtained by interchanging the entries
$i$ and $i+1$, where $s_i=(i,i+1)$.
By \eqref{eq:filling-coordinates},
\[
    x_j(s_iT)=x_{s_i(j)}(T),\quad \{x_1(T),\ldots,x_n(T)\}=\{\tau^{B(u)}:u\in\mu\}.
\]
These coordinates are distinct, since the labels $B(u)$ are
distinct and $1\le B(u)\le n+\mu_1-1<M=\operatorname{ord}(\tau)$
by Lemma~\ref{lem:field}.

\begin{definition}\label{def:hecke-operators}
For $1\le i<n$, let $S_i$ and $\widehat S_i$ be the linear
operators on $\Bbbk^\Omega$ defined for $f\colon\Omega\to\Bbbk$
and $T\in\Omega$ by
\begin{align}
    (S_i f)(T) &=\frac{(\tau-1)x_{i+1}(T)f(T)+\bigl(x_{i+1}(T)-\tau x_i(T)\bigr)f(s_iT)}{x_{i+1}(T)-x_i(T)},\label{eq:S-action}\\
    (\widehat S_i f)(T) &=\frac{(\tau-1)x_i(T)f(T)+\bigl(x_i(T)-\tau x_{i+1}(T)\bigr)f(s_iT)}{x_i(T)-x_{i+1}(T)}.\label{eq:Shat-action}
\end{align}
On $\Bbbk^{\Omega_D}$ we use the same formulas for $T\in\Omega_D$,
with $f(s_iT)=0$ if $s_iT\notin\Omega_D$.
\end{definition}

\begin{proposition}\label{prop:hecke-actions}
Let $d\ge0$.
\begin{enumerate}[(1),leftmargin=*,itemsep=2pt]
    \item The functions
    \begin{equation}\label{eq:omega-basis}
        T\longmapsto x_1(T)^{e_1}\cdots x_n(T)^{e_n},
        \quad 0\le e_j\le n-j\quad(1\le j\le n),
    \end{equation}
    form a basis of $\Bbbk^\Omega$.

    \item For $1\le i<n$, let $s_i$ interchange $x_i$ and $x_{i+1}$
    in a polynomial $p\in\Bbbk[x_1,\ldots,x_n]$. Let
    \begin{equation}\label{eq:polynomial-actions}
        \mathcal T_i(\tau)p=\tau s_i p+(\tau-1)x_{i+1}\frac{p-s_i p}{x_{i+1}-x_i},
        \quad
        \widehat{\mathcal T}_i(\tau)p=\tau s_i p+(\tau-1)x_i\frac{p-s_i p}{x_i-x_{i+1}}.
    \end{equation}
    For the evaluation map $\operatorname{ev}(p)(T)=p(\mathbf x(T))$
    on $\Omega$, we have
    \begin{equation}\label{eq:hecke-evaluation}
        \operatorname{ev}(\mathcal T_i(\tau)p)=S_i\operatorname{ev}(p),\quad
        \operatorname{ev}(\widehat{\mathcal T}_i(\tau)p)=\widehat S_i\operatorname{ev}(p).
    \end{equation}
    In particular,
    \begin{equation}\label{eq:hecke-P}
        S_i\mathcal P_d\subseteq\mathcal P_d,\quad
        \widehat S_i\mathcal P_d\subseteq\mathcal P_d.
    \end{equation}

    \item Both $T_i\mapsto S_i$ and $T_i\mapsto\widehat S_i$
    define actions of $\mathscr H$ on $\Bbbk^\Omega$.

    \item For $1\le i<n$, $T\in\Omega$ and $f\in\Bbbk^\Omega$, we have
    \begin{equation}\label{eq:hecke-descent}
    \begin{alignedat}{2}
        D(s_iT)>D(T)&\ \Longrightarrow\ x_{i+1}(T)=\tau x_i(T) &&\ \Longrightarrow\ (S_i f)(T)=\tau f(T),\\
        D(s_iT)<D(T)&\ \Longrightarrow\ x_i(T)=\tau x_{i+1}(T) &&\ \Longrightarrow\ (\widehat S_i f)(T)=\tau f(T).
    \end{alignedat}
    \end{equation}

    \item Let $f,g\in\Bbbk^\Omega$ satisfy $f(T)=0$ for $D(T)<D$
    and $g(T)=0$ for $D(T)>D$. Then
    \begin{equation}\label{eq:hecke-restriction}
    \begin{aligned}
        (S_i f)(T)&=0\quad\text{if }D(T)<D,
        & (S_i f)|_{\Omega_D}&=S_i(f|_{\Omega_D}),\\
        (\widehat S_i g)(T)&=0\quad\text{if }D(T)>D,
        & (\widehat S_i g)|_{\Omega_D}&=\widehat S_i(g|_{\Omega_D}).
    \end{aligned}
    \end{equation}

    \item Both assignments in \textup{(3)} define actions of
    $\mathscr H$ on $\Bbbk^{\Omega_D}$, and
    \begin{equation}\label{eq:hecke-FG}
        S_iF_d\subseteq F_d,\quad\widehat S_iG_d\subseteq G_d.
    \end{equation}

    \item With respect to the pairing \eqref{eq:orthogonal-complement}
    on $\Bbbk^\Omega$ and on $\Bbbk^{\Omega_D}$, we have
    \begin{equation}\label{eq:hecke-adjoint}
        \widehat S_i=\bigl((\tau-1)\operatorname{Id}-S_i\bigr)^*.
    \end{equation}
\end{enumerate}
\end{proposition}

\begin{proof}
\textup{(1)} For $T,U\in\Omega$ we have
\[
    \prod_{1\le i<j\le n} \frac{x_i(T)-x_j(U)}{x_i(U)-x_j(U)}=\delta_{T,U}.
\]
For $T\ne U$, let $i$ be the first index with $x_i(T)\ne x_i(U)$.
Since both tuples consist of the same distinct values
$\tau^{B(u)}$, we have $x_i(T)=x_j(U)$ for some $j>i$, and the
corresponding factor vanishes.
For each fixed $U\in\Omega$, the variable $x_i(T)$
occurs in exactly $n-i$ factors of the above product.
Expanding the product, we obtain
\[
    \delta_{T,U}
    =\sum_{0\le e_i\le n-i}
      c_{U,e}\prod_{i=1}^n x_i(T)^{e_i},
    \quad c_{U,e}\in\Bbbk.
\]
Since every $f\in\Bbbk^\Omega$ satisfies
\[
    f(T)=\sum_{U\in\Omega}f(U)\delta_{T,U},
\]
the evaluations of the monomials
$\{x_1^{e_1}\cdots x_n^{e_n}:0\le e_i\le n-i,\ 1\le i\le n\}$
in \eqref{eq:omega-basis} span $\Bbbk^\Omega$. They form a basis since
$
    \prod_{i=1}^n(n-i+1)=n!=|\Omega|=\dim\Bbbk^\Omega.
$

\textup{(2)} Let $s_i$ interchange $x_i$ and $x_{i+1}$ in $p$.
For $f(T)=p(\mathbf x(T))$, we have
$f(s_iT)=(s_i p)(\mathbf x(T))$. By \eqref{eq:S-action} and
\eqref{eq:Shat-action},
\[
\begin{aligned}
    (S_i f)(T)
    &=\left(\tau s_i p+(\tau-1)x_{i+1}
       \frac{p-s_i p}{x_{i+1}-x_i}\right)(\mathbf x(T)),\\
    (\widehat S_i f)(T)
    &=\left(\tau s_i p+(\tau-1)x_i
       \frac{p-s_i p}{x_i-x_{i+1}}\right)(\mathbf x(T)).
\end{aligned}
\]
This proves \eqref{eq:hecke-evaluation}.
Since $x_{i+1}-x_i$ divides $p-s_i p$, neither operator
increases total degree. This proves \eqref{eq:hecke-P}.

\textup{(3)} Let $t$ be an indeterminate, independent of the
Macdonald parameters in \eqref{eq:HHL}. For $1\le i<n$, the operators
\[
    \mathcal T_i(t)p
    =t\,s_i p+(t-1)x_{i+1}\frac{p-s_i p}{x_{i+1}-x_i}
\]
satisfy the relations stated by Goodberry and Orr \cite{GoodberryOrr}
\[
    (\mathcal T_i(t)-t)(\mathcal T_i(t)+1)=0,\quad
    \mathcal T_i(t)\mathcal T_{i+1}(t)\mathcal T_i(t)
    =\mathcal T_{i+1}(t)\mathcal T_i(t)\mathcal T_{i+1}(t),\quad
    \mathcal T_i(t)\mathcal T_j(t)
    =\mathcal T_j(t)\mathcal T_i(t)\,(|i-j|>1).
\]
For $p\in\mathbb Z[t][x_1,\ldots,x_n]$, the difference
$p-s_i p$ is divisible by $x_{i+1}-x_i$ in this ring.
Thus each $\mathcal T_i(t)$ preserves the ring, and the
relations over $\mathbb Q(t)$ restrict to it. Reducing the
coefficients modulo $2$ and setting $t=\tau$, we see that the
operators $\mathcal T_i(\tau)$ on $\Bbbk[x_1,\ldots,x_n]$ satisfy the
relations in Definition~\ref{def:hecke-algebra}.

Now we show that the operators $S_i$ and $\widehat S_i$
satisfy the defining relations of $\mathscr H$ on
$\Bbbk^\Omega$.
Let $\omega$ be the automorphism of $\Bbbk[x_1,\ldots,x_n]$
defined by $\omega(x_j)=x_{n+1-j}$. Since
$
    \omega^2=\operatorname{Id},
    \omega s_{n-i}\omega=s_i,
$
we have
\[
    \omega\mathcal T_{n-i}(\tau)\omega p
    =\omega\left(
       \tau s_{n-i}\omega p
       +(\tau-1)x_{n-i+1}
       \frac{\omega p-s_{n-i}\omega p}
            {x_{n-i+1}-x_{n-i}}\right)
    =\tau s_i p+(\tau-1)x_i
       \frac{p-s_i p}{x_i-x_{i+1}}.
\]
Thus $\widehat{\mathcal T}_i(\tau)
=\omega\mathcal T_{n-i}(\tau)\omega$ by \eqref{eq:polynomial-actions}.
Since the substitution $i\mapsto n-i$ preserves the defining
relations of $\mathscr H$, the operators
$\widehat{\mathcal T}_i(\tau)$ satisfy the same relations
as $\mathcal T_i(\tau)$.

The evaluation map
\[
    \operatorname{ev}\colon\Bbbk[x_1,\ldots,x_n]
    \longrightarrow\Bbbk^\Omega
\]
is surjective by \eqref{eq:omega-basis}. For any $f\in\Bbbk^\Omega$,
choose $p$ such that $\operatorname{ev}(p)=f$. By \eqref{eq:hecke-evaluation},
\[
    (S_i-\tau)(S_i+1)f
    =\operatorname{ev}\bigl(
      (\mathcal T_i(\tau)-\tau)
      (\mathcal T_i(\tau)+1)p\bigr)
    =0.
\]
The other two relations follow in the same way, as do
the three relations for $\widehat S_i$.

\textup{(4)} For $j\in[n-\mu_1]$, only the comparison of $i$
with $i+1$ can change under $s_i$. Thus
\[
    j\in D(s_iT)\setminus D(T) \iff (T(u_j),T(u_{r_j}))=(i,i+1),\quad
    j\in D(T)\setminus D(s_iT) \iff (T(u_j),T(u_{r_j}))=(i+1,i).
\]
Since $B(u_{r_j})=B(u_j)+1$ by Section~\ref{ss:table-entries},
\eqref{eq:S-action} and \eqref{eq:Shat-action} give
\eqref{eq:hecke-descent}.

\textup{(5)} Let $f\in\Bbbk^\Omega$ satisfy $f(T)=0$ whenever $D(T)<D$.
By \eqref{eq:S-action}, we have
\[
    (S_i f)(T)
    =\frac{(\tau-1)x_{i+1}(T)}{x_{i+1}(T)-x_i(T)}f(T)
    +\frac{x_{i+1}(T)-\tau x_i(T)}{x_{i+1}(T)-x_i(T)}f(s_iT).
\]
We consider the following two cases.

\textup{Case 1.} Suppose that $D(T)<D$.
If $D(s_iT)<D$, then $f(T)=f(s_iT)=0$ by assumption.
Otherwise, $D(s_iT)\ge D>D(T)$, and
\eqref{eq:hecke-descent} gives $(S_i f)(T)=\tau f(T)=0$.
In either case, $(S_i f)(T)=0$.

\textup{Case 2.} Suppose that $D(T)=D$.
If $D(s_iT)<D$, then $f(s_iT)=0$ by assumption.
If $D(s_iT)>D$, then $x_{i+1}(T)=\tau x_i(T)$ by
\eqref{eq:hecke-descent}. Hence
\[
    \frac{x_{i+1}(T)-\tau x_i(T)}{x_{i+1}(T)-x_i(T)}f(s_iT)
    =0\quad\text{whenever }s_iT\notin\Omega_D.
\]
It follows from Definition~\ref{def:hecke-operators} that
$
    (S_i f)|_{\Omega_D}=S_i(f|_{\Omega_D}).
$

Similarly, let $g\in\Bbbk^\Omega$ satisfy $g(T)=0$ whenever
$D(T)>D$. Since the coefficient of $g(s_iT)$ in
\eqref{eq:Shat-action} vanishes for $D(s_iT)<D(T)$,
the same argument gives
\[
    (\widehat S_i g)(T)=0\quad\text{if }D(T)>D,\quad
    (\widehat S_i g)|_{\Omega_D}=\widehat S_i(g|_{\Omega_D}).
\]

\textup{(6)} Extend a function on $\Omega_D$ by zero to $\Omega$.
By \eqref{eq:hecke-restriction}, applying $S_i$ and then
restricting to $\Omega_D$ is the same as restricting and then
applying $S_i$, and the result again vanishes when $D(T)<D$.
Applying this to each factor of a product of the $S_i$, we see
that the Hecke relations in \textup{(3)} also hold on
$\Bbbk^{\Omega_D}$. The same argument applies to the $\widehat S_i$,
with $D(T)>D$ in place of $D(T)<D$.

Let $f\in F_d$ and $g\in G_d$. By Definition~\ref{def:FG},
there exist $\widetilde f,\widetilde g\in\mathcal P_d$ such that
\[
    \widetilde f|_{\Omega_D}=f,\quad
    \widetilde f(T)=0\quad\text{if }D(T)<D;\qquad
    \widetilde g|_{\Omega_D}=g,\quad
    \widetilde g(T)=0\quad\text{if }D(T)>D.
\]
By \eqref{eq:hecke-P}, both $S_i\widetilde f$ and
$\widehat S_i\widetilde g$ belong to $\mathcal P_d$.
Hence, by \eqref{eq:hecke-restriction}, we have
\[
    S_i f
    =S_i(\widetilde f|_{\Omega_D})
     =(S_i\widetilde f)|_{\Omega_D}\in F_d,\quad
    \widehat S_i g
    =\widehat S_i(\widetilde g|_{\Omega_D})
     =(\widehat S_i\widetilde g)|_{\Omega_D}\in G_d.
\]
This proves \eqref{eq:hecke-FG}.

\textup{(7)} For \eqref{eq:hecke-adjoint}, extend functions on $\Omega_D$ by zero.
Changing the index of summation from $T$ to $s_iT$ gives
\[
    \sum_{T\in\Omega}\frac{x_{i+1}(T)-\tau x_i(T)}{x_{i+1}(T)-x_i(T)}f(s_iT)g(T)
    =\sum_{T\in\Omega}\frac{x_i(T)-\tau x_{i+1}(T)}{x_i(T)-x_{i+1}(T)}f(T)g(s_iT).
\]
These two sums cancel in characteristic two, giving
\[
    \langle S_i f,g\rangle+\langle f,\widehat S_i g\rangle
    =(\tau-1)\sum_{T\in\Omega}
       \left(\frac{x_{i+1}(T)}{x_{i+1}(T)-x_i(T)}
       +\frac{x_i(T)}{x_i(T)-x_{i+1}(T)}\right)f(T)g(T)
    =(\tau-1)\langle f,g\rangle.
\]
\end{proof}

\subsection{Functions of fixed content}
\label{subsec:fixed-content}

Next we study the subspaces $\mathcal I_\alpha(F_d)$ defined
below and determine their first positions in
Theorem~\ref{thm:block-basis}.

Let $T_i$ act by $S_i$ on $F_d$ and by $\widehat S_i$ on $G_d$.
Fix a weak composition $\alpha=(\alpha_1,\ldots,\alpha_k)$ of $n$.

\begin{definition}\label{def:block-invariants}
An index $i\in[n-1]$ is \emph{internal} to $\alpha$ if $i$ and
$i+1$ belong to the same block in \eqref{eq:label-block}.
For an $\mathscr H$-module $Y$, let
\[
    \mathcal I_\alpha(Y)=\{v\in Y:T_i v=\tau v\text{ for all }i\text{ internal to }\alpha\}.
\]
\end{definition}

The product
\[
    \prod_{j=1}^n(1+\tau+\cdots+\tau^{j-1})=\frac{\prod_{j=1}^n(1-\tau^j)}{(1-\tau)^n}
\]
is nonzero by Lemma~\ref{lem:field}. Hence, by results of
Mathas \cite[Theorems~3.12 and~3.13]{Mathas} in type $A$, $\mathscr H$ is split
semisimple with simple modules $S^\rho_\tau$ indexed by $\rho\vdash n$.

\begin{lemma}\label{lem:lift-invariants}
For any submodule $U$ of $Y$, the sequence
\[
    0\longrightarrow\mathcal I_\alpha(U) \longrightarrow\mathcal I_\alpha(Y) \longrightarrow\mathcal I_\alpha(Y/U)\longrightarrow0
\]
is exact.
\end{lemma}

\begin{proof}
Every short exact sequence of $\mathscr H$-modules splits,
and $\mathcal I_\alpha$ commutes with direct sums.
\end{proof}

\begin{lemma}\label{lem:refinement-values}
For either action on $\mathcal P_d$, a function $f\in\mathcal P_d$
belongs to $\mathcal I_\alpha(\mathcal P_d)$ if and only if
$f(T)=f(\operatorname{std}(w))$ for every $w\in W_\alpha$
and every refinement $T$ of $w$.
\end{lemma}

\begin{proof}
Fix an index $i$ internal to $\alpha$. For each $T\in\Omega$,
subtracting the values at $T$ and $s_iT$ in
\eqref{eq:S-action} and \eqref{eq:Shat-action} gives
\[
    (S_i f)(T)-(S_i f)(s_iT)
    =(\widehat S_i f)(T)-(\widehat S_i f)(s_iT)
    =f(s_iT)-f(T).
\]
If $S_i f=\tau f$ or $\widehat S_i f=\tau f$, then
$(1+\tau)(f(T)-f(s_iT))=0$. Since $\tau\ne-1$ by
Lemma~\ref{lem:field}, we have $f(T)=f(s_iT)$.
Conversely, substituting $f(s_iT)=f(T)$ into
\eqref{eq:S-action} and \eqref{eq:Shat-action} gives
$(S_i f)(T)=(\widehat S_i f)(T)=\tau f(T)$. Thus
\[
    S_i f=\tau f
    \iff f(s_iT)=f(T)\text{ for all }T\in\Omega
    \iff \widehat S_i f=\tau f.
\]

Let $w\in W_\alpha$. By \eqref{eq:label-block}, in any
refinement of $w$, the positions occupied by the letter $j$
in $w$ are filled with $p_{j-1}+1,\ldots,p_j$ in some order.
In $\operatorname{std}(w)$ these entries occur in increasing
order from left to right.

Since the adjacent transpositions generate the symmetric
group on each block, every refinement of $w$ can be obtained
from $\operatorname{std}(w)$ by a sequence of transpositions
$s_i$ with $i$ internal to $\alpha$. Conversely, each such
transposition preserves the underlying word $w$. Hence, for
either action,
\[
    f\in\mathcal I_\alpha(\mathcal P_d)
    \iff f(T)=f(\operatorname{std}(w))
    \quad\text{for every }w\in W_\alpha
    \text{ and every refinement }T\text{ of }w.\qedhere
\]
\end{proof}

We regard $\mathcal I_\alpha(\mathcal P_d)$ as a subspace
of $\Bbbk^{W_\alpha}$ via $f(w)=f(\operatorname{std}(w))$.
For $w,v\in W_\alpha$, let $w<v$ if
$\operatorname{std}(w)<\operatorname{std}(v)$ in the order of
Definition~\ref{def:filling-order}, and let
$
    W_{\alpha,D}=\{w\in W_\alpha:D(w)=D\}
$.

\begin{lemma}\label{lem:first-refinement}
Let $w\in W_\alpha$ and let $T$ be a refinement of $w$.
\begin{enumerate}[(1),leftmargin=*,itemsep=2pt]
    \item We have
    \begin{equation}\label{eq:std-minimal}
        \operatorname{std}(w)\le T.
    \end{equation}
    \item If $T\in\Omega_D$, then $D(w)\subseteq D$ and, for every
    $g\in\mathcal I_\alpha(F_d)$,
    \begin{equation}\label{eq:refinement-restriction}
        g(T)=
        \begin{cases}
            0,&D(w)\subsetneq D,\\
            g(\operatorname{std}(w)),&D(w)=D.
        \end{cases}
    \end{equation}
    \item The linear map
    \begin{equation}\label{eq:word-coordinates}
        \mathcal I_\alpha(F_d)\longrightarrow\Bbbk^{W_{\alpha,D}},
        \quad g\longmapsto
        \bigl(g(\operatorname{std}(w))\bigr)_{w\in W_{\alpha,D}}
    \end{equation}
    is injective.
    \item Identifying $\mathcal I_\alpha(F_d)$ with its
    image under \eqref{eq:word-coordinates}, we have
    \begin{equation}\label{eq:first-fixed-D}
        \operatorname{First}(\mathcal I_\alpha(F_d))
        =\operatorname{First}(\mathcal I_\alpha(\mathcal P_d))
        \cap W_{\alpha,D}.
    \end{equation}
\end{enumerate}
\end{lemma}

\begin{proof}
\textup{(1)} By \eqref{eq:standardization} and \eqref{eq:descent-extrema},
$D(\operatorname{std}(w))=D(w)\subseteq D(T)$.
Assigning $n,n-1,\ldots,1$ successively to the last available
occurrence of the corresponding letter maximizes
$(p_n(T),\ldots,p_1(T))$ lexicographically, where $p_j(T)$ is
the position of $j$ in the reading word of $T$. This gives
$\operatorname{std}(w)$. Hence $\operatorname{std}(w)\le T$
by Definition~\ref{def:filling-order}.

\textup{(2)} Let $g\in\mathcal I_\alpha(F_d)$.
By \eqref{eq:hecke-P} and \eqref{eq:hecke-restriction},
restriction to $\Omega_D$ maps the submodule
\[
    \{f\in\mathcal P_d:f(T)=0\text{ whenever }D(T)<D\}
\]
onto $F_d$ and commutes with each $S_i$.
By Lemma~\ref{lem:lift-invariants}, we may choose
$f\in\mathcal I_\alpha(\mathcal P_d)$ such that
\[
    f|_{\Omega_D}=g,\quad f(T)=0\quad\text{whenever }D(T)<D.
\]
For $T\in\Omega_D$, let $w$ be the word refined by $T$.
Since $D(w)\subseteq D(T)=D$, Lemma~\ref{lem:refinement-values}
gives
\[
    g(T)=f(T)=f(\operatorname{std}(w))
    =
    \begin{cases}
        0,&D(w)<D,\\
        g(\operatorname{std}(w)),&D(w)=D.
    \end{cases}
\]

\textup{(3)} By \eqref{eq:refinement-restriction},
the values of $g$ at $\operatorname{std}(w)$ for
$w\in W_{\alpha,D}$ determine $g$ on all of $\Omega_D$.
This proves the injectivity of \eqref{eq:word-coordinates}.

\textup{(4)} We prove \eqref{eq:first-fixed-D} by showing both inclusions.
Suppose that $w$ is the first position of $g$ under
\eqref{eq:word-coordinates}, and choose $f$ as above.
Then $f(w)=g(\operatorname{std}(w))\ne0$.
For any $v<w$ in $W_\alpha$, we have $D(v)\le D(w)=D$
by Definition~\ref{def:filling-order}. Hence
\[
    f(v)=
    \begin{cases}
        0,&D(v)<D,\\
        g(\operatorname{std}(v))=0,&D(v)=D.
    \end{cases}
\]
Thus $w$ is also the first position of $f$ on $W_\alpha$.

Conversely, let $w\in W_{\alpha,D}$ be the first position
of some $f\in\mathcal I_\alpha(\mathcal P_d)$.
If $T$ refines $v$ and $D(T)<D$, then
$D(v)\le D(T)<D(w)$
by \eqref{eq:descent-extrema}. It follows that $v<w$, and
hence $f(T)=f(v)=0$ by Lemma~\ref{lem:refinement-values}.
Thus $g=f|_{\Omega_D}$ belongs to $F_d$ by
Definition~\ref{def:FG}. For each $i$ internal to $\alpha$,
$
    S_i g=(S_i f)|_{\Omega_D}
         =\tau f|_{\Omega_D}=\tau g
$
by \eqref{eq:hecke-restriction}.
Consequently $g\in\mathcal I_\alpha(F_d)$. Since
$
    g(\operatorname{std}(v))=f(v)
    \quad\text{for every }v\in W_{\alpha,D},
$
the first position of $g$ is $w$. This proves the reverse
inclusion.
\end{proof}

For $e\in\mathcal E_\alpha$ as in Definition~\ref{def:admissible-sequence},
define
\begin{equation}\label{eq:block-monomial}
    m_e^\alpha(x_1,\ldots,x_n)=\sum_{e'}x_1^{e'_1}\cdots x_n^{e'_n},
\end{equation}
summing over the distinct rearrangements of $e$ within the
blocks of $\alpha$.

\begin{theorem}\label{thm:block-basis}
Let $d\in\{0,\ldots,\binom n2\}$.
\begin{enumerate}[(1),leftmargin=*,itemsep=2pt,beginpenalty=10000]
    \item For either action, the functions
    \begin{equation}\label{eq:block-basis}
        T\longmapsto m_e^\alpha(\mathbf x(T)),
        \quad e\in\mathcal E_\alpha,\quad |e|\le d,
    \end{equation}
    form a basis of $\mathcal I_\alpha(\mathcal P_d)$.
    \item We have
    \begin{equation}\label{eq:block-count}
        \#\{e\in\mathcal E_\alpha:|e|\le d\}
        =\dim\mathcal I_\alpha(\mathcal P_d)
        =\#\{w\in W_\alpha:d(w)\le d\}.
    \end{equation}
    \item The first positions on $W_\alpha$ and $W_{\alpha,D}$,
    respectively, are given by
    \begin{align}
        \operatorname{First}(\mathcal I_\alpha(\mathcal P_d))
        &=\{w\in W_\alpha:d(w)\le d\},\label{eq:first-block-global}\\
        \operatorname{First}(\mathcal I_\alpha(F_d))
        &=\{w\in W_{\alpha,D}:d(w)\le d\}.\label{eq:first-block}
    \end{align}
    \item For each $D\subseteq[n-\mu_1]$, we have
    \begin{equation}\label{eq:fixed-content-dimension}
        \dim\mathcal I_\alpha(F_d)=\#\{w\in W_{\alpha,D}:d(w)\le d\}.
    \end{equation}
\end{enumerate}
\end{theorem}

\begin{proof}
\textup{(1) and (2)}
Each $m_e^\alpha$ is symmetric in the variables of each block,
so its value is constant on the refinements of any given word.
By Lemma~\ref{lem:refinement-values}, the functions in \eqref{eq:block-basis}
lie in $\mathcal I_\alpha(\mathcal P_d)$.

Let $p_{j-1}<i\le p_j$. In each monomial of $m_e^\alpha$,
the exponent of $x_i$ is one of
$e_{p_{j-1}+1},\ldots,e_{p_j}$. By
Definition~\ref{def:admissible-sequence},
$
    \deg_{x_i}m_e^\alpha\le n-p_j\le n-i
$.
Thus the evaluation of each monomial in \eqref{eq:block-monomial}
belongs to the basis of $\Bbbk^\Omega$ in \eqref{eq:omega-basis}.
Moreover, sorting the exponents within each block recovers $e$,
so distinct $m_e^\alpha$ have no monomial in common.
Their evaluations are therefore linearly independent.

Let $w$ be the first position of a nonzero function
$f\in\mathcal I_\alpha(\mathcal P_d)$ on $W_\alpha$.
If $T<\operatorname{std}(w)$ is a refinement of $v$, then
Equation~\eqref{eq:std-minimal} gives
$
    \operatorname{std}(v)\le T<\operatorname{std}(w)
$.
Hence $v<w$ and $f(T)=f(v)=0$ by
Lemma~\ref{lem:refinement-values}. Since
$f(\operatorname{std}(w))=f(w)\ne0$, the first position
of $f$ on $\Omega$ is $\operatorname{std}(w)$.

By \eqref{eq:standardization}, $D(\operatorname{std}(w))=D(w)$.
If $D(T)<D(w)$, then $T<\operatorname{std}(w)$ by
Definition~\ref{def:filling-order}, so $f(T)=0$.
Thus $f|_{\Omega_{D(w)}}\in F_{d,D(w)}$ by Definition~\ref{def:FG}.
Since $\operatorname{std}(w)\in\Omega_{D(w)}$, it is also the
first position of this restriction. Hence
$\operatorname{std}(w)\in\operatorname{First}(F_{d,D(w)})$.
By \eqref{eq:first-positions-D} and \eqref{eq:standardization},
$d(w)=d(\operatorname{std}(w))\le d$.
Now we have proved that
\[
    \operatorname{First}(\mathcal I_\alpha(\mathcal P_d))
    \subseteq\{w\in W_\alpha:d(w)\le d\}.
\]
By linear independence and \eqref{eq:position-count},
\begin{equation}\label{eq:block-bounds}
    \#\{e\in\mathcal E_\alpha:|e|\le d\}
    \le\dim\mathcal I_\alpha(\mathcal P_d)
    \le\#\{w\in W_\alpha:d(w)\le d\}.
\end{equation}

It suffices to show that the two bounds in \eqref{eq:block-bounds}
have the same sum over $0\le d\le\binom n2$.

The entries of block $j$ form a weakly increasing sequence
of length $\alpha_j$ with entries in $\{0,\ldots,n-p_j\}$.
Since $p_j-p_{j-1}=\alpha_j$, we have
\[
    |\mathcal E_\alpha|
    =\prod_{j=1}^k\binom{n-p_j+\alpha_j}{\alpha_j}
    =\prod_{j=1}^k
      \frac{(n-p_{j-1})!}{\alpha_j!(n-p_j)!}
    =\frac{n!}{\alpha_1!\cdots\alpha_k!}
     =|W_\alpha|.
\]

For $e\in\mathcal E_\alpha$, let $e'$ be obtained by reversing
the order of the entries in each block $j$ and replacing
each entry $c$ in that block by $n-p_j-c$.
This defines an involution on $\mathcal E_\alpha$, with
\[
    |e|+|e'|
    =\sum_{j=1}^k\alpha_j(n-p_j)
    =\sum_{j=1}^k\alpha_j\sum_{b=j+1}^k\alpha_b
    =\sum_{a<b}\alpha_a\alpha_b.
\]
Summing over $e\in\mathcal E_\alpha$ gives
\[
    2\sum_{e\in\mathcal E_\alpha}|e|
    =|\mathcal E_\alpha|\sum_{a<b}\alpha_a\alpha_b.
\]

Fix $i<j$. Since $\min(j,r_i)>i$, interchanging positions
$j$ and $\min(j,r_i)$ leaves the letter in position $i$
unchanged. Also, interchanging positions $i$ and $j$ gives
a bijection between the words with $w_i>w_j$ and those
with $w_i<w_j$. Hence
\[
    2\#\{w\in W_\alpha:w_i>w_{\min(j,r_i)}\}
    =2\#\{w\in W_\alpha:w_i>w_j\}
    =\#\{w\in W_\alpha:w_i\ne w_j\}.
\]
For each $a<b$, a word of content $\alpha$ has exactly
$\alpha_a\alpha_b$ pairs of positions occupied by $a$ and $b$
in either order. Consequently,
\[
\begin{alignedat}{2}
    2\sum_{w\in W_\alpha}d(w)
    &=2\sum_{i<j}\#\{w\in W_\alpha:w_i>w_{\min(j,r_i)}\}
       &&\quad\text{(by \eqref{eq:budget})}\\
    &=\sum_{i<j}\#\{w\in W_\alpha:w_i\ne w_j\}
    =\sum_{w\in W_\alpha}\#\{(i,j):i<j,\ w_i\ne w_j\}\\
    &=|W_\alpha|\sum_{a<b}\alpha_a\alpha_b
    =|\mathcal E_\alpha|\sum_{a<b}\alpha_a\alpha_b
    =2\sum_{e\in\mathcal E_\alpha}|e|.
\end{alignedat}
\]

Since $|e|\le\sum_{a<b}\alpha_a\alpha_b\le\binom n2$
and $d(w)\le\binom n2$, summing the two bounds
in \eqref{eq:block-bounds} over $d$ gives
\[
\begin{aligned}
    \sum_{d=0}^{\binom n2}
       \#\{e\in\mathcal E_\alpha:|e|\le d\}
    &=\sum_{e\in\mathcal E_\alpha}
       \left(\binom n2+1-|e|\right)
    =\left(\binom n2+1\right)|\mathcal E_\alpha|
       -\sum_{e\in\mathcal E_\alpha}|e|\\
    &=\left(\binom n2+1\right)|W_\alpha|
       -\sum_{w\in W_\alpha}d(w)
    =\sum_{w\in W_\alpha}
       \left(\binom n2+1-d(w)\right)\\
    &=\sum_{d=0}^{\binom n2}
       \#\{w\in W_\alpha:d(w)\le d\}.
\end{aligned}
\]
Thus equality holds throughout \eqref{eq:block-bounds}
for every $d$. This proves \eqref{eq:block-count}. In particular,
the linearly independent functions in \eqref{eq:block-basis}
form a basis of $\mathcal I_\alpha(\mathcal P_d)$.

\textup{(3)}
By \eqref{eq:position-count} and
\eqref{eq:block-count}, the two sets in the inclusion above
have the same cardinality. This proves \eqref{eq:first-block-global}.
Hence
\[
\begin{alignedat}{2}
    \operatorname{First}(\mathcal I_\alpha(F_d))
    &=\operatorname{First}(\mathcal I_\alpha(\mathcal P_d))
       \cap W_{\alpha,D}
       &&\quad\text{(by \eqref{eq:first-fixed-D})}\\
    &=\{w\in W_\alpha:d(w)\le d\}\cap W_{\alpha,D}
       &&\quad\text{(by \eqref{eq:first-block-global})}\\
    &=\{w\in W_{\alpha,D}:d(w)\le d\}.
\end{alignedat}
\]

\textup{(4)} For each $D\subseteq[n-\mu_1]$, we have
\[
\begin{alignedat}{2}
    \dim\mathcal I_\alpha(F_d)
    &=|\operatorname{First}(\mathcal I_\alpha(F_d))|
       &&\quad\text{(by \eqref{eq:position-count})}\\
    &=\#\{w\in W_{\alpha,D}:d(w)\le d\}
       &&\quad\text{(by \eqref{eq:first-block})}.
\end{alignedat}\qedhere
\]
\end{proof}

Write $(z;z)_m=\prod_{j=1}^m(1-z^j)$ for $m\ge0$, with $(z;z)_0=1$.

\begin{corollary}\label{cor:degree-distribution}
For every $\mu\vdash n$ and weak composition $\alpha$ of $n$,
\begin{equation}\label{eq:degree-distribution}
    \sum_{w\in W_\alpha}z^{d(w)} =\sum_{e\in\mathcal E_\alpha}z^{|e|} =\frac{(z;z)_n}{\prod_j(z;z)_{\alpha_j}}.
\end{equation}
In particular, the distribution of $d(w)$ is independent of $\mu$.
\end{corollary}

\begin{proof}
Equation~\eqref{eq:block-count} also holds for $d=-1$,
since both sets are empty and $\mathcal P_{-1}=0$.
Applying \eqref{eq:block-count} at $d$ and $d-1$, we obtain
\[
\begin{aligned}
    \#\{w\in W_\alpha:d(w)=d\}
    &=\#\{w\in W_\alpha:d(w)\le d\}
      -\#\{w\in W_\alpha:d(w)\le d-1\}\\
    &=\dim\mathcal I_\alpha(\mathcal P_d)
      -\dim\mathcal I_\alpha(\mathcal P_{d-1})\\
    &=\#\{e\in\mathcal E_\alpha:|e|\le d\}
      -\#\{e\in\mathcal E_\alpha:|e|\le d-1\}\\
    &=\#\{e\in\mathcal E_\alpha:|e|=d\}.
\end{aligned}
\]
Multiplying both sides by $z^d$ and summing over
$0\le d\le\binom n2$ gives the first equality in
\eqref{eq:degree-distribution}.
For the second, recall from Haglund \cite{Haglund}
that for $a,b\ge0$,
\begin{equation}\label{eq:one-block-sum}
    \sum_{0\le t_1\le\cdots\le t_a\le b}z^{t_1+\cdots+t_a} =\frac{(z;z)_{a+b}}{(z;z)_a(z;z)_b}.
\end{equation}
Multiplying \eqref{eq:one-block-sum} over the blocks of $\alpha$ gives
\[
    \sum_{e\in\mathcal E_\alpha}z^{|e|} =\prod_{j=1}^k \frac{(z;z)_{n-p_{j-1}}}{(z;z)_{\alpha_j}(z;z)_{n-p_j}} =\frac{(z;z)_n}{\prod_j(z;z)_{\alpha_j}}.\qedhere
\]
\end{proof}

\subsection{The Frobenius characteristic}
\label{subsec:frobenius}

Finally, we compute the dimensions of the spaces
$\mathcal I_\alpha(Y)$ in terms of Frobenius characteristics and
prove Theorem~\ref{thm:refined-frobenius}.

\begin{definition}\label{def:frobenius}
Let $[Y:S^\rho_\tau]$ denote the multiplicity of $S^\rho_\tau$
in an $\mathscr H$-module $Y$. Define the \emph{Frobenius characteristic}
of $Y$ by
\begin{equation}\label{eq:frobenius}
    \operatorname{Frob}(Y)=\sum_{\rho\vdash n}[Y:S^\rho_\tau]s_\rho(X).
\end{equation}
\end{definition}

Recall from Haglund \cite{Haglund} that for $\rho\vdash n$ and
a weak composition $\alpha$ of $n$,
\begin{equation}\label{eq:ordinary-kostka}
    K_{\rho\alpha}=|\operatorname{SSYT}(\rho,\alpha)|=[X^\alpha]s_\rho(X).
\end{equation}

For a weak composition $\alpha$ of $n$, let $\mathscr H_\alpha$
be the unital subalgebra of $\mathscr H$ generated by the $T_i$
with $i$ internal to $\alpha$, and let $\Bbbk_\tau$ be its
one-dimensional module on which these generators act by $\tau$.
We denote the \emph{permutation module} by
$M^\alpha=\mathscr H\otimes_{\mathscr H_\alpha}\Bbbk_\tau$.
The superscript distinguishes $M^\alpha$ from the integer $M$
in Section~\ref{sec:odd-fillings}.

\begin{lemma}\label{lem:frobenius-invariants}
Let $\alpha$ be a weak composition of $n$ and $Y$ an $\mathscr H$-module.
\begin{enumerate}[(1),leftmargin=*,itemsep=2pt]
    \item We have
    \begin{equation}\label{reciprocity}
        \operatorname{Hom}_{\mathscr H}(M^\alpha,Y)
        \cong\operatorname{Hom}_{\mathscr H_\alpha}(\Bbbk_\tau,Y)
        \cong\mathcal I_\alpha(Y).
    \end{equation}
    \item The decomposition of $M^\alpha$ into simple modules is
    \begin{equation}\label{eq:young-rule}
        M^\alpha\cong\bigoplus_{\rho\vdash n}
        (S^\rho_\tau)^{\oplus K_{\rho\alpha}}.
    \end{equation}
    \item We have
    \begin{equation}\label{eq:frobenius-invariants}
        [X^\alpha]\operatorname{Frob}(Y)=\dim\mathcal I_\alpha(Y).
    \end{equation}
    \item For every $\rho\vdash n$, we have
    \begin{equation}\label{eq:specht-invariants}
        \dim\mathcal I_\alpha(S^\rho_\tau)=K_{\rho\alpha}.
    \end{equation}
\end{enumerate}
\end{lemma}

\begin{proof}
\textup{(1)} For the permutation module
$M^\alpha=\mathscr H\otimes_{\mathscr H_\alpha}\Bbbk_\tau$,
the first isomorphism in \eqref{reciprocity} follows from
Frobenius reciprocity. The second map is evaluation at $1$.

\textup{(2)} Let $\iota$ be the anti-involution fixing the
generators $T_i$. In type $A$, Mathas \cite{Mathas}
identifies the right permutation module with
$\Bbbk_\tau\otimes_{\mathscr H_\alpha}\mathscr H$.
The map $h\otimes1\mapsto1\otimes\iota(h)$ identifies
$M^\alpha$ with this module viewed as a left module via
$\iota$. Thus the Specht filtration of Mathas
\cite[Corollary~4.6]{Mathas} has $K_{\rho\alpha}$ factors
isomorphic to $S^\rho_\tau$. Semisimplicity gives
\eqref{eq:young-rule}.

\textup{(3)} Since $\mathscr H$ is split semisimple,
$\dim\operatorname{Hom}_{\mathscr H}(S^\rho_\tau,Y)=[Y:S^\rho_\tau]$.
Hence
\[
\begin{alignedat}{2}
    \dim\mathcal I_\alpha(Y)
    &=\dim\operatorname{Hom}_{\mathscr H}(M^\alpha,Y)
       &&\quad\text{(by \eqref{reciprocity})}\\
    &=\sum_{\rho\vdash n}K_{\rho\alpha}[Y:S^\rho_\tau]
       &&\quad\text{(by \eqref{eq:young-rule})}\\
    &=[X^\alpha]\sum_{\rho\vdash n}[Y:S^\rho_\tau]s_\rho(X)
       &&\quad\text{(by \eqref{eq:ordinary-kostka})}\\
    &=[X^\alpha]\operatorname{Frob}(Y)
       &&\quad\text{(by \eqref{eq:frobenius})}.
\end{alignedat}
\]

\textup{(4)} Taking $Y=S^\rho_\tau$ in \eqref{eq:frobenius-invariants}
gives \eqref{eq:specht-invariants} by \eqref{eq:frobenius} and
\eqref{eq:ordinary-kostka}.
\end{proof}

\begin{theorem}\label{thm:refined-frobenius}
Let $\mu\vdash n$, $D\subseteq[n-\mu_1]$ and $d\in\{0,\ldots,\binom n2\}$.
For the action on $F_d/F_{d-1}$ induced by the $S_i$ defined in \eqref{eq:S-action},
\begin{equation}\label{eq:refined-frobenius}        
    \operatorname{Frob}(F_d/F_{d-1})=\mathcal H_{d,D}(X).
\end{equation}
In particular, $\mathcal H_{d,D}(X)$ is symmetric.
\end{theorem}

\begin{proof}
Fix a weak composition $\alpha$ of $n$.
Equation~\eqref{eq:fixed-content-dimension} also holds for $d=-1$,
since $F_{-1}=0$ and $d(w)\ge0$. Subtracting the counts for
$d$ and $d-1$ gives
\[
\begin{alignedat}{2}
    {}[X^\alpha]\operatorname{Frob}(F_d/F_{d-1})
    &=\dim\mathcal I_\alpha(F_d/F_{d-1})
       &&\quad\text{(by \eqref{eq:frobenius-invariants})}\\
    &=\dim\mathcal I_\alpha(F_d)-\dim\mathcal I_\alpha(F_{d-1})
       &&\quad\text{(by Lemma~\ref{lem:lift-invariants})}\\
    &=\#\{w\in W_{\alpha,D}:d(w)=d\}
       &&\quad\text{(by \eqref{eq:fixed-content-dimension})}\\
    &=[X^\alpha]\mathcal H_{d,D}(X)
       &&\quad\text{(by Definition~\ref{def:refined-H})}.
\end{alignedat}
\]
Since this holds for every $\alpha$, the two homogeneous
power series of degree $n$ agree.
\end{proof}

\section{Schur coefficients and odd fillings}\label{sec:odd-proof}
In this section we prove Theorem~\ref{thm:refined}, from which
Theorem~\ref{thm:main} follows. We first construct a linear map
$\Phi_\lambda(Y)$ for each $\mathscr H$-module $Y$ and show in
Theorem~\ref{thm:rank} that its rank is the multiplicity of
$S^\lambda_\tau$ in $Y$. In view of
Theorem~\ref{thm:refined-frobenius}, it suffices to compute this
rank for $Y=F_d/F_{d-1}$. We express it as a difference of
dimensions in Theorem~\ref{thm:rank-difference} and identify
the corresponding last positions with the odd fillings of
degree $d$ and descent set $D$.

\subsection{Multiplicities of Specht modules}
\label{subsec:sorting-map}

Let $\alpha=(\alpha_1,\ldots,\alpha_k)$ and $\beta$ be weak
compositions of $n$. Recall from Subsection~\ref{subsec:frobenius} that
$M^\alpha=\mathscr H\otimes_{\mathscr H_\alpha}\Bbbk_\tau$
is the permutation module induced from the one-dimensional
$\mathscr H_\alpha$-module $\Bbbk_\tau$. The generators $T_i$
of $\mathscr H$ act on $M^\alpha$ by left multiplication
on the first factor.

To each row-standard tableau of shape $\alpha$ we associate a word
$a=a_1\cdots a_n\in W_\alpha$ by setting
\[
    a_i=j\iff \text{the entry }i\text{ lies in row }j.
\]
Conversely, given $a\in W_\alpha$, fill row $j$ with the elements
of $\{i:a_i=j\}$ in increasing order. This gives a bijection
between the row-standard tableaux of shape $\alpha$ and the words
in $W_\alpha$.

Let $w_a$ be the permutation obtained by reading rows
$1,\ldots,k$ in succession, each from left to right, and let
$v_a=T_{w_a}\otimes1$, where $T_w=T_{j_1}\cdots T_{j_r}$
for a reduced expression $w=s_{j_1}\cdots s_{j_r}$.
The vectors $v_a$ with $a\in W_\alpha$ form a basis of
$M^\alpha$; see Mathas \cite{MathasBook}.
For $i<j$, the entry $j$ precedes $i$ in $w_a$ precisely
when $a_i>a_j$. Hence
\[
    \ell(w_a)=\#\{(i,j):i<j,\ a_i>a_j\}.
\]

Let $s_i a$ denote the word obtained by interchanging
$a_i$ and $a_{i+1}$. If $a_i\ne a_{i+1}$, then
$w_{s_i a}=s_iw_a$ and
\[
    \ell(w_{s_i a})-\ell(w_a)
    =
    \begin{cases}
        1,&a_i<a_{i+1},\\
        -1,&a_i>a_{i+1}.
    \end{cases}
\]
If $a_i=a_{i+1}$, then $i$ and $i+1$ occupy consecutive
positions $r,r+1$ in the same $\alpha$-block of $w_a$.
Hence $s_iw_a=w_as_r$ and
$\ell(s_iw_a)=\ell(w_a)+1$. Since $r$ is internal to
$\alpha$, we get $T_i v_a=T_{w_a}T_r\otimes1=\tau v_a$.
Combining the three cases, we obtain, as in
Mathas \cite{MathasBook},
\begin{equation}\label{eq:word-action}
    T_i v_a=
    \begin{cases}
        v_{s_i a},&a_i<a_{i+1},\\
        \tau v_a,&a_i=a_{i+1},\\
        (\tau-1)v_a+\tau v_{s_i a},&a_i>a_{i+1}.
    \end{cases}
\end{equation}

For an $\mathscr H$-module $Y$, let
\[
    \mathcal Q_\beta(Y)
    =Y\Big/\sum_{i\text{ internal to }\beta}(T_i+1)Y,
\]
and write $[v]$ for the class of $v\in Y$ in this quotient.

For $a\in W_\alpha$, let $a^\uparrow$ be the word obtained by
arranging the letters in each $\beta$-block in weakly increasing
order.

\begin{lemma}\label{lem:increasing-blocks}
\leavevmode
\begin{enumerate}[(1),leftmargin=*,itemsep=2pt,beginpenalty=10000]
    \item For each $a\in W_\alpha$,
    \begin{equation}\label{eq:sorted-class}
        [v_a]=[v_{a^\uparrow}],\quad
        [v_a]=0\ \text{if a letter occurs more than once in some $\beta$-block}.
    \end{equation}
    \item The classes $[v_a]$ with $a\in W_\alpha$ strictly increasing
    in each $\beta$-block form a basis of $\mathcal Q_\beta(M^\alpha)$.
\end{enumerate}
\end{lemma}

\begin{proof}
\textup{(1)} For $i$ internal to $\beta$, it follows from
\eqref{eq:word-action} that
\[
    (T_i+1)v_a=
    \begin{cases}
        v_a-v_{s_i a},&a_i<a_{i+1},\\
        \tau(v_a-v_{s_i a}),&a_i>a_{i+1},\\
        (1+\tau)v_a,&a_i=a_{i+1},
    \end{cases}
\]
where $-1=1$ in $\Bbbk$.

We first consider the relations arising from $a_i\ne a_{i+1}$.
Since $\tau\ne0$, these relations span the subspace
$
    R=\operatorname{span}_{\Bbbk}
    \{v_a-v_{s_i a}:a\in W_\alpha,\ i\text{ internal to }\beta\}.
$
We claim that
\[
    R=\operatorname{span}_{\Bbbk}
    \{v_a-v_{a^\uparrow}:a\in W_\alpha,\ a\ne a^\uparrow\}.
\]
Indeed, since $(s_i a)^\uparrow=a^\uparrow$, we have
$
    v_a-v_{s_i a}
    =(v_a-v_{a^\uparrow})-(v_{s_i a}-v_{(s_i a)^\uparrow}).
$
Conversely, let $a=a^0,a^1,\ldots,a^m=a^\uparrow$ be the
successive words obtained by sorting each block of $a$ by
adjacent interchanges. Then
$
    v_a-v_{a^\uparrow}
    =\sum_{j=1}^m(v_{a^{j-1}}-v_{a^j})\in R.
$

Thus $[v_a]=[v_{a^\uparrow}]$. If a block has a repeated letter,
then $(a^\uparrow)_i=(a^\uparrow)_{i+1}$ for some $i$ internal to $\beta$.
Hence $(1+\tau)[v_{a^\uparrow}]=0$, which proves
\eqref{eq:sorted-class} since $1+\tau\ne0$.

\textup{(2)} For each $a\ne a^\uparrow$, replace $v_a$ by
$v_a-v_{a^\uparrow}$ and leave the other basis vectors unchanged.
Since $v_a=(v_a-v_{a^\uparrow})+v_{a^\uparrow}$, we obtain
a basis of $M^\alpha$ given by
$
    \{v_a-v_{a^\uparrow}:a\ne a^\uparrow\}
    \cup\{v_a:a=a^\uparrow\}.
$
The first family is a basis of $R$. Hence
$
    \{v_a+R:a=a^\uparrow\}
$
is a basis of $M^\alpha/R$.

It remains to consider the relations arising from
$a_i=a_{i+1}$. In $M^\alpha/R$, we have
$
    (T_i+1)v_a+R=(1+\tau)(v_{a^\uparrow}+R).
$
If $a_i=a_{i+1}$, then $a^\uparrow$ has a repeated letter
in some block. Conversely, if $a=a^\uparrow$ and a letter
occurs more than once in a block, then $a_i=a_{i+1}$ for
some $i$ internal to $\beta$.
Since $1+\tau\ne0$, these relations span exactly the subspace
generated by the basis vectors $v_a+R$ for which some block
of $a$ has a repeated letter. The remaining basis vectors
give the stated basis of $\mathcal Q_\beta(M^\alpha)$.
\end{proof}

\begin{lemma}\label{lem:two-kostka}
For $\lambda,\rho\vdash n$, we have
\begin{equation}\label{eq:quotient-kostka}
    \dim\mathcal Q_{\lambda'}(S^\rho_\tau)=K_{\rho'\lambda'}.
\end{equation}
\end{lemma}

\begin{proof}
Let $X=(x_1,\ldots,x_n)$. A strictly increasing word
$i_1\cdots i_r$ on $[n]$ contributes the monomial
$x_{i_1}\cdots x_{i_r}$ to $e_r(X)$. Taking the product
over the $\lambda'$-blocks, we obtain, for each weak
composition $\alpha$ of $n$ into $n$ parts,
\[
\begin{alignedat}{2}
    [X^\alpha]\prod_{j=1}^{\lambda_1}e_{\lambda'_j}(X)
    &=\dim\mathcal Q_{\lambda'}(M^\alpha)
       &&\quad\text{(by Lemma~\ref{lem:increasing-blocks})}\\
    &=\sum_{\rho\vdash n}K_{\rho\alpha}
       \dim\mathcal Q_{\lambda'}(S^\rho_\tau)
       &&\quad\text{(by \eqref{eq:young-rule})}\\
    &=[X^\alpha]\sum_{\rho\vdash n}
       \dim\mathcal Q_{\lambda'}(S^\rho_\tau)s_\rho(X)
       &&\quad\text{(by \eqref{eq:ordinary-kostka})}.
\end{alignedat}
\]
Comparing Schur coefficients gives
\[
    \dim\mathcal Q_{\lambda'}(S^\rho_\tau)
    =[s_\rho]\prod_{j=1}^{\lambda_1}e_{\lambda'_j}(X)
    =K_{\rho'\lambda'}
\]
by Macdonald \cite{MacdonaldBook}.
\end{proof}

Recall from Macdonald \cite{MacdonaldBook} that
for $\rho,\alpha\vdash n$, with missing parts taken to be zero,
\begin{equation}\label{eq:kostka-order}
    K_{\alpha\alpha}=1,\quad
    K_{\rho\alpha}\ne0\ \Longrightarrow\
    \sum_{i=1}^k\alpha_i\le\sum_{i=1}^k\rho_i\quad(k\ge1).
\end{equation}

\begin{definition}\label{def:sorting-map}
For $\lambda\vdash n$, let $i_1,\ldots,i_u$ be the positions
recorded in Step~\ref{step:sort}, and let
\[
    \mathcal B_\lambda
    =(\tau-1-T_{i_u})\cdots(\tau-1-T_{i_1})\in\mathscr H,
\]
with the empty product equal to $1$.
For an $\mathscr H$-module $Y$, define
\begin{equation}\label{eq:sorting-map}
    \Phi_\lambda(Y)\colon\mathcal I_\lambda(Y)
    \longrightarrow\mathcal Q_{\lambda'}(Y),
    \quad v\longmapsto[\mathcal B_\lambda v].
\end{equation}
\end{definition}

\begin{theorem}\label{thm:rank}
Let $\lambda\vdash n$.
\begin{enumerate}[(1),leftmargin=*,itemsep=2pt,beginpenalty=10000]
    \item For the permutation module $M^\lambda$,
    \begin{equation}\label{eq:rank-permutation}
        \operatorname{rank}\Phi_\lambda(M^\lambda)=1.
    \end{equation}
    \item For every $\rho\vdash n$,
    \begin{equation}\label{eq:rank-simple}
        \operatorname{rank}\Phi_\lambda(S^\rho_\tau)=\delta_{\rho,\lambda}.
    \end{equation}
    \item For every $\mathscr H$-module $Y$,
    \begin{equation}\label{eq:rank-general}
        \operatorname{rank}\Phi_\lambda(Y)=[Y:S^\lambda_\tau].
    \end{equation}
\end{enumerate}
\end{theorem}

\begin{proof}
\textup{(1)} We first prove \eqref{eq:rank-permutation}.
Consider the two words
\[
    a^0=1^{\lambda_1}\cdots\ell^{\lambda_\ell},\quad
    b=(1,\ldots,\lambda'_1)\cdots(1,\ldots,\lambda'_{\lambda_1}).
\]
Both have content $\lambda$, since the number of occurrences
of $r$ in $b$ is $\#\{j:\lambda'_j\ge r\}=\lambda_r$.
If $a\in W_\lambda$ is strictly increasing in each
$\lambda'$-block, then the $j$-th letter of each block is
at least $j$. Thus
\[
    a_i\ge b_i\quad(1\le i\le n),\quad
    \sum_{i=1}^n a_i=\sum_{i=1}^n b_i,
\]
which implies $a=b$. Hence, by Lemma~\ref{lem:increasing-blocks},
$\mathcal Q_{\lambda'}(M^\lambda)=\Bbbk\cdot[v_b]$.
If $[v_a]\ne0$, sorting the $\lambda'$-blocks of $a$ gives
$b$ by \eqref{eq:sorted-class}. Since sorting removes inversions,
\begin{equation}\label{eq:minimum-length}
    [v_a]\ne0\ \Longrightarrow\ \ell(w_a)\ge\ell(w_b).
\end{equation}

It remains to show that $\Phi_\lambda(M^\lambda)(v_{a^0})$
is nonzero. Indeed, $v_{a^0}=1\otimes1$, and for each $i$
internal to $\lambda$,
\[
    T_i v_{a^0}=T_i\otimes1=1\otimes T_i\cdot1=\tau v_{a^0}.
\]
Thus $v_{a^0}\in\mathcal I_\lambda(M^\lambda)$.

\begin{claim}
We have $w_b=w_{\rho_\lambda}^{-1}=s_{i_u}\cdots s_{i_1}$
and $\ell(w_b)=u$.
\end{claim}

\begin{proof}[Proof of the claim]
Since equal letters retain their relative order in
Step~\ref{step:sort}, the original positions of the letters
after sorting give $w_{\rho_\lambda}$. Thus
$s_{i_u}\cdots s_{i_1}=w_{\rho_\lambda}^{-1}$.

For $1\le r\le\ell$ and $1\le j\le\lambda_r$, the $j$-th
letter of block $r$ in $\rho_\lambda$ is the $r$-th occurrence
of $j$. After sorting, it occupies the position of the
$j$-th occurrence of $r$ in $b$. Hence
\[
    w_{\rho_\lambda}^{-1}\biggl(\sum_{t<r}\lambda_t+j\biggr)
    =\sum_{k<j}\lambda'_k+r
    =w_b\biggl(\sum_{t<r}\lambda_t+j\biggr).
\]
This proves $w_b=w_{\rho_\lambda}^{-1}$. As each exchange
removes one inversion of $\rho_\lambda$, we have
$\ell(w_b)=\ell(w_{\rho_\lambda})=u$.
\end{proof}

By the claim, $s_{i_u}\cdots s_{i_1}$ is a reduced expression
for $w_b$. Therefore
$
    T_{i_u}\cdots T_{i_1}v_{a^0}=T_{w_b}\otimes1=v_b.
$
By \eqref{eq:word-action}, each generator $T_i$ increases
length by at most one. Since $\ell(w_{a^0})=0$, we have
\[
    T_{j_k}\cdots T_{j_1}v_{a^0}
    \in\operatorname{span}_{\Bbbk}\{v_a:\ell(w_a)\le k\}
\]
for any $j_1,\ldots,j_k\in[n-1]$.
By \eqref{eq:minimum-length}, all terms in the expansion
of $\mathcal B_\lambda v_{a^0}$ involving fewer than $u$
generators vanish in the quotient. Hence
\[
\begin{alignedat}{2}
    \Phi_\lambda(M^\lambda)(v_{a^0})
    &=[\mathcal B_\lambda v_{a^0}]
        &&\quad\text{(by \eqref{eq:sorting-map})}\\
    &=(-1)^u[T_{i_u}\cdots T_{i_1}v_{a^0}]
        &&\quad\text{(by \eqref{eq:minimum-length})}\\
    &=[v_b]\ne0
        &&\quad\text{(since $-1=1$ in $\Bbbk$)}.
\end{alignedat}
\]
As $\mathcal Q_{\lambda'}(M^\lambda)$ is one-dimensional,
$\operatorname{rank}\Phi_\lambda(M^\lambda)=1$.

\textup{(2)} We next prove \eqref{eq:rank-simple}. Since $\mathcal Q_{\lambda'}$
commutes with direct sums,
\[
\begin{alignedat}{2}
    1&=\dim\mathcal Q_{\lambda'}(M^\lambda)\\
     &=\sum_{\rho\vdash n}K_{\rho\lambda}
       \dim\mathcal Q_{\lambda'}(S^\rho_\tau)
       &&\quad\text{(by \eqref{eq:young-rule})}\\
     &=\sum_{\rho\vdash n}K_{\rho\lambda}K_{\rho'\lambda'}
       &&\quad\text{(by \eqref{eq:quotient-kostka})}.
\end{alignedat}
\]
All summands are nonnegative integers, and the summand
for $\rho=\lambda$ is $1$ by \eqref{eq:kostka-order}.
Thus, by \eqref{eq:specht-invariants} and \eqref{eq:quotient-kostka},
\[
    \dim\mathcal I_\lambda(S^\rho_\tau)
    \dim\mathcal Q_{\lambda'}(S^\rho_\tau)
    =K_{\rho\lambda}K_{\rho'\lambda'}
    =\delta_{\rho,\lambda}.
\]
For $\rho\ne\lambda$, either the domain or the codomain
of $\Phi_\lambda(S^\rho_\tau)$ is zero.

Both $\mathcal I_\lambda$ and $\mathcal Q_{\lambda'}$
commute with direct sums, and $\mathcal B_\lambda$ acts
on each summand. By \eqref{eq:rank-permutation} and \eqref{eq:young-rule},
\[
    1=\operatorname{rank}\Phi_\lambda(M^\lambda)
    =\sum_{\rho\vdash n}K_{\rho\lambda}
      \operatorname{rank}\Phi_\lambda(S^\rho_\tau)
    =\operatorname{rank}\Phi_\lambda(S^\lambda_\tau),
\]
where the last equality follows from $K_{\lambda\lambda}=1$.
This proves \eqref{eq:rank-simple}.

\textup{(3)} For any $\mathscr H$-module $Y$, we have
\[
\begin{alignedat}{2}
    \operatorname{rank}\Phi_\lambda(Y)
    &=\sum_{\rho\vdash n}[Y:S^\rho_\tau]
      \operatorname{rank}\Phi_\lambda(S^\rho_\tau)
      &&\quad\text{(by semisimplicity)}\\
    &=[Y:S^\lambda_\tau]
      &&\quad\text{(by \eqref{eq:rank-simple})}.
\end{alignedat}
\]
\end{proof}

\subsection{The rank as a difference of dimensions}

Fix $\lambda,\mu\vdash n$ and $D\subseteq[n-\mu_1]$.
Recall from \eqref{eq:hecke-FG} that the generator
$T_i$ of $\mathscr H$ acts on $F_j$ by $S_i$ and on $G_j$ by
$\widehat S_i$, where $S_i$ and $\widehat S_i$ are defined in
\eqref{eq:S-action} and \eqref{eq:Shat-action}, respectively.

Let $i_1,\ldots,i_u$ be as in Definition~\ref{def:sorting-map}.
For the action $T_i\mapsto S_i$ on $\Bbbk^\Omega$ and
$\Bbbk^{\Omega_D}$, it follows from \eqref{eq:hecke-adjoint} that
\begin{equation}\label{eq:B-adjoint}
    \mathcal B_\lambda^*
    =(\tau-1-S_{i_1})^*\cdots(\tau-1-S_{i_u})^*
    =\widehat S_{i_1}\cdots\widehat S_{i_u}.
\end{equation}

\begin{definition}\label{def:res}
Let $\operatorname{res}\colon\Bbbk^{\Omega_D}
\longrightarrow\Bbbk^{W_{\lambda,D}}$ be the linear map defined by
\begin{equation}\label{eq:res-sum}
    \operatorname{res}(g)_w
    =\sum_{\substack{T\in\Omega_D\\T\text{ refines }w}}g(T)
    \quad(w\in W_{\lambda,D}).
\end{equation}
For each integer $0\le s\le\binom n2+1$, let
\[
    L_s=\operatorname{res}(G_{s-1}).
\]
For each integer $0\le s\le\binom n2$, let
\begin{equation}\label{eq:E-space}
    E_s=L_s+\operatorname{res}\bigl(
    \mathcal B_\lambda^*\mathcal I_{\lambda'}(G_s)\bigr).
\end{equation}
\end{definition}

By \eqref{eq:word-coordinates}, we may regard
$\mathcal I_\lambda(F_j)$ as a subspace of
$\Bbbk^{W_{\lambda,D}}$ by writing
$f(w)=f(\operatorname{std}(w))$ for $w\in W_{\lambda,D}$.
For $J=\Omega_D$ or $W_{\lambda,D}$, we write
$\langle f,g\rangle_J$ for the pairing defined in
\eqref{eq:orthogonal-complement}.

\begin{lemma}\label{lem:L-annihilator}
\leavevmode
\begin{enumerate}[(1),leftmargin=*,itemsep=2pt,beginpenalty=10000]
    \item The map \eqref{eq:word-coordinates} identifies
    $\mathcal I_\lambda(F_{\binom n2})$ with $\Bbbk^{W_{\lambda,D}}$.
    For $f\in\mathcal I_\lambda(F_{\binom n2})$ and $g\in\Bbbk^{\Omega_D}$,
    \begin{equation}\label{eq:res-pairing}
        \langle f,g\rangle_{\Omega_D}
        =\langle f,\operatorname{res}(g)\rangle_{W_{\lambda,D}}.
    \end{equation}
    \item For each integer $0\le s\le\binom n2+1$, we have
    \begin{equation}\label{eq:L-annihilator}
        L_s^\perp=\mathcal I_\lambda(F_{\binom n2-s})
        \quad\text{in }\Bbbk^{W_{\lambda,D}}.
    \end{equation}
\end{enumerate}
\end{lemma}

\begin{proof}
\textup{(1)} For $d=\binom n2$, we have
\[
\begin{alignedat}{2}
    \dim\mathcal I_\lambda(F_{\binom n2})
    &=\#\{w\in W_{\lambda,D}:d(w)\le\binom n2\}
       &&\quad\text{(by \eqref{eq:fixed-content-dimension})}\\
    &=|W_{\lambda,D}|
       &&\quad\text{(by \eqref{eq:budget})}.
\end{alignedat}
\]
Thus the injection in \eqref{eq:word-coordinates} is an
isomorphism for $d=\binom n2$, and
$
    \mathcal I_\lambda(F_{\binom n2})
    =\Bbbk^{W_{\lambda,D}}
$.

Let $f\in\mathcal I_\lambda(F_{\binom n2})$ and
$g\in\Bbbk^{\Omega_D}$. For each $T\in\Omega_D$, let
$w\in W_\lambda$ be the filling obtained by replacing each
label in the $a$-th $\lambda$-block by $a$. By
\eqref{eq:refinement-restriction}, we have
\[
    D(w)\subseteq D,\quad
    f(T)=
    \begin{cases}
        f(\operatorname{std}(w)),&D(w)=D,\\
        0,&D(w)\subsetneq D.
    \end{cases}
\]
Grouping the terms in $\langle f,g\rangle_{\Omega_D}$
according to $w$, we obtain
\[
\begin{aligned}
    \langle f,g\rangle_{\Omega_D}
    &=\sum_{T\in\Omega_D}f(T)g(T)
    =\sum_{w\in W_{\lambda,D}}f(\operatorname{std}(w))
       \sum_{\substack{T\in\Omega_D\\T\text{ refines }w}}g(T)\\
    &=\sum_{w\in W_{\lambda,D}}f(w)\operatorname{res}(g)_w
    =\langle f,\operatorname{res}(g)\rangle_{W_{\lambda,D}}.
\end{aligned}
\]

\textup{(2)} By \eqref{eq:res-pairing},
\[
\begin{aligned}
    f\in L_s^\perp
    &\iff \langle f,\operatorname{res}(g)\rangle_{W_{\lambda,D}}=0
           \quad\text{for all }g\in G_{s-1}\\
    &\iff \langle f,g\rangle_{\Omega_D}=0
           \quad\text{for all }g\in G_{s-1}\\
    &\iff f\in G_{s-1}^\perp
     =F_{\binom n2-s},
\end{aligned}
\]
where the last equality follows from \eqref{eq:FG-orthogonal}.
Consequently,
\[
    L_s^\perp
    =\mathcal I_\lambda(F_{\binom n2})\cap F_{\binom n2-s}
    =\mathcal I_\lambda(F_{\binom n2-s}). 
\]
\end{proof}

\begin{theorem}\label{thm:rank-difference}
Let $d$ and $s$ be nonnegative integers with $d+s=\binom n2$.
\begin{enumerate}[(1),leftmargin=*,itemsep=2pt,beginpenalty=10000]
    \item We have
    \begin{equation}\label{eq:rank-inclusions}
        L_s\subseteq E_s\subseteq L_{s+1}.
    \end{equation}
    \item The rank of $\Phi_\lambda(F_d/F_{d-1})$ is given by
    \begin{equation}\label{eq:rank-difference}
        \dim E_s-\dim L_s
        =\operatorname{rank}\Phi_\lambda(F_d/F_{d-1})
        =[s_\lambda]\mathcal H_{d,D}(X).
    \end{equation}
\end{enumerate}
\end{theorem}

\begin{proof}
\textup{(1)} By \eqref{eq:B-adjoint} and \eqref{eq:hecke-FG}, we have
$
    \mathcal B_\lambda^*\mathcal I_{\lambda'}(G_s)
    \subseteq\mathcal B_\lambda^*G_s\subseteq G_s.
$
Since $G_{s-1}\subseteq G_s$ by Definition~\ref{def:FG},
it follows that
\[
    L_s\subseteq E_s
       =\operatorname{res}\bigl(G_{s-1}
         +\mathcal B_\lambda^*\mathcal I_{\lambda'}(G_s)\bigr)
       \subseteq\operatorname{res}(G_s)=L_{s+1}.
\]

\textup{(2)} We compute the dual of $\Phi_\lambda(F_d/F_{d-1})$.
Recall that for subspaces $U\subseteq V\subseteq\Bbbk^J$, we have
\[
    (V/U)^*\cong U^\perp/V^\perp,\quad
    \langle f+U,g+V^\perp\rangle=\langle f,g\rangle_J.
\]
Moreover,
\[
\begin{alignedat}{2}
    \mathcal I_\lambda(F_d/F_{d-1})
    &\cong\mathcal I_\lambda(F_d)/\mathcal I_\lambda(F_{d-1})
       &&\quad\text{(by Lemma~\ref{lem:lift-invariants})}\\
    &=L_s^\perp/L_{s+1}^\perp
       &&\quad\text{(by \eqref{eq:L-annihilator})}.
\end{alignedat}
\]
Taking duals with respect to \eqref{eq:orthogonal-complement}
on $\Bbbk^{W_{\lambda,D}}$ gives
\[
    \mathcal I_\lambda(F_d/F_{d-1})^*
    \cong (L_s^\perp/L_{s+1}^\perp)^*
    \cong L_{s+1}/L_s.
\]

On $\Bbbk^{\Omega_D}$, \eqref{eq:FG-orthogonal} gives
\[
    (F_d/F_{d-1})^*
    \cong F_{d-1}^\perp/F_d^\perp
    =G_s/G_{s-1}.
\]
By the definition of $\mathcal Q_{\lambda'}$, we have
\[
    \mathcal Q_{\lambda'}(F_d/F_{d-1})
    \cong
    F_d\Big/
    \biggl(F_{d-1}+
    \sum_{i\text{ internal to }\lambda'}(S_i+1)F_d\biggr).
\]
Since $(V/U)^*\cong U^\perp/V^\perp$ for $U\subseteq V$
and $F_{d-1}^\perp=G_s$, $F_d^\perp=G_{s-1}$ by
\eqref{eq:FG-orthogonal}, it follows that
\[
    \mathcal Q_{\lambda'}(F_d/F_{d-1})^*
    \cong
    \biggl(G_s\cap
    \bigcap_{i\text{ internal to }\lambda'}
    \bigl((S_i+1)F_d\bigr)^\perp\biggr)
    \Big/G_{s-1}.
\]

Let $g\in G_s$ and let $i$ be internal to $\lambda'$.
By \eqref{eq:hecke-adjoint}, for every $f\in F_d$,
\[
    \langle(S_i+1)f,g\rangle_{\Omega_D}
    =\langle f,(\tau\operatorname{Id}-\widehat S_i)g
    \rangle_{\Omega_D}.
\]
Hence
\[
    g\in\bigl((S_i+1)F_d\bigr)^\perp
    \iff \tau g-\widehat S_i g\in F_d^\perp
    \iff \tau g-\widehat S_i g\in G_{s-1}
    \iff \widehat S_i(g+G_{s-1})
           =\tau(g+G_{s-1}).
\]
Since $T_i$ acts on $G_s/G_{s-1}$ by $\widehat S_i$,
Definition~\ref{def:block-invariants} gives
\[
    \mathcal Q_{\lambda'}(F_d/F_{d-1})^*
    \cong\mathcal I_{\lambda'}(G_s/G_{s-1}).
\]

By Lemma~\ref{lem:lift-invariants}, every element of
$\mathcal I_\lambda(F_d/F_{d-1})$ and
$\mathcal I_{\lambda'}(G_s/G_{s-1})$ can be written as
$f+F_{d-1}$ and $g+G_{s-1}$, respectively, with
$f\in\mathcal I_\lambda(F_d)$ and $g\in\mathcal I_{\lambda'}(G_s)$.
For such $f$ and $g$, we have
\[
\begin{alignedat}{2}
    \bigl\langle f+F_{d-1},
      \Phi_\lambda(F_d/F_{d-1})^*(g+G_{s-1})\bigr\rangle
    &\quad=\bigl\langle\Phi_\lambda(F_d/F_{d-1})(f+F_{d-1}),
                   g+G_{s-1}\bigr\rangle\\
    &\quad=\langle\mathcal B_\lambda f,g\rangle_{\Omega_D}
       &&\quad\text{(by \eqref{eq:sorting-map})}\\
    &\quad=\langle f,\mathcal B_\lambda^*g\rangle_{\Omega_D}\\
    &\quad=\langle f,\operatorname{res}(\mathcal B_\lambda^*g)
             \rangle_{W_{\lambda,D}}
       &&\quad\text{(by \eqref{eq:res-pairing})}.
\end{alignedat}
\]

Since this holds for every $f\in\mathcal I_\lambda(F_d)$,
we obtain
\[
    \Phi_\lambda(F_d/F_{d-1})^*(g+G_{s-1})
    =\operatorname{res}(\mathcal B_\lambda^*g)+L_s.
\]
The right-hand side is independent of the choice of $g$, since
$\operatorname{res}(\mathcal B_\lambda^*G_{s-1})\subseteq L_s$.
Thus, by \eqref{eq:E-space},
\[
    \operatorname{im}\bigl(\Phi_\lambda(F_d/F_{d-1})^*\bigr)
    =\frac{L_s+\operatorname{res}\bigl(
       \mathcal B_\lambda^*\mathcal I_{\lambda'}(G_s)\bigr)}{L_s}
    =E_s/L_s.
\]

Since a linear map and its dual have the same rank, we have
\[
\begin{alignedat}{2}
    \dim E_s-\dim L_s
    &=\dim(E_s/L_s)
     =\operatorname{rank}\Phi_\lambda(F_d/F_{d-1})\\
    &=[F_d/F_{d-1}:S^\lambda_\tau]
       &&\quad\text{(by \eqref{eq:rank-general})}\\
    &=[s_\lambda]\mathcal H_{d,D}(X)
       &&\quad\text{(by \eqref{eq:refined-frobenius})}.
\end{alignedat} 
\]
\end{proof}

\subsection{Proof of Theorem~\ref{thm:refined}}
\label{subsec:incidence-proof}

Let $0\le d\le\binom n2$ and $s=\binom n2-d$.
We shall show that the odd fillings of degree $d$ in
$W_{\lambda,D}$ are precisely the elements of
$\operatorname{Last}(E_s)\setminus\operatorname{Last}(L_s)$.
The desired Schur coefficient then follows from
\eqref{eq:rank-difference}.

Recall from Definition~\ref{def:column-cost} that for each
color $z\in\mathbb Z/M\mathbb Z$, the columns of the incidence
table $A$ and their costs are given by
\[
\begin{alignedat}{2}
    (L,e,z),\quad e&\in\mathcal E_{(1^n)},
    &\quad \operatorname{cost}(L,e,z)&=1+|e|,\\
    (U,e,z),\quad e&\in\mathcal E_{\lambda'},
    &\quad \operatorname{cost}(U,e,z)&=|e|.
\end{alignedat}
\]
Let $\mathcal C_s$ be the set of columns of cost at most $s$
and let $\mathcal S\subseteq\mathcal C_s$.

Fix a row type $R\in\{O,L,U\}$ and a word $w$ of this type
as in Definition~\ref{def:row-flag}. We consider together the
$M$ rows $(R,w,c)$ as $c$ ranges over $\mathbb Z/M\mathbb Z$.
Write $A_{(R,w,c),C}$ for the entry of $A$ in row $(R,w,c)$
and column $C$.

Recall from \eqref{eq:placement-color} that a placement of
color $z$ on $w$ determines a residue
\[
    b=z+\sum_{u\in\mu}B(u)e(u)\pmod M.
\]
If the placement arises from column $C$, it contributes $1$
to each of the entries $A_{(R,w,b),C}$ and $A_{(R,w,b+h),C}$.

Let $b_1,\ldots,b_m$ be the residues obtained from all
placements on $w$ prescribed for rows of type $R$ by the
columns in $\mathcal S$, counted with multiplicity.
For each $c\in\mathbb Z/M\mathbb Z$, we therefore have
\begin{equation}\label{eq:placement-count}
    \sum_{C\in\mathcal S}A_{(R,w,c),C}
    =\#\{j:b_j=c\}+\#\{j:b_j=c-h\}.
\end{equation}

\begin{definition}\label{def:column-sum}
For $\mathcal S\subseteq\mathcal C_s$, with $b_1,\ldots,b_m$
as in \eqref{eq:placement-count}, define
\begin{equation}\label{eq:column-sum}
    A_{\mathcal S}(R,w)=\sum_{j=1}^m\tau^{b_j}\in\Bbbk.
\end{equation}
\end{definition}

\begin{lemma}\label{lem:color-value}
For $\varepsilon\in\mathbb F_2$, we have
\begin{equation}\label{eq:row-parity}
    \sum_{c=0}^{M-1}
    \biggl(\sum_{C\in\mathcal S}A_{(R,w,c),C}\biggr)v^c
    =\varepsilon(1+v^h)\ \text{in }\mathbb F_2[v]
    \iff A_{\mathcal S}(R,w)=\varepsilon.
\end{equation}
\end{lemma}

\begin{proof}
Take $0\le b_j<M$ for each $j$. By \eqref{eq:placement-count}, we have
\[
\begin{aligned}
    \sum_{c=0}^{M-1}
    \biggl(\sum_{C\in\mathcal S}A_{(R,w,c),C}\biggr)v^c
    &=\sum_{c=0}^{M-1}
      \bigl(\#\{j:b_j=c\}+\#\{j:b_j\equiv c-h\pmod M\}\bigr)v^c\\
    &\equiv\sum_{j=1}^m(v^{b_j}+v^{b_j+h})\\
    &=(1+v^h)\sum_{j=1}^m v^{b_j}
      \pmod{v^M-1}.
\end{aligned}
\]

First suppose that the polynomial equality in
\eqref{eq:row-parity} holds. Since $\tau^M=1$, evaluating
at $v=\tau$ gives
\[
    \varepsilon(1+\tau^h)
    =(1+\tau^h)\sum_{j=1}^m\tau^{b_j}
    =(1+\tau^h)A_{\mathcal S}(R,w).
\]
By Lemma~\ref{lem:field}, $\tau$ has order $3h$, so
$1+\tau^h\ne0$. Thus $A_{\mathcal S}(R,w)=\varepsilon$.

Conversely, suppose that $A_{\mathcal S}(R,w)=\varepsilon$.
By \eqref{eq:column-sum} and the definition of $\Bbbk$,
\[
    1+v^h+v^{2h}\mid\sum_{j=1}^m v^{b_j}-\varepsilon.
\]
Multiplying by $1+v^h$ and using
$(1+v^h)(1+v^h+v^{2h})=v^M-1$ in $\mathbb F_2[v]$, we obtain
\[
    \sum_{c=0}^{M-1}
    \biggl(\sum_{C\in\mathcal S}A_{(R,w,c),C}\biggr)v^c
    \equiv\varepsilon(1+v^h)\pmod{v^M-1}.
\]
Both polynomials have degree less than $M$, so they are equal.
\end{proof}

Consider all rows $(R,y,c)$ with $R\in\{L,U\}$,
$D^+(y)>D$ and $c\in\mathbb Z/M\mathbb Z$.
By \eqref{eq:row-parity} with $\varepsilon=0$, the row
sums over $\mathcal S$ are even for all these rows
simultaneously if and only if
\begin{equation}\label{eq:larger-sets}
    A_{\mathcal S}(R,y)=0
    \quad\text{for }R\in\{L,U\}\text{ and }D^+(y)>D.
\end{equation}

For $\mathcal S\subseteq\mathcal C_s$, let
\begin{equation}\label{eq:two-polynomials}
    g_L=\sum_{(L,e,z)\in\mathcal S}\tau^z x_1^{e_1}\cdots x_n^{e_n},
    \quad
    g_U=\sum_{(U,e,z)\in\mathcal S}\tau^z
        m_e^{\lambda'}(x_1,\ldots,x_n).
\end{equation}
We use the same notation for their evaluations on $\Omega$
at the points $\mathbf x(T)$ of \eqref{eq:filling-coordinates}.

\begin{lemma}\label{lem:higher-flags}
\leavevmode
\begin{enumerate}[(1),leftmargin=*,itemsep=2pt,beginpenalty=10000]
    \item Condition \eqref{eq:larger-sets} holds if and only if
    \begin{equation}\label{eq:larger-vanishing}
            g_L(T)=g_U(T)=0
            \quad\text{for every }T\in\Omega\text{ with }D(T)>D.
    \end{equation}

    \item Let $V=\{f\in\mathcal P_s:f(T)=0\text{ whenever }D(T)>D\}$.
    For $f\in V$ and $1\le i<n$, we have
    \begin{equation}\label{eq:upper-restriction}
        \widehat S_i f\in V,\quad
        (\widehat S_i f)|_{\Omega_D}=\widehat S_i(f|_{\Omega_D}).
    \end{equation}
    Thus, for the action $T_i\mapsto\widehat S_i$, restriction
    to $\Omega_D$ gives a surjective $\mathscr H$-module map
    $\pi\colon V\to G_s$.

    \item We have
    \begin{equation}\label{eq:restricted-pairs}
        \bigl\{(g_L|_{\Omega_D},g_U|_{\Omega_D}):
        \mathcal S\subseteq\mathcal C_s\text{ satisfies }\eqref{eq:larger-sets}\bigr\}
        =G_{s-1}\times\mathcal I_{\lambda'}(G_s).
    \end{equation}
\end{enumerate}
\end{lemma}

\begin{proof}
\textup{(1)} Fix a refinement $T$ of $y\in W_{\lambda'}$.
For a column $(U,e,z)$, each placement of $e$ on $y$
determines a rearrangement $e'$ of $e$ within the
$\lambda'$-blocks by
\[
    e'_j=e(u_{p_j(T)})\quad(1\le j\le n).
\]
Indeed, the labels in the $a$-th block occupy precisely the
boxes containing $a$ in $y$. The inverse is given by
$e(u)=e'_{T(u)}$. Since equal exponents in a block are
indistinguishable, each distinct rearrangement occurs once.
For the corresponding placement, we have
\[
\begin{alignedat}{2}
    \tau^z\prod_{j=1}^n x_j(T)^{e'_j}
    &=\tau^{z+\sum_{j=1}^n B(u_{p_j(T)})e'_j}
       &&\quad\text{(by \eqref{eq:filling-coordinates})}\\
    &=\tau^{z+\sum_{u\in\mu}B(u)e(u)}=\tau^b
       &&\quad\text{(by \eqref{eq:placement-color})}.
\end{alignedat}
\]
For a column $(L,e,z)$, the unique placement on $T$ has
$e(u)=e_{T(u)}$. Hence, by \eqref{eq:column-sum},
\eqref{eq:block-monomial} and \eqref{eq:two-polynomials},
\[
    A_{\mathcal S}(L,T)
    =\sum_{(L,e,z)\in\mathcal S}\tau^z
       \prod_{j=1}^n x_j(T)^{e_j}=g_L(T),\quad
    A_{\mathcal S}(U,y)
    =\sum_{(U,e,z)\in\mathcal S}\tau^z
       m_e^{\lambda'}(\mathbf x(T))=g_U(T).
\]
In particular, $g_U(T)$ is independent of the choice of
refinement of $y$.

First suppose that \eqref{eq:larger-sets} holds.
Let $T\in\Omega$ with $D(T)>D$, and let $y\in W_{\lambda'}$
be obtained from $T$ by replacing each label in the $j$-th
$\lambda'$-block by $j$. By \eqref{eq:descent-extrema},
$D(T)\subseteq D^+(y)$. If the two sets differ, the least
element of their symmetric difference belongs to $D^+(y)$.
Hence, by Definition~\ref{def:tableau-D},
$D^+(y)\ge D(T)=D^+(T)>D$.
It follows from \eqref{eq:larger-sets} that
\[
    g_L(T)=A_{\mathcal S}(L,T)=0,\quad
    g_U(T)=A_{\mathcal S}(U,y)=0.
\]

Conversely, suppose that $g_L(T)=g_U(T)=0$ whenever $D(T)>D$.
For type $L$ the assertion follows from $D^+(T)=D(T)$.
For $y\in W_{\lambda'}$ with $D^+(y)>D$, choose the refinement
$T$ in which the labels of each block occur in decreasing order.
Then
\[
    D(T)=D^+(y)>D,\quad A_{\mathcal S}(U,y)=g_U(T)=0
\]
by \eqref{eq:descent-extrema}. This proves \eqref{eq:larger-sets}.

\textup{(2)} Let $f\in V$. In \eqref{eq:Shat-action}, the
coefficient of $f(s_iT)$ vanishes if $D(s_iT)<D(T)$ by
\eqref{eq:hecke-descent}, and $f(s_iT)=0$ if $D(s_iT)>D$.
Thus the term involving $f(s_iT)$ can be nonzero only if
$D(T)\le D(s_iT)\le D$.

If $D(T)>D$, both terms in \eqref{eq:Shat-action} vanish.
If $D(T)=D$, only values of $f$ on $\Omega_D$ occur.
Together with \eqref{eq:hecke-P}, this gives \eqref{eq:upper-restriction},
as in \eqref{eq:hecke-restriction}. In particular,
$\pi(\widehat S_i f)=\widehat S_i\pi(f)$, and
$\pi(V)=G_s$ by Definition~\ref{def:FG}.

\textup{(3)} First let $\mathcal S$ run over all subsets of
$\mathcal C_s$. For fixed $R\in\{L,U\}$ and $e$ with
$\operatorname{cost}(R,e,0)\le s$, the coefficient in
\eqref{eq:two-polynomials} is $\sum_{z:(R,e,z)\in\mathcal S}\tau^z$.
Since $\Bbbk=\mathbb F_2[v]/(1+v^h+v^{2h})$, each element
of $\Bbbk$ has a unique expression
\[
    \sum_{z=0}^{2h-1}\varepsilon_z\tau^z,
    \quad \varepsilon_z\in\mathbb F_2.
\]
To make the coefficient in \eqref{eq:two-polynomials} equal to a given
element of $\Bbbk$, take the columns $(R,e,z)$ with
$0\le z<2h$ and $\varepsilon_z=1$. This is possible since
$2h<M$ and the cost is independent of $z$. The choices for
distinct pairs $(R,e)$ are independent.

By Definition~\ref{def:column-cost}, the bounds on $|e|$ are
$s-1$ for type $L$ and $s$ for type $U$. Since $(1^n)$ has
no internal indices and $m_e^{(1^n)}=x_1^{e_1}\cdots x_n^{e_n}$,
\eqref{eq:block-basis} gives, after evaluation,
\[
\begin{aligned}
    \{g_L:\mathcal S\subseteq\mathcal C_s\}
    &=\operatorname{span}_{\Bbbk}
       \{m_e^{(1^n)}:e\in\mathcal E_{(1^n)},\ |e|\le s-1\}
      =\mathcal P_{s-1},\\
    \{g_U:\mathcal S\subseteq\mathcal C_s\}
    &=\operatorname{span}_{\Bbbk}
       \{m_e^{\lambda'}:e\in\mathcal E_{\lambda'},\ |e|\le s\}
      =\mathcal I_{\lambda'}(\mathcal P_s).
\end{aligned}
\]
For $s=0$ there are no columns of type $L$, so $g_L=0$
and $\mathcal P_{-1}=0$.

Now impose \eqref{eq:larger-sets}. By \eqref{eq:larger-vanishing}
and Definition~\ref{def:FG}, the restrictions of $g_L$ to
$\Omega_D$ give precisely $G_{s-1}$. For type $U$, the
functions $g_U$ range over
$V\cap\mathcal I_{\lambda'}(\mathcal P_s)=\mathcal I_{\lambda'}(V)$.
By \eqref{eq:upper-restriction} and Definition~\ref{def:FG}, we have an exact sequence of
$\mathscr H$-modules
\[
    0\longrightarrow\ker\pi\longrightarrow V
    \xrightarrow{\pi}G_s\longrightarrow0.
\]
Applying Lemma~\ref{lem:lift-invariants}, we obtain
\[
    0\longrightarrow\mathcal I_{\lambda'}(\ker\pi)
    \longrightarrow\mathcal I_{\lambda'}(V)
    \xrightarrow{\pi}\mathcal I_{\lambda'}(G_s)\longrightarrow0.
\]
In particular, $\pi(\mathcal I_{\lambda'}(V))=\mathcal I_{\lambda'}(G_s)$.
Since the two vanishing conditions in \eqref{eq:larger-vanishing}
involve disjoint sets of columns, the restrictions of $g_L$
and $g_U$ can be chosen independently.
\end{proof}

\begin{lemma}\label{lem:output-values}
\leavevmode
\begin{enumerate}[(1),leftmargin=*,itemsep=2pt,beginpenalty=10000]
    \item For every $\mathcal S\subseteq\mathcal C_s$ and $w\in W_\lambda$,
    \begin{equation}\label{eq:all-refinements}
        A_{\mathcal S}(O,w)
        =\sum_{\substack{T\in\Omega\\T\text{ refines }w}}
          \bigl(g_L(T)+(\mathcal B_\lambda^*g_U)(T)\bigr).
    \end{equation}
    \item If $\mathcal S$ satisfies \eqref{eq:larger-sets}, then
    \begin{equation}\label{eq:output-vanishing}
        A_{\mathcal S}(O,w)=0\quad(w\in W_\lambda,\ D(w)>D).
    \end{equation}
    \item We have
    \begin{equation}\label{eq:output-range}
        \bigl\{(A_{\mathcal S}(O,w))_{w\in W_{\lambda,D}}:
        \mathcal S\subseteq\mathcal C_s\text{ satisfies }
        \eqref{eq:larger-sets}\bigr\}=E_s.
    \end{equation}
\end{enumerate}
\end{lemma}

\begin{proof}
\textup{(1)} We prove \eqref{eq:all-refinements} for each column separately.

A column $(L,e,z)$ contributes the single term
$\tau^z x_1^{e_1}\cdots x_n^{e_n}$ to $g_L$.
For a column $(U,e,z)$, the monomials in $\tau^z m_e^{\lambda'}$
give the rearrangements in Step~\ref{step:rearrange}.

Recall from \eqref{eq:polynomial-actions} and \eqref{eq:hecke-evaluation}
that $\operatorname{ev}(p)(T)=p(\mathbf x(T))$ and
\[
    \widehat S_i\operatorname{ev}(p)
    =\operatorname{ev}\bigl(\widehat{\mathcal T}_i(\tau)p\bigr),
    \quad
    \widehat{\mathcal T}_i(\tau)p
    =\tau s_i p+(\tau-1)x_i\frac{p-s_i p}{x_i-x_{i+1}}.
\]
Thus, for $p=\tau^z m_e^{\lambda'}$ and using \eqref{eq:B-adjoint}, we have
\[
    \mathcal B_\lambda^*\operatorname{ev}(p)
    =\widehat S_{i_1}\cdots\widehat S_{i_u}\operatorname{ev}(p)
    =\operatorname{ev}\bigl(
       \widehat{\mathcal T}_{i_1}(\tau)\cdots
       \widehat{\mathcal T}_{i_u}(\tau)p\bigr).
\]

We apply the polynomial operators in the order $i_u,\ldots,i_1$.
At position $i$, the variables other than $x_i,x_{i+1}$ are
unchanged. In characteristic two,
\begin{equation}\label{eq:hat-S-monomial}
\begin{aligned}
    \widehat{\mathcal T}_i(\tau)(\tau^z x_i^a x_{i+1}^{a'})
    &=\tau^{z+1}x_i^{a'}x_{i+1}^a
      +\tau^z(\tau-1)x_i
       \frac{x_i^a x_{i+1}^{a'}-x_i^{a'}x_{i+1}^a}
            {x_i-x_{i+1}}\\
    &=\tau^{z+1}x_i^{a'}x_{i+1}^a
      +\sum_{\min(a,a')<j\le\max(a,a')}
       \sum_{\varepsilon=0}^1
       \tau^{z+\varepsilon}x_i^j x_{i+1}^{a+a'-j}.
\end{aligned}
\end{equation}
For $a\ne a'$, the last equality follows by factoring
$(x_i x_{i+1})^{\min(a,a')}$ out of the numerator and using
\[
    \frac{x_i^k-x_{i+1}^k}{x_i-x_{i+1}}
    =\sum_{j=0}^{k-1}x_i^j x_{i+1}^{k-1-j}
    \quad(k=|a-a'|),
\]
since $-1=1$ in $\Bbbk$. If $a=a'$, the sum in
\eqref{eq:hat-S-monomial} is empty.

The first term in \eqref{eq:hat-S-monomial} exchanges the
exponents and adds $1$ to the color. Each $j$ in the sum gives
two choices of color, $z$ and $z+1$, taken modulo $M$ since
$\tau^M=1$. We count these choices separately. 

It follows by successive application of \eqref{eq:hat-S-monomial}
that, before collecting like terms,
\[
    \widehat{\mathcal T}_{i_1}(\tau)\cdots
    \widehat{\mathcal T}_{i_u}(\tau)(\tau^z m_e^{\lambda'})
    =\sum_{(e',z')}\tau^{z'}x_1^{e'_1}\cdots x_n^{e'_n},
\]
where $(e',z')$ runs over the pairs obtained at the end of
Step~\ref{step:swap}, with multiplicity, before any pair is
discarded.

We now divide each resulting sequence into the blocks of
$\lambda$, as in Section~\ref{ss:table-entries}. For a term
$\tau^z x_1^{e_1}\cdots x_n^{e_n}$ from either type of column,
its contribution to the right-hand side of
\eqref{eq:all-refinements} is
\[
    \sum_{T\text{ refines }w}\tau^z\prod_{j=1}^n x_j(T)^{e_j}
    =\sum_{T\text{ refines }w}
       \tau^{z+\sum_{u\in\mu}B(u)e_{T(u)}}
    \quad\text{(by \eqref{eq:filling-coordinates})}.
\]

Suppose $e_i=e_j$ for some $i<j$ in the same $\lambda$-block.
Interchanging $i$ and $j$ in a refinement $T$ of $w$ gives
another refinement of $w$ with the same weight. Exactly one
of the two satisfies $p_i(T)<p_j(T)$. Thus, by \eqref{eq:equal-exponents},
\[
    \sum_{T\text{ refines }w}\tau^z\prod_{k=1}^n x_k(T)^{e_k}
    =2\sum_{\substack{T\text{ refines }w\\p_i(T)<p_j(T)}}
       \tau^z\prod_{k=1}^n x_k(T)^{e_k}=0.
\]
Here we sum over all refinements of $w$, since interchanging
$i$ and $j$ may change the descent set.

Suppose instead that the exponents in each $\lambda$-block
are distinct. Each refinement $T$ gives a placement by
$e(u)=e_{T(u)}$. Conversely, given a placement, let $T(u)$
be the unique label $j$ satisfying
\[
    p_{w(u)-1}<j\le p_{w(u)},\quad e_j=e(u),
\]
where the $p_a$ are as in \eqref{eq:label-block} for
$\alpha=\lambda$. Each exponent in a block is used once,
so every label occurs exactly once in $T$. These two
assignments are inverse to each other. Hence
\[
\begin{alignedat}{2}
    \sum_{T\text{ refines }w}\tau^z\prod_{j=1}^n x_j(T)^{e_j}
    &=\sum_{\text{placements of }e\text{ on }w}
       \tau^{z+\sum_{u\in\mu}B(u)e(u)}
       &&\quad\text{(by \eqref{eq:filling-coordinates})}\\
    &=\sum_{\text{placements of }e\text{ on }w}\tau^b
       &&\quad\text{(by \eqref{eq:placement-color})}.
\end{alignedat}
\]
Thus the discarded pairs contribute zero, and each remaining
pair contributes the sum of the weights of its placements.
Summing over all columns in $\mathcal S$ gives
\eqref{eq:all-refinements} by \eqref{eq:column-sum}.

\textup{(2)} Suppose that \eqref{eq:larger-sets} holds.
By \eqref{eq:larger-vanishing}, $g_L$ and $g_U$
vanish for $D(T)>D$. In particular, $g_U\in V$. Since
$\widehat S_i V\subseteq V$ by \eqref{eq:upper-restriction},
we have $\mathcal B_\lambda^*g_U\in V$ and
\[
\begin{alignedat}{2}
    (\mathcal B_\lambda^*g_U)|_{\Omega_D}
    &=(\widehat S_{i_1}\cdots\widehat S_{i_u}g_U)|_{\Omega_D}
      &&\quad\text{(by \eqref{eq:B-adjoint})}\\
    &=\widehat S_{i_1}\cdots\widehat S_{i_u}(g_U|_{\Omega_D})
      &&\quad\text{(by \eqref{eq:upper-restriction})}\\
    &=\mathcal B_\lambda^*(g_U|_{\Omega_D})
      &&\quad\text{(by \eqref{eq:B-adjoint})}.
\end{alignedat}
\]
By \eqref{eq:descent-extrema}, every refinement $T$ of $w$
satisfies $D(w)\subseteq D(T)$. Thus only refinements with
$D(w)\le D(T)\le D$ can contribute to \eqref{eq:all-refinements}.
In particular, the sum is zero if $D(w)>D$.

\textup{(3)} Still assuming \eqref{eq:larger-sets}, let
$w\in W_{\lambda,D}$. Only refinements in $\Omega_D$
contribute to \eqref{eq:all-refinements}. Thus
\[
\begin{aligned}
    A_{\mathcal S}(O,w)
    &=\sum_{\substack{T\in\Omega_D\\T\text{ refines }w}}
      \bigl(g_L(T)+(\mathcal B_\lambda^*g_U)(T)\bigr)\\
    &=\operatorname{res}(g_L|_{\Omega_D})_w
      +\operatorname{res}\bigl(\mathcal B_\lambda^*
        (g_U|_{\Omega_D})\bigr)_w
        \quad\text{(by \eqref{eq:res-sum})}.
\end{aligned}
\]
By \eqref{eq:restricted-pairs}, the two restrictions
$g_L|_{\Omega_D}$ and $g_U|_{\Omega_D}$ range independently over
$G_{s-1}$ and $\mathcal I_{\lambda'}(G_s)$, respectively.
Hence the set of all such vectors is
\[
    \operatorname{res}(G_{s-1})
    +\operatorname{res}\bigl(\mathcal B_\lambda^*
       \mathcal I_{\lambda'}(G_s)\bigr)
    =E_s\quad\text{(by \eqref{eq:E-space})}. 
\]
\end{proof}

\begin{proof}[Proof of Theorem~\ref{thm:refined}]
The symmetry of $\mathcal H_{d,D}(X)$ follows from
Theorem~\ref{thm:refined-frobenius}. Recall that $s=\binom n2-d$.
By \eqref{eq:L-annihilator}, \eqref{eq:last-orthogonal} and
\eqref{eq:first-block}, we have
\[
\begin{aligned}
    \operatorname{Last}(L_s)
    &=W_{\lambda,D}\setminus\operatorname{First}(\mathcal I_\lambda(F_d))
      =\{w\in W_{\lambda,D}:d(w)>d\},\\
    \operatorname{Last}(L_{s+1})
    &=W_{\lambda,D}\setminus\operatorname{First}(\mathcal I_\lambda(F_{d-1}))
      =\{w\in W_{\lambda,D}:d(w)\ge d\}.
\end{aligned}
\]
For $d=0$ the second equality follows from $F_{-1}=0$.
Since $L_s\subseteq E_s\subseteq L_{s+1}$ by
\eqref{eq:rank-inclusions}, \eqref{eq:position-inclusions} gives
\[
    \operatorname{Last}(E_s)\setminus\operatorname{Last}(L_s)
    =\{w\in\operatorname{Last}(E_s):d(w)=d\}.
\]

Fix $w\in W_{\lambda,D}$ with $d(w)=d$. We claim that
\begin{equation}\label{eq:odd-position}
    w\text{ is odd}\iff w\in\operatorname{Last}(E_s).
\end{equation}
For $y\in W_\lambda$, standardization assigns consecutive
labels to equal letters of $y$ from left to right.
The list in Definition~\ref{def:row-order}\textup{(3)} is therefore
$
    \bigl(p_n(\operatorname{std}(y)),\ldots,
          p_1(\operatorname{std}(y))\bigr)
$.
For a fixed descent set, Definition~\ref{def:row-order}
orders the rows of type $O$ by increasing lexicographic order
of these lists, while the order on words induced by
Definition~\ref{def:filling-order} uses decreasing lexicographic
order. Thus the two orders are opposite to each other.

Recall also that for the same associated set, the rows of
type $O$ precede those of types $L$ and $U$. In the next
two displays, $T$ ranges over $\Omega$, while $y$ ranges
over $W_{\lambda'}$ for rows of type $U$ and over
$W_\lambda$ for rows of type $O$. Since $0$ is the first
color, we have, for every $c$,
\[
\begin{aligned}
    (L,T,c)\prec(O,w,0)&\iff D(T)>D,\\
    (U,y,c)\prec(O,w,0)&\iff D^+(y)>D,\\
    (O,y,c)\prec(O,w,0)&\iff D(y)>D
        \ \text{or}\ \bigl(D(y)=D\text{ and }y>w\bigr).
\end{aligned}
\]
Thus if one row $(R,y,c)$ precedes $(O,w,0)$, so do all
the rows $(R,y,c')$ with the same $R$ and $y$.

By \eqref{eq:row-parity} with $\varepsilon=0$, we therefore have
\[
\begin{aligned}
    &\sum_{C\in\mathcal S}A_{(R,y,c),C}\equiv0\pmod2
       \quad\text{for every }(R,y,c)\prec(O,w,0)\\
    &\iff
    \begin{cases}
        A_{\mathcal S}(L,T)=0 &\text{if }D(T)>D,\\
        A_{\mathcal S}(U,y)=0 &\text{if }D^+(y)>D,\\
        A_{\mathcal S}(O,y)=0 &\text{if }D(y)>D,\\
        A_{\mathcal S}(O,y)=0 &\text{if }D(y)=D\text{ and }y>w.
    \end{cases}
\end{aligned}
\]
The first two conditions are precisely \eqref{eq:larger-sets}.
They imply the third by \eqref{eq:output-vanishing}.
Thus all preceding rows have even sums if and only if
\eqref{eq:larger-sets} holds and
\[
    A_{\mathcal S}(O,y)=0
    \quad\text{for all }y\in W_{\lambda,D}\text{ with }y>w.
\]

Suppose first that $w$ is odd, and choose $\mathcal S$ as in
Definition~\ref{def:odd}. Since $d(w)=d$, each column in
$\mathcal S$ has cost at most $s$. The sum in row $(O,w,0)$
is odd, so \eqref{eq:row-parity} with $\varepsilon=0$ gives
$A_{\mathcal S}(O,w)\ne0$. Thus
$(A_{\mathcal S}(O,y))_{y\in W_{\lambda,D}}$ is a vector
of $E_s$ with last position $w$ by
\eqref{eq:output-range}.

Conversely, let $f\in E_s$ have last position $w$.
Since $E_s$ is a $\Bbbk$-subspace and $f(w)\ne0$, the function
$f/f(w)$ also belongs to $E_s$ and has the same last position.
By \eqref{eq:output-range}, there is a set
$\mathcal S\subseteq\mathcal C_s$ satisfying
\eqref{eq:larger-sets} and
\[
    A_{\mathcal S}(O,y)=\frac{f(y)}{f(w)}
    \quad(y\in W_{\lambda,D}).
\]
In particular, $A_{\mathcal S}(O,y)=0$ for $y>w$ in
$W_{\lambda,D}$, so all preceding rows have even sums.
At $y=w$ we have $A_{\mathcal S}(O,w)=1$. Comparing constant
terms in \eqref{eq:row-parity} with $\varepsilon=1$ gives
\[
    \sum_{C\in\mathcal S}A_{(O,w,0),C}\equiv1\pmod2.
\]
Each column in $\mathcal S$ has cost at most
$s=\binom n2-d(w)$. Thus $w$ is odd by Definition~\ref{def:odd},
proving \eqref{eq:odd-position}.

It follows that
\[
    \operatorname{Last}(E_s)\setminus\operatorname{Last}(L_s)
    =\{w\in W_{\lambda,D}:d(w)=d,\ w\text{ is odd}\}.
\]
Taking cardinalities, we obtain
\[
\begin{alignedat}{2}
    \#\{w\in W_{\lambda,D}:d(w)=d,\ w\text{ is odd}\}
    &=\dim E_s-\dim L_s
       &&\quad\text{(by \eqref{eq:position-count})}\\
    &=[s_\lambda]\mathcal H_{d,D}(X)
       &&\quad\text{(by \eqref{eq:rank-difference})}.
\end{alignedat} 
\]
\end{proof}

\section{Main proof}
\label{sec:main-proof}

In this section we prove Theorems~\ref{thm:tableau-bijection}
and~\ref{thm:tableau-formula}.

\subsection{Cocharge and the multiplicities of descent sets}
\label{sec:cocharge}

We first show that the degrees of the odd fillings in
$W_\lambda$ have the same distribution as the cocharges of the
standard Young tableaux of shape $\lambda$.

\begin{lemma}\label{lem:cocharge-odd}
For $\lambda,\mu\vdash n$, we have
\begin{equation}\label{eq:cocharge-odd}
    \sum_{T\in\operatorname{SYT}(\lambda)}
        z^{\operatorname{cocharge}(T)}
    =\sum_{\substack{w\in W_\lambda\\w\text{ is odd}}}z^{d(w)}.
\end{equation}
\end{lemma}

\begin{proof}
By Haglund \cite[(1.56)]{Haglund},
\begin{equation}\label{eq:cocharge-specialization}
    (z;z)_n s_\lambda(1,z,z^2,\ldots)
    =\sum_{T\in\operatorname{SYT}(\lambda)}
        z^{\operatorname{cocharge}(T)}.
\end{equation}

For $m\ge1$, the unique standard Young tableau of shape $(m)$
has no descents. By \eqref{eq:cocharge-specialization} with
$\lambda=(m)$, we have
\[
    [x^m]\prod_{j\ge0}\frac{1}{1-xz^j}
    =h_m(1,z,z^2,\ldots)
    =s_{(m)}(1,z,z^2,\ldots)
    =\frac{1}{(z;z)_m}.
\]
For $m=0$, both sides are $1$.

Let $\alpha=(\alpha_1,\ldots,\alpha_k)$ be a weak composition
of $n$. Specializing the Cauchy identity
(see Macdonald \cite{MacdonaldBook})
at $(1,z,z^2,\ldots)$ in the second alphabet gives
\[
\begin{alignedat}{2}
    [X^\alpha]\sum_{\rho\vdash n}
        s_\rho(X)s_\rho(1,z,z^2,\ldots)
    &=[X^\alpha]\prod_{i=1}^k\prod_{j\ge0}
        \frac{1}{1-x_i z^j}\\
    &=\prod_{i=1}^k\frac{1}{(z;z)_{\alpha_i}}\\
    &=\frac{1}{(z;z)_n}\sum_{w\in W_\alpha}z^{d(w)}
        &&\quad\text{(by \eqref{eq:degree-distribution})}.
\end{alignedat}
\]
Only partitions of $n$ contribute to $X^\alpha$, and for
the coefficient of $z^r$ we need only the factors with $j\le r$.

By Definition~\ref{def:refined-H},
\[
    \sum_{w\in W_\alpha}z^{d(w)}
    =[X^\alpha]\sum_{d=0}^{\binom n2}z^d
      \sum_{D\subseteq[n-\mu_1]}\mathcal H_{d,D}(X).
\]
Since this holds for every weak composition $\alpha$ of $n$,
we obtain
\[
    (z;z)_n\sum_{\rho\vdash n}s_\rho(X)s_\rho(1,z,z^2,\ldots)
    =\sum_{d=0}^{\binom n2}z^d
      \sum_{D\subseteq[n-\mu_1]}\mathcal H_{d,D}(X).
\]
Taking the coefficient of $s_\lambda(X)$ gives
\begin{equation}\label{eq:odd-specialization}
\begin{alignedat}{2}
    (z;z)_n s_\lambda(1,z,z^2,\ldots)
    &=\sum_{d=0}^{\binom n2}z^d
      \sum_{D\subseteq[n-\mu_1]}
       [s_\lambda]\mathcal H_{d,D}(X)\\
    &=\sum_{\substack{w\in W_\lambda\\w\text{ is odd}}}z^{d(w)}
       &&\quad\text{(by \eqref{eq:refined-schur})}.
\end{alignedat}
\end{equation}
Comparing \eqref{eq:cocharge-specialization} and
\eqref{eq:odd-specialization} proves \eqref{eq:cocharge-odd}.
\end{proof}

Fix $\mu\vdash n$ and an integer $0\le d\le \binom n2$. Write
$\operatorname{mult}_D(\mathcal D_\lambda)$ for the multiplicity
of $D$ in the multiset of Definition~\ref{def:descent-lists}.

\begin{proposition}\label{prop:tableau-lists}
Let $\lambda\vdash n$ and $D\subseteq[n-\mu_1]$.
\begin{enumerate}[(1),leftmargin=*,itemsep=2pt,beginpenalty=10000]
    \item For any weak composition $\alpha$ of $n$,
    \begin{equation}\label{eq:content-count}
        \#\{w\in W_{\alpha,D}:d(w)=d\}
        =[X^\alpha]\mathcal H_{d,D}(X)
        =\sum_{\rho\vdash n}K_{\rho\alpha}[s_\rho]\mathcal H_{d,D}(X).
    \end{equation}
    \item The multiset $\mathcal D_\lambda$ in
    Definition~\ref{def:descent-lists} is well defined and
    \begin{equation}\label{eq:remaining-multiplicity}
        \operatorname{mult}_D(\mathcal D_\lambda)
        =[s_\lambda]\mathcal H_{d,D}(X)
        =\#\{w\in W_{\lambda,D}:d(w)=d,\ w\text{ is odd}\}.
    \end{equation}
    \item The two lists in Definition~\ref{def:tableau-D} have the same length. In fact,
    \begin{equation}\label{eq:descent-list-size}
        |\mathcal D_\lambda|=\#\{T\in\operatorname{SYT}(\lambda):
        \operatorname{cocharge}(T)=d\}.
    \end{equation}
    \item For every $\rho\vdash n$,
    \begin{equation}\label{eq:tableau-refined}
        \#\{T\in\operatorname{SYT}(\rho):
           \operatorname{cocharge}(T)=d,\ D_\mu(T)=D\}
        =\operatorname{mult}_D(\mathcal D_\rho)
        =[s_\rho]\mathcal H_{d,D}(X).
    \end{equation}
\end{enumerate}
\end{proposition}

\begin{proof}
\textup{(1)} Since $\mathcal H_{d,D}(X)$ is symmetric by
Theorem~\ref{thm:refined-frobenius}, we have
\[
\begin{alignedat}{2}
    \#\{w\in W_{\alpha,D}:d(w)=d\}
    &=[X^\alpha]\mathcal H_{d,D}(X)
       &&\quad\text{(by Definition~\ref{def:refined-H})}\\
    &=\sum_{\rho\vdash n}K_{\rho\alpha}
       [s_\rho]\mathcal H_{d,D}(X)
       &&\quad\text{(by \eqref{eq:ordinary-kostka})}.
\end{alignedat}
\]

\textup{(2)} We prove by induction on the position of $\lambda$ in decreasing
lexicographic order that $\mathcal D_\lambda$ is well defined and
that \eqref{eq:remaining-multiplicity} holds for every $D\subseteq[n-\mu_1]$.
By \eqref{eq:kostka-order}, $K_{\lambda\lambda}=1$ and
$K_{\rho\lambda}=0$ whenever $\rho<_{\mathrm{lex}}\lambda$.
Taking $\alpha=\lambda$ in \eqref{eq:content-count} gives
\begin{equation}\label{eq:initial-multiplicity}
    \#\{w\in W_{\lambda,D}:d(w)=d\}
    =[s_\lambda]\mathcal H_{d,D}(X)
     +\sum_{\rho>_{\mathrm{lex}}\lambda}
       K_{\rho\lambda}[s_\rho]\mathcal H_{d,D}(X).
\end{equation}

For $\lambda=(n)$, there are no deletions and the sum in
\eqref{eq:initial-multiplicity} is empty. Hence
\[
\begin{alignedat}{2}
    \operatorname{mult}_D(\mathcal D_{(n)})
    &=\#\{w\in W_{(n),D}:d(w)=d\}
       &&\quad\text{(by Definition~\ref{def:descent-lists})}\\
    &=[s_{(n)}]\mathcal H_{d,D}(X)
       &&\quad\text{(by \eqref{eq:initial-multiplicity})}\\
    &=\#\{w\in W_{(n),D}:d(w)=d,\ w\text{ is odd}\}
       &&\quad\text{(by \eqref{eq:refined-schur})}.
\end{alignedat}
\]

Now let $\lambda\ne(n)$ and suppose that $\mathcal D_\rho$
is well defined and \eqref{eq:remaining-multiplicity} holds
for every $\rho>_{\mathrm{lex}}\lambda$.
Fix $D\subseteq[n-\mu_1]$. By Definition~\ref{def:descent-lists},
the difference between the initial number of copies of $D$
and the number of copies to be removed is
\[
\begin{alignedat}{2}
    &\quad \quad\#\{w\in W_{\lambda,D}:d(w)=d\}
      -\sum_{\rho>_{\mathrm{lex}}\lambda}
       |\operatorname{SSYT}(\rho,\lambda)|
       \operatorname{mult}_D(\mathcal D_\rho)\\
    &\quad=\#\{w\in W_{\lambda,D}:d(w)=d\}
      -\sum_{\rho>_{\mathrm{lex}}\lambda}
       K_{\rho\lambda}[s_\rho]\mathcal H_{d,D}(X)
       &&\quad\text{(by induction and \eqref{eq:ordinary-kostka})}\\
    &\quad=[s_\lambda]\mathcal H_{d,D}(X)
       &&\quad\text{(by \eqref{eq:initial-multiplicity})}\\
    &\quad=\#\{w\in W_{\lambda,D}:d(w)=d,\ w\text{ is odd}\} \ge0
       &&\quad\text{(by \eqref{eq:refined-schur})}.
\end{alignedat}
\]
Thus there are enough copies of each $D$ for all the deletions.
The multiset $\mathcal D_\lambda$ is therefore well defined,
and the difference above is precisely
$\operatorname{mult}_D(\mathcal D_\lambda)$.
This proves \eqref{eq:remaining-multiplicity} and completes
the induction.

\textup{(3)} Summing over all descent sets, we obtain
\[
\begin{alignedat}{2}
    |\mathcal D_\lambda|
    &=\sum_{D\subseteq[n-\mu_1]}
      \operatorname{mult}_D(\mathcal D_\lambda)
       &&\quad\text{(by definition)}\\
    &=[z^d]\sum_{\substack{w\in W_\lambda\\w\text{ is odd}}}
      z^{d(w)}
       &&\quad\text{(by \eqref{eq:remaining-multiplicity})}\\
    &=[z^d]\sum_{T\in\operatorname{SYT}(\lambda)}
      z^{\operatorname{cocharge}(T)}
       &&\quad\text{(by \eqref{eq:cocharge-odd})}\\
    &=\#\{T\in\operatorname{SYT}(\lambda):
          \operatorname{cocharge}(T)=d\}.
\end{alignedat}
\]

\textup{(4)} By \eqref{eq:descent-list-size}, the two lists in
Definition~\ref{def:tableau-D} have the same length. For shape
$\rho$, counting the indices $i$ with $D_i=D$ gives the first
equality in \eqref{eq:tableau-refined}. The second follows from
\eqref{eq:remaining-multiplicity} with $\lambda=\rho$.
\end{proof}

\subsection{Proofs of Theorems~\ref{thm:tableau-bijection}
and~\ref{thm:tableau-formula}}
\label{sec:tableau-proofs}

We restate Theorem~\ref{thm:tableau-bijection} and prove it by
matching the two sides of \eqref{eq:tableau-map} for each degree and
descent set.

\begin{theorem}[$=$~Theorem~\ref{thm:tableau-bijection}]
\label{thm:paired-later}
Let $\mu\vdash n$ and let $\alpha$ be a weak composition of $n$.
\begin{enumerate}[(1),leftmargin=*,itemsep=2pt,beginpenalty=10000]
    \item There is a bijection
    \[
        \bigsqcup_{\rho\vdash n}
        \bigl(\operatorname{SSYT}(\rho,\alpha)
        \times\operatorname{SYT}(\rho)\bigr)
        \longrightarrow W_\alpha,\quad
        (S,T)\longmapsto w_\mu(S,T)
    \]
    such that, for $w=w_\mu(S,T)$,
    \[
        D(w)=D_\mu(T),\quad
        d(w)=\operatorname{cocharge}(T).
    \]
    \item If $\alpha=\lambda$ is a partition, the bijection can be chosen so
    that, in addition, $T\mapsto w_\mu(S,T)$ maps $\operatorname{SYT}(\lambda)$
    bijectively onto the odd fillings in $W_\lambda$, where $S$ is the
    unique element of $\operatorname{SSYT}(\lambda,\lambda)$.
\end{enumerate}
\end{theorem}

\begin{proof}
\setlength{\abovedisplayskip}{6pt plus 2pt minus 4pt}
\setlength{\belowdisplayskip}{\abovedisplayskip}
\textup{(1)} Fix $\mu$ and $\alpha$. For each integer $0\le d\le \binom n2$ and
$D\subseteq[n-\mu_1]$, list the pairs $(S,T)$ in
\eqref{eq:tableau-map} with
$\operatorname{cocharge}(T)=d$ and $D_\mu(T)=D$.
For each shape $\rho$, the number of choices for $S$ is
$K_{\rho\alpha}$, and the number of choices for $T$ is
$[s_\rho]\mathcal H_{d,D}(X)$ by \eqref{eq:tableau-refined}.
Thus the length of the list is
\[
\begin{alignedat}{2}
    \sum_{\rho\vdash n}K_{\rho\alpha}[s_\rho]\mathcal H_{d,D}(X)
    &=[X^\alpha]\mathcal H_{d,D}(X)
        &&\quad\text{(by \eqref{eq:ordinary-kostka})}\\
    &=\#\{w\in W_{\alpha,D}:d(w)=d\}
        &&\quad\text{(by \eqref{eq:content-count})}.
\end{alignedat}
\]

Order the pairs first by shape, then by the reading word of $T$,
and finally by that of $S$, in increasing lexicographic order
in each case.

Order the words $w\in W_{\alpha,D}$ of degree $d$ by their
standardizations as in Definition~\ref{def:filling-order}.
If $\alpha$ is weakly decreasing, omit any trailing zeros
and call the resulting partition $\lambda$. In this case,
list the odd fillings in $W_\lambda$ of degree $d$ and descent
set $D$ first, keeping the relative order within each group.

Let $(S_1,T_1),\ldots,(S_m,T_m)$ and $w_1,\ldots,w_m$
be the two lists in the above order. Define
\[
    w_\mu(S_j,T_j)=w_j\quad(1\le j\le m).
\]
By the choice of the two lists, we have
\[
    d(w_\mu(S_j,T_j))
    =d(w_j)=d=\operatorname{cocharge}(T_j),\quad
    D(w_\mu(S_j,T_j))
    =D(w_j)=D=D_\mu(T_j).
\]
By \eqref{eq:budget} and \eqref{eq:cocharge}, both $d(w)$ and
$\operatorname{cocharge}(T)$ lie between $0$ and $\binom n2$.
Each pair and each word therefore occurs in exactly one list
as $(d,D)$ varies. This proves \eqref{eq:tableau-map}
and \eqref{eq:tableau-statistics}.

\textup{(2)} When $\alpha=\lambda$ up to trailing zeros, the pairs of
shape $\lambda$ come first, since \eqref{eq:kostka-order} gives
\[
    \operatorname{SSYT}(\rho,\lambda)\ne\emptyset
    \ \Longrightarrow\ \rho\ge_{\mathrm{lex}}\lambda.
\]
Their number is
\[
\begin{alignedat}{2}
    K_{\lambda\lambda}[s_\lambda]\mathcal H_{d,D}(X)
    &=[s_\lambda]\mathcal H_{d,D}(X)
       &&\quad\text{(by \eqref{eq:kostka-order})}\\
    &=\#\{w\in W_{\lambda,D}:d(w)=d,\ w\text{ is odd}\}
       &&\quad\text{(by \eqref{eq:refined-schur})}.
\end{alignedat}
\]
Since the odd fillings also come first, these are precisely the
words paired with tableaux of shape $\lambda$.
Taking the union over all $d$ and $D$, and using
$|\operatorname{SSYT}(\lambda,\lambda)|=1$, we obtain
part \textup{(2)}.
\end{proof}

\begin{proof}[Proof of Theorem~\ref{thm:tableau-formula}]
Let $S$ be the unique tableau in
$\operatorname{SSYT}(\lambda,\lambda)$. By
Theorem~\ref{thm:paired-later}\textup{(2)}, we may choose $w_\mu$ so that
$T\mapsto w_\mu(S,T)$ is a bijection from
$\operatorname{SYT}(\lambda)$ to the odd fillings in $W_\lambda$.
For $w=w_\mu(S,T)$, we have
\[
\begin{alignedat}{2}
    \operatorname{inv}(w)
    &=d(w)-c_\mu(D(w))
       &&\quad\text{(by \eqref{eq:degree-budget})}\\
    &=\operatorname{cocharge}(T)-c_\mu(D_\mu(T))
       &&\quad\text{(by \eqref{eq:tableau-statistics})},\\
    \operatorname{maj}(w)
    &=a_\mu(D(w))
       &&\quad\text{(by \eqref{eq:degree-budget})}\\
    &=a_\mu(D_\mu(T))
       &&\quad\text{(by \eqref{eq:tableau-statistics})}.
\end{alignedat}
\]
Substituting in \eqref{eq:main} gives
\[
\begin{aligned}
    \widetilde K_{\lambda\mu}(q,t)
    &=\sum_{\substack{w\in W_\lambda\\w\text{ is odd}}}
      q^{\operatorname{inv}(w)}t^{\operatorname{maj}(w)}\\
    &=\sum_{T\in\operatorname{SYT}(\lambda)}
      q^{\operatorname{cocharge}(T)-c_\mu(D_\mu(T))}
      t^{a_\mu(D_\mu(T))}.
\end{aligned}
\]
Both exponents are nonnegative integers by
\cite[eq. (18)]{HHL} and
\eqref{eq:maj}, respectively.
\end{proof}

\appendix
\numberwithin{equation}{section}

\section{Proof of Theorem~\ref{thm:first-positions}}
\label{sec:interpolation}

We use the notation of Section~\ref{sec:polynomial-functions}.
In Subsection~\ref{subsec:reduction} we deduce
Theorem~\ref{thm:first-positions} from
Proposition~\ref{prop:separating} by comparing dimensions.
To prove Proposition~\ref{prop:separating}, we first replace
the values $\tau^{B(u)}$ by independent variables and construct
interpolation polynomials on words in
Subsections~\ref{subsec:words} and~\ref{subsec:interpolation-words}.
In Subsection~\ref{subsec:segments} we associate a word to each
filling and specialize the variables to obtain the required
polynomials.

\subsection{Reduction to a separating polynomial}
\label{subsec:reduction}

\begin{proposition}\label{prop:separating}
For every $T\in\Omega$ there is a polynomial
$f_T\in\Bbbk[x_1,\ldots,x_n]$ of degree at most $d(T)$ such that
\[
    f_T(\mathbf x(T))\neq0
    \quad\text{and}\quad
    f_T(\mathbf x(T'))=0\ \text{for every }T'\in\Omega
    \text{ preceding }T.
\]
\end{proposition}

\begin{proof}[Proof of Theorem~\ref{thm:first-positions},
assuming Proposition~\ref{prop:separating}]
Let $-1\le j\le\binom n2$ be an integer. For $T\in\Omega$
with $d(T)\le j$, the function $T'\mapsto f_T(\mathbf x(T'))$
belongs to $\mathcal P_j$ and has first position $T$ by
Proposition~\ref{prop:separating}. Hence
\begin{equation}\label{eq:global-first}
    \{T\in\Omega:d(T)\le j\}
    \subseteq\operatorname{First}(\mathcal P_j).
\end{equation}
In particular,
\[
\begin{alignedat}{2}
    \#\{T\in\Omega:d(T)\le j\}
    &\le |\operatorname{First}(\mathcal P_j)|
       &&\quad\text{(by \eqref{eq:global-first})}\\
    &=\dim\mathcal P_j
       &&\quad\text{(by \eqref{eq:position-count})}.
\end{alignedat}
\]

By \eqref{eq:complement-degree}, the involution $T\mapsto T^c$ of
Section~\ref{sec:polynomial-functions} satisfies
$d(T^c)=\binom n2-d(T)$.
Fix an integer $0\le d\le\binom n2$. This involution gives
\[
    \#\{T\in\Omega:d(T)>d\}
    =\#\{T\in\Omega:d(T)\le\binom n2-d-1\}.
\]
Consequently,
\[
\begin{alignedat}{2}
    |\Omega|
    &=\#\{T\in\Omega:d(T)\le d\}
      +\#\{T\in\Omega:d(T)\le\binom n2-d-1\}\\
    &\le\dim\mathcal P_d+\dim\mathcal P_{\binom n2-d-1}
      &&\quad\text{(by \eqref{eq:global-first} and
      \eqref{eq:position-count})}\\
    &\le\dim\mathcal P_d+\dim\mathcal P_d^\perp
      &&\quad\text{(by \eqref{eq:global-orthogonality})}\\
    &=|\Omega|
      &&\quad\text{(by the nondegeneracy of
      \eqref{eq:orthogonal-complement})}.
\end{alignedat}
\]
Equality holds throughout. Since each count in the first line
is bounded above by the corresponding dimension in the second,
we have $\#\{T\in\Omega:d(T)\le d\}=\dim\mathcal P_d$.
Thus \eqref{eq:global-first} is an equality for $j=d$, that is,
\begin{equation}\label{eq:global-first-equality}
    \operatorname{First}(\mathcal P_d)
    =\{T\in\Omega:d(T)\le d\}.
\end{equation}

Fix $D\subseteq[n-\mu_1]$. We show that
$\operatorname{First}(F_{d,D})
=\operatorname{First}(\mathcal P_d)\cap\Omega_D$.
Suppose $f\in\mathcal P_d$ has first position $T\in\Omega_D$.
By Definition~\ref{def:filling-order}, every $T'$ with $D(T')<D$
precedes $T$. Hence $f|_{\Omega_D}\in F_{d,D}$ and its first
position is $T$.

Conversely, let $T$ be the first position of $g\in F_{d,D}$.
By Definition~\ref{def:FG}, choose $f\in\mathcal P_d$ with
$f|_{\Omega_D}=g$ and $f(T')=0$ whenever $D(T')<D$.
For every $T'$ preceding $T$, we have
\[
    f(T')=
    \begin{cases}
        0,&D(T')<D,\\
        g(T')=0,&D(T')=D.
    \end{cases}
\]
Since $f(T)=g(T)\ne0$, the first position of $f$ is $T$.
By \eqref{eq:global-first-equality}, we obtain
\[
    \operatorname{First}(F_{d,D})
    =\operatorname{First}(\mathcal P_d)\cap\Omega_D
    =\{T\in\Omega_D:d(T)\le d\}.
\]
\end{proof}

\subsection{Words, keys and values}
\label{subsec:words}

To construct $f_T$ we work with independent variables in place of
the values $\tau^{B(u)}$. Let $R=\Bbbk[z_1,\ldots,z_n]$ and
$L=\mu_1$, and fix integers $y_1,\ldots,y_n$. In
Subsection~\ref{subsec:segments} these integers will depend on a
filling.

\begin{definition}\label{def:word-keys}
A \emph{word} of length $b$ is a sequence $v=v_1\cdots v_b$ with
all $v_a\in[n]$. Its \emph{content} is
$\gamma(v)=(\gamma_1,\ldots,\gamma_n)$, where $\gamma_k$ is the
number of letters of $v$ equal to $k$. For $k\in[n]$ and
$c\geq0$, the $(c+1)$-st occurrence of $k$ in a word has the
\emph{key}
\[
    H_k(c)=(y_k+cL,\,k)\in\mathbb Z\times[n].
\]
Keys are compared lexicographically. The \emph{key set} of a
content $\gamma$ is
\[
    K(\gamma)=\{H_k(c):k\in[n],\ 0\le c<\gamma_k\}.
\]
\begin{enumerate}[(1),leftmargin=*,itemsep=1pt]
    \item For distinct contents $\gamma,\gamma'$ with the same sum,
    write $\gamma\lhd\gamma'$ if the least element of the symmetric
    difference $K(\gamma)\triangle K(\gamma')$ belongs to
    $K(\gamma)$.
    \item For distinct words $v,w$ of the same length, let $m$ be
    the largest integer such that $v_1\cdots v_m$ and
    $w_1\cdots w_m$ have different contents. Write $v\lhd w$ if
    $\gamma(v_1\cdots v_m)\lhd\gamma(w_1\cdots w_m)$.
\end{enumerate}
\end{definition}

Distinct pairs $(k,c)$ give distinct keys. Thus $K(\gamma)$
determines $\gamma$, and \textup{(1)} compares the increasing
lists of keys lexicographically. In \textup{(2)} we compare
the sequences
\[
    \bigl(\gamma(v_1\cdots v_b),\gamma(v_1\cdots v_{b-1}),
    \ldots,\gamma(v_1)\bigr)
\]
lexicographically. The contents of two successive prefixes
determine the letter added to the shorter one. Hence both
orders are total.

Let $v$ be a word of length $b$ and let $1\le a\le b$. If the
letter $k=v_a$ occurs $c$ times among $v_1,\ldots,v_{a-1}$, then
$v_a$ is the $(c+1)$-st occurrence of $k$. Its key is $H_k(c)$,
and we give it the \emph{value}
\begin{equation}\label{eq:word-values}
    x_a(v)=\tau^cz_k\in R.
\end{equation}
Thus the successive occurrences of $k$ have the values
$z_k,\tau z_k,\tau^2z_k,\ldots$. After a prefix with content
$\gamma$, the next occurrence of $k$ has key $H_k(\gamma_k)$ and
value $\tau^{\gamma_k}z_k$. Write $\gamma^{(a)}$ for the content of
$v_1\cdots v_{a-1}$, and let
\[
    S_a(v)=\bigl\{k\in[n]:
    H_k\bigl(\gamma^{(a)}_k\bigr)
    <H_{v_a}\bigl(\gamma^{(a)}_{v_a}\bigr)\bigr\}
\]
be the set of letters whose next key is smaller than the key of
$v_a$. Let
\begin{equation}\label{eq:word-diagonal}
    \Delta_v=\prod_{a=1}^b\ \prod_{k\in S_a(v)}
    \bigl(x_a(v)-\tau^{\gamma^{(a)}_k}z_k\bigr).
\end{equation}
For $k\in S_a(v)$ we have $k\ne v_a$, so each factor is a nonzero
linear form in $z_1,\ldots,z_n$. Hence $\Delta_v\neq0$ and
$\deg\Delta_v=\sum_{a=1}^b|S_a(v)|$.

Give $R[x_1,\ldots,x_b]$ the grading in which every $z_k$ and
every $x_a$ has degree $1$. For $0\le b\le n$, let
$\mathcal A_b$ be the $R$-algebra of functions $[n]^b\to R$ of the
form $w\mapsto G(x_1(w),\ldots,x_b(w))$ with
$G\in R[x_1,\ldots,x_b]$. Such a function is
\emph{homogeneous of degree $e$} if $G$ can be chosen homogeneous
of degree $e$. As each $x_a(w)$ is a linear form in the $z_k$, the
values of a homogeneous function of degree $e$ are zero or
homogeneous elements of $R$ of degree $e$.

\subsection{Interpolation on words}
\label{subsec:interpolation-words}

In Lemma~\ref{lem:word-interpolation} we construct an $R$-basis
of $\mathcal A_b$ that is triangular with respect to $\lhd$.
We first construct a basis for a different order and then
interchange adjacent words. Let $\epsilon_k$ denote the $k$-th
unit vector of $\mathbb Z^n$.

\begin{lemma}\label{lem:append}
Let $\gamma\lhd\gamma'$ be contents with the same sum, which is
less than $n$, and let $i,j\in[n]$. If
$\gamma'+\epsilon_j\lhd\gamma+\epsilon_i$, then the linear forms
\[
    \lambda_1=\sum_{k=1}^n
    \bigl(\tau^{\gamma'_k}-\tau^{\gamma_k}\bigr)z_k,
    \quad
    \lambda_2=\tau^{\gamma'_j}z_j-\tau^{\gamma_i}z_i
\]
are nonzero and not proportional. In particular, they are coprime
in $R$.
\end{lemma}

\begin{proof}
The entries of $\gamma$ and $\gamma'$ are less than $n<M$. Since
$\tau$ has order $M$ by Lemma~\ref{lem:field}, the coefficient of
$z_k$ in $\lambda_1$ is nonzero exactly when
$\gamma_k\ne\gamma'_k$. Two distinct contents with the same sum
differ in at least two entries, so the form $\lambda_1$ involves at
least two variables.

Suppose first that $i=j$. If $\gamma_i=\gamma'_i$, then
\[
    K(\gamma+\epsilon_i)=K(\gamma)\cup\{H_i(\gamma_i)\},\quad
    K(\gamma'+\epsilon_i)=K(\gamma')\cup\{H_i(\gamma_i)\}.
\]
The symmetric difference is unchanged, contrary to
$\gamma'+\epsilon_i\lhd\gamma+\epsilon_i$.
Hence $\gamma_i\ne\gamma'_i$, and
$\lambda_2=(\tau^{\gamma'_i}-\tau^{\gamma_i})z_i$ is a nonzero
multiple of a single variable.

Now let $i\ne j$. If $\gamma_k\ne\gamma'_k$ for some
$k\notin\{i,j\}$, the coefficient of $z_k$ is nonzero in
$\lambda_1$ and zero in $\lambda_2$. It remains to rule out
the case in which $\gamma$ and $\gamma'$ differ only at $i$
and $j$. In this case let
$\delta=\gamma_i-\gamma'_i=\gamma'_j-\gamma_j\ne0$.

If $\delta>0$, we have
\[
    K(\gamma)\setminus K(\gamma')
    =\{H_i(c):\gamma'_i\le c<\gamma_i\},\quad
    K(\gamma')\setminus K(\gamma)
    =\{H_j(c):\gamma_j\le c<\gamma'_j\}.
\]
Adding $\epsilon_i$ to $\gamma$ and $\epsilon_j$ to $\gamma'$
adds $H_i(\gamma_i)$ and $H_j(\gamma'_j)$ to the respective
sets. Neither minimum changes, so
$\gamma+\epsilon_i\lhd\gamma'+\epsilon_j$.

If $\delta<0$, we have
\[
    K(\gamma)\setminus K(\gamma')
    =\{H_j(c):\gamma'_j\le c<\gamma_j\},\quad
    K(\gamma')\setminus K(\gamma)
    =\{H_i(c):\gamma_i\le c<\gamma'_i\}.
\]
This time the two additions remove the least key from each
set. If $\delta=-1$, then $\gamma+\epsilon_i=\gamma'+\epsilon_j$.
Otherwise both sets are still nonempty, and their new minima
satisfy
\[
    H_j(\gamma'_j+1)=H_j(\gamma'_j)+(L,0)
    <H_i(\gamma_i)+(L,0)=H_i(\gamma_i+1),
\]
since $\gamma\lhd\gamma'$. Again
$\gamma+\epsilon_i\lhd\gamma'+\epsilon_j$.

Both cases contradict $\gamma'+\epsilon_j\lhd\gamma+\epsilon_i$.
Thus $\lambda_1$ and $\lambda_2$ are nonzero linear forms
that are not proportional, and hence are coprime in $R$.
\end{proof}

\begin{lemma}\label{lem:first-basis}
Let $1\le b\le n$, and let $(F_u)_{u\in[n]^{b-1}}$ be an $R$-basis of
$\mathcal A_{b-1}$ such that each $F_u$ is homogeneous of degree
$\deg\Delta_u$, $F_u(u)=\Delta_u$, and $F_u(u')=0$ for every
$u'\lhd u$. For $u\in[n]^{b-1}$ with content $\gamma$ and
$i\in[n]$, let
\[
    G_{ui}=F_u\prod_{k\in S_b(ui)}
    \bigl(x_b-\tau^{\gamma_k}z_k\bigr).
\]
For words $ui$ and $u'j$ of length $b$, write $u'j\lhd'ui$ if
\begin{enumerate}[(1),leftmargin=*,itemsep=1pt]
    \item $\gamma(u')\lhd\gamma(u)$, or
    \item $\gamma(u')=\gamma(u)=\gamma$ and
    $H_j(\gamma_j)<H_i(\gamma_i)$, or
    \item $\gamma(u')=\gamma(u)$, $j=i$ and $u'\lhd u$.
\end{enumerate}
Then $(G_w)_{w\in[n]^b}$ is an $R$-basis of $\mathcal A_b$.
Each $G_w$ is homogeneous of degree $\deg\Delta_w$ and satisfies
\[
    G_w(w)=\Delta_w,\quad G_w(w')=0\quad(w'\lhd' w).
\]
\end{lemma}

\begin{proof}
For fixed $\gamma$, the keys $H_k(\gamma_k)$ with $k\in[n]$ are
distinct, so $\lhd'$ is a total order on $[n]^b$. We regard a
function on $[n]^{b-1}$ as a function on $[n]^b$ that depends only
on the first $b-1$ letters. In this way
$\mathcal A_{b-1}\subseteq\mathcal A_b$.

The product in the definition of $G_{ui}$ has $|S_b(ui)|$ factors
of degree $1$, so $G_{ui}$ is homogeneous of degree
$\deg\Delta_u+|S_b(ui)|=\deg\Delta_{ui}$. Moreover,
\[
\begin{alignedat}{2}
    G_{ui}(ui)
    &=\Delta_u\prod_{k\in S_b(ui)}
      \bigl(\tau^{\gamma_i}z_i-\tau^{\gamma_k}z_k\bigr)
       &&\quad\text{(by \eqref{eq:word-values})}\\
    &=\Delta_{ui}
       &&\quad\text{(by \eqref{eq:word-diagonal})}.
\end{alignedat}
\]
Let $u'j\lhd'ui$. In cases \textup{(1)} and \textup{(3)},
$u'\lhd u$, so $F_u(u')=0$. In case \textup{(2)},
$j\in S_b(ui)$ and $x_b(u'j)=\tau^{\gamma_j}z_j$.
Thus the factor with $k=j$ vanishes at $u'j$.
In all three cases $G_{ui}(u'j)=0$.

Suppose that $\sum_wc_wG_w=0$ with $c_w\in R$, not all zero, and
let $w$ be the first word in the order $\lhd'$ with $c_w\neq0$.
Evaluating at $w$ gives $c_w\Delta_w=0$, which is impossible
because $R$ is a domain and $\Delta_w\neq0$. Thus the $G_w$ are
linearly independent over $R$.

To prove that the $G_w$ span $\mathcal A_b$, let
\[
    P_u(t)=\prod_{k=1}^n(t-\tau^{\gamma_k}z_k)
    \quad\text{for a word }u\text{ of content }\gamma.
\]
We first show that, for $u$ of length $m\le b-1$, the coefficients of
$P_u(t)$, viewed as functions of $u$, belong to $\mathcal A_m$.
For the empty word, $P_\varnothing(t)=\prod_{k=1}^n(t-z_k)$
has coefficients in $R=\mathcal A_0$.
Appending $i$ to $u$ replaces the root
$x=x_{m+1}(ui)=\tau^{\gamma_i}z_i$ by $\tau x$. Since $P_u(x)=0$,
\[
    P_{ui}(t)
    =(t-\tau x)\frac{P_u(t)}{t-x}
    =P_u(t)+(1-\tau)x\,\frac{P_u(t)-P_u(x)}{t-x}.
\]
The quotient $\frac{P_u(t)-P_u(x)}{t-x}$ is a polynomial in $t$, $x$
and the coefficients of $P_u$. Hence the assertion follows
by induction on $m$.

For $u$ of length $b-1$, we have $P_u(x_b(ui))=0$ for every
$i\in[n]$. Thus $x_b$ satisfies a monic relation of degree $n$
over $\mathcal A_{b-1}$. Reducing the powers of $x_b$ gives
\[
    \mathcal A_b=\mathcal A_{b-1}[x_b]
    =\sum_{e=0}^{n-1}\mathcal A_{b-1}x_b^e
    =\sum_{u\in[n]^{b-1}}\sum_{e=0}^{n-1}RF_ux_b^e.
\]
For fixed $u$, the keys $H_k(\gamma_k)$ are distinct.
Hence $|S_b(ui)|$ takes each value $0,\ldots,n-1$ exactly
once as $i$ ranges over $[n]$. For $e=|S_b(ui)|$, we have
\[
    G_{ui}=F_ux_b^e+\sum_{r=0}^{e-1}a_r F_ux_b^r,
    \quad a_r\in R.
\]
Induction on $e$ now gives
\[
    \sum_{i=1}^n RG_{ui}=\sum_{e=0}^{n-1}RF_ux_b^e.
\]
Summing over $u$ proves that the $G_w$ span $\mathcal A_b$.
\end{proof}

\begin{lemma}\label{lem:interchange}
Suppose that the words of length $b$ are listed in some order, and
that $(G_w)_{w\in[n]^b}$ is a basis of $\mathcal A_b$ such that
each $G_w$ is homogeneous of degree $\deg\Delta_w$,
$G_w(w)=\Delta_w$, and $G_w(w')=0$ for every word $w'$ listed
before $w$. Let $v$ and $w$ be neighbors in the list, with $v$
first, and suppose that there are $h_1,h_2\in\mathcal A_b$ such
that $h_1(w)-h_1(v)$ and $h_2(w)-h_2(v)$ are coprime in $R$. Then
there is $c\in R$ such that replacing $G_v$ by $G_v-cG_w$ gives a
basis with the same three properties for the list in which $v$
and $w$ are interchanged.
\end{lemma}

\begin{proof}
For $h\in\mathcal A_b$, write
\[
    (h-h(v))G_v=\sum_{u\in[n]^b}c_uG_u,\quad c_u\in R.
\]
The left-hand side vanishes at $v$ and at every word before
$v$. Evaluating successively at these words in the order of
the list gives $c_u\Delta_u=0$ and hence $c_u=0$ for each
of them. Since $w$ immediately follows $v$, evaluation at $w$
gives
\[
    \bigl(h(w)-h(v)\bigr)G_v(w)=c_w\Delta_w.
\]
In particular,
\[
    \Delta_w\mid\bigl(h_i(w)-h_i(v)\bigr)G_v(w)
    \quad(i=1,2).
\]
For each prime power $\pi^e$ dividing $\Delta_w$, at least
one of the two differences is not divisible by $\pi$.
Thus $\pi^e\mid G_v(w)$. Since $R$ is a unique factorization
domain, $\Delta_w\mid G_v(w)$.

Let $c=G_v(w)/\Delta_w\in R$ and $G'_v=G_v-cG_w$. Then
\[
    G'_v(v)=G_v(v)-cG_w(v)=\Delta_v,\quad
    G'_v(w)=G_v(w)-c\Delta_w=0.
\]
Both $G_v$ and $G_w$ vanish at every word before $v$ in the
original list. Thus $G'_v$ and $G_w$ have the required
vanishing properties after the interchange. For every other
word the set of preceding words is unchanged.

If $G_v(w)\ne0$, then $c$ is homogeneous of degree
$\deg\Delta_v-\deg\Delta_w$. Hence $G'_v$ is homogeneous of
degree $\deg\Delta_v$, which also holds when $c=0$.
Finally, since $G_v=G'_v+cG_w$ and all other basis elements
are unchanged, the new family is again an $R$-basis.
\end{proof}

\begin{lemma}\label{lem:word-interpolation}
Let $0\le b\le n$. For every word $v\in[n]^b$ there is a function
$F_v\in\mathcal A_b$, homogeneous of degree $\deg\Delta_v$, such
that
\[
    F_v(v)=\Delta_v
    \quad\text{and}\quad
    F_v(w)=0\ \text{for every word }w\lhd v.
\]
These functions form a basis of $\mathcal A_b$ over $R$.
\end{lemma}

\begin{proof}
We use induction on $b$. For $b=0$ there is only the empty word,
and the constant function $1$ has the required properties. Let
$b\geq1$. By induction and Lemma~\ref{lem:first-basis}, the
functions $G_w$ form a basis with the required properties for the
order $\lhd'$. In this list, interchange adjacent words $v,w$
whenever $v$ precedes $w$ and $w\lhd v$. Each interchange
removes exactly one inversion with respect to $\lhd$ and
leaves the relative order of every other pair unchanged.
Thus the process ends with the words in the order $\lhd$,
and no pair is interchanged twice. In particular, each pair
that we interchange satisfies
\[
    v\lhd' w,\quad w\lhd v.
\]

Write $v=ui$ and $w=u'j$, and let $\gamma=\gamma(u)$ and
$\gamma'=\gamma(u')$. If $\gamma=\gamma'$, the two orders
agree on $v$ and $w$. Indeed, for $i\ne j$ both compare
$H_i(\gamma_i)$ and $H_j(\gamma_j)$, and for $i=j$ both
compare $u$ and $u'$. Hence $\gamma\ne\gamma'$, so
$v\lhd' w$ implies $\gamma\lhd\gamma'$.
If $\gamma+\epsilon_i=\gamma'+\epsilon_j$, then the prefixes
of length $b-1$ determine the order of $v$ and $w$, giving
$v\lhd w$. It follows that
$\gamma\lhd\gamma'$
    and $\gamma'+\epsilon_j\lhd\gamma+\epsilon_i$.

Let $h_1=(\tau-1)(x_1+\cdots+x_{b-1})$ and $h_2=x_b$.
By \eqref{eq:word-values},
\[
    h_1(v)
    =(\tau-1)\sum_{k=1}^n\sum_{c=0}^{\gamma_k-1}\tau^c z_k
      =\sum_{k=1}^n(\tau^{\gamma_k}-1)z_k,\quad
    h_2(v)=\tau^{\gamma_i}z_i.
\]
The same computation for $w$ gives
\[
    h_1(w)-h_1(v)
=\sum_{k=1}^n(\tau^{\gamma'_k}-\tau^{\gamma_k})z_k
      =\lambda_1,\quad
    h_2(w)-h_2(v)
    =\tau^{\gamma'_j}z_j-\tau^{\gamma_i}z_i=\lambda_2.
\]
These forms are coprime by Lemma~\ref{lem:append}.
We may therefore apply Lemma~\ref{lem:interchange} at each
interchange. The resulting basis $(F_w)_{w\in[n]^b}$ has
the required properties.
\end{proof}

\subsection{The word of a filling}
\label{subsec:segments}

Number the cells of the smallest rectangle containing $\mu$ in
reading order, including the cells outside $\mu$, and let $h_j$ be
the number of the cell of $u_j$. Since the rectangle has width
$L=\mu_1$, we have $h_1<\cdots<h_n$ and
\begin{equation}\label{eq:rectangle}
    h_{r_i}=h_i+L\quad(i\le n-\mu_1),
    \quad
    h_i+L>h_n\quad(r_i=n+1).
\end{equation}
In particular, $r_i<r_j$ whenever $1\le i<j\le n-\mu_1$.

\begin{definition}\label{def:segments}
Let $T\in\Omega$ and $D=D(T)$. Cut each column of $\mu$ just below
the boxes $u_i$ with $i\in D$. The resulting vertical pieces are
the \emph{segments} of $T$. For a box $u_j$, let $s(j)$ be the
index of the top box of its segment. The \emph{word} of $T$ is
\[
    v(T)=s\bigl(p_1(T)\bigr)\,s\bigl(p_2(T)\bigr)\cdots
    s\bigl(p_n(T)\bigr),
\]
so its $a$-th letter is the index of the top box of the segment
containing the entry $a$. For this word we use the keys of
Definition~\ref{def:word-keys} with
\[
    y_k=\begin{cases}
        h_k, & \text{if $u_k$ is the top box of a segment},\\
        h_n+2L, & \text{otherwise}.
    \end{cases}
\]
\end{definition}

Two neighboring boxes of a segment are $u_i$ and $u_{r_i}$ with
$i\notin D$, so $T_i<T_{r_i}$. Thus the entries of $T$ increase
down each segment. The labels $B$ increase by $1$ at each step
down a column. Let $\psi\colon R\to\Bbbk$ be the homomorphism of
$\Bbbk$-algebras with
\begin{equation}\label{eq:specialization}
    \psi(z_k)=\tau^{B(u_k)}\quad(1\le k\le n).
\end{equation}
Suppose that $u_j$ lies $c$ boxes below the top box $u_s$ of its
segment, and let $a=T_j$. Then the letter $v(T)_a$ is the
$(c+1)$-st occurrence of $s$. By \eqref{eq:rectangle}, its key is
\[
    H_s(c)=(h_s+cL,\,s)=(h_j,\,s),
\]
and $\psi$ sends its value $\tau^cz_s$ to
$\tau^{B(u_s)+c}=\tau^{B(u_j)}$. As $u_j=u_{p_a(T)}$, this shows
that
\begin{equation}\label{eq:values-specialize}
    \psi\bigl(x_a(v(T))\bigr)=x_a(T)\quad(a\in[n]).
\end{equation}

\begin{example}\label{ex:segments}
Let $\mu=(2,2)$ and $T=3124$. Then $D(T)=\{1\}$ and $d(T)=3$.
Cutting below $u_1$ gives the segments $\{u_1\}$, $\{u_2,u_4\}$
and $\{u_3\}$, with top boxes $u_1$, $u_2$ and $u_3$. The entries
$1,2,3,4$ lie in $u_2,u_3,u_1,u_4$, so $v(T)=2312$. Here $L=2$,
$(h_1,\ldots,h_4)=(1,2,3,4)$ and $y=(1,2,3,8)$. The four letters
of $v(T)$ have the keys $(2,2)$, $(3,3)$, $(1,1)$ and $(4,2)$.
\end{example}

\begin{lemma}\label{lem:word-degree}
Let $T\in\Omega$ and $v=v(T)$. Then $\deg\Delta_v=d(T)$ and
$\psi(\Delta_v)\neq0$.
\end{lemma}

\begin{proof}
Let $D=D(T)$. Fix a box $u_j$, let $a=T_j$, and let $\gamma$
be the content of $v_1\cdots v_{a-1}$. The key of $v_a$ is
$(h_j,s(j))$. We shall show that
\[
    |S_a(v)|
    =\#\{i:i<j<r_i,\ T_i>T_j\}+\#\{i\in D:r_i\le j\}.
\]

If $u_k$ is not the top box of a segment, then
$y_k=h_n+2L>h_j$, so $k\notin S_a(v)$. Consider a segment
$\sigma$ other than the one containing $u_j$, and let $u_k$
be its top box. Since the entries increase down $\sigma$,
the first $\gamma_k$ boxes of $\sigma$ are precisely those
with entries less than $a$. The next key of $k$ is
\[
    H_k(\gamma_k)=(h_k+\gamma_k L,k).
\]
If every box of $\sigma$ follows $u_j$, then $h_k>h_j$ and
$k\notin S_a(v)$. Otherwise, let $u_e$ be the last box of
$\sigma$ preceding $u_j$.

\begin{enumerate}[(1),leftmargin=*,itemsep=2pt]
    \item Suppose $r_e>j$. Since $u_e$ lies $(h_e-h_k)/L$
    boxes below $u_k$, we have
    \[
    \begin{alignedat}{2}
        T_e>a&\ \Longrightarrow\
        h_k+\gamma_k L\le h_e<h_j,\\
        T_e<a&\ \Longrightarrow\
        h_k+\gamma_k L\ge h_e+L>h_j
        &&\quad\text{(by \eqref{eq:rectangle})}.
    \end{alignedat}
    \]
    Thus $k\in S_a(v)$ if and only if $T_e>T_j$.

    \item Suppose $r_e<j$. Then $u_{r_e}$ precedes $u_j$
    and does not belong to $\sigma$, by the choice of $e$.
    Thus $u_e$ is the bottom box of $\sigma$ and $e\in D$.
    Since $\gamma_k\le|\sigma|$, we have
    \[
        h_k+\gamma_k L\le h_k+|\sigma|L
        =h_e+L=h_{r_e}<h_j.
    \]
    Hence $k\in S_a(v)$.

    \item Suppose $r_e=j$. The boxes $u_e$ and $u_j$ belong
    to different segments, so $e\in D$ and $T_e>T_j=a$.
    Hence $h_k+\gamma_k L\le h_e<h_j$ and $k\in S_a(v)$.
\end{enumerate}

Conversely, if $i<j<r_i$, the box immediately below $u_i$,
if it exists, follows $u_j$. Thus $u_i$ is the last box of
its segment preceding $u_j$, and $u_j$ lies in a different
column. If $i\in D$ and $r_i\le j$, then $u_i$ is the bottom
box of its segment and all its boxes precede $u_j$.
In both cases the segment is determined by $u_i$, and its
last box before $u_j$ recovers $i$. This proves the asserted
formula for $|S_a(v)|$.

Since $T_1,\ldots,T_n$ are distinct, summing over $j$ gives
\[
\begin{alignedat}{2}
    \deg\Delta_v
    &=\sum_{j=1}^n|S_{T_j}(v)|
       &&\quad\text{(by \eqref{eq:word-diagonal})}\\
    &=\sum_{i=1}^n\#\{j:i<j<r_i,\ T_i>T_j\}
       +\sum_{i\in D}(n+1-r_i)\\
    &=d(T)
       &&\quad\text{(by \eqref{eq:budget})}.
\end{alignedat}
\]

It remains to show that $\psi(\Delta_v)\ne0$. Let $a=T_j$
and $k\in S_a(v)$. By the three cases above,
$h_k+\gamma_k L<h_j$. If $\gamma_k<|\sigma|$, let $u_q$
be the box of $\sigma$ lying $\gamma_k$ boxes below $u_k$.
If $\gamma_k=|\sigma|$, the same position lies immediately
below $\sigma$. In this case the bottom box of $\sigma$
cannot lie in the bottom row of $\mu$, by \eqref{eq:rectangle}.
Thus in either case there is a box $u_q$ of $\mu$ with
\[
    h_q=h_k+\gamma_k L<h_j,\quad
    B(u_q)=B(u_k)+\gamma_k.
\]
It follows that
\[
\begin{alignedat}{2}
    \psi\bigl(x_a(v)-\tau^{\gamma_k}z_k\bigr)
    &=\tau^{B(u_j)}-\tau^{B(u_k)+\gamma_k}
       &&\quad\text{(by \eqref{eq:values-specialize} and
       \eqref{eq:specialization})}\\
    &=\tau^{B(u_j)}-\tau^{B(u_q)}\ne0
       &&\quad\text{(by Lemma~\ref{lem:field})},
\end{alignedat}
\]
since $q<j$ and the labels $B(u)$ are distinct integers in
$[n+\mu_1-1]$, with $n+\mu_1-1<M$.
Thus every factor in \eqref{eq:word-diagonal} has nonzero
image under $\psi$.
\end{proof}

\begin{lemma}\label{lem:earlier-words}
Let $T,T'\in\Omega$ with $T'$ preceding $T$, and let $v=v(T)$.
There is a word $v'\in[n]^n$ with $v'\lhd v$ and
$\psi(x_a(v'))=x_a(T')$ for every $a\in[n]$.
The word $v'$ may be chosen as follows.
\begin{enumerate}[(1),leftmargin=*,itemsep=2pt,beginpenalty=10000]
    \item If $D(T')=D(T)$, take $v'=v(T')$.
    \item If $D(T')<D(T)$, let $i=\min(D(T)\triangle D(T'))$ and $p=r_i$.
    With $s(q)$ as in Definition~\ref{def:segments} for $T$, take
    \begin{equation}\label{eq:earlier-word-construction}
            v'_{T'_q}=\ell_q,\quad
            \ell_q=
            \begin{cases}
                s(q),&q<p,\\
                s(i),&q=p,\\
                q,&q>p.
            \end{cases}
    \end{equation}
\end{enumerate}
\end{lemma}

\begin{proof}
Let $D=D(T)$. Throughout the proof we use the integers $y_k$
of Definition~\ref{def:segments} for $T$ to order both words.

\textup{(1)} Suppose $D(T')=D$. Then $T'$ and $T$ have the
same segments. By \eqref{eq:values-specialize},
$\psi(x_a(v'))=x_a(T')$ for every $a\in[n]$.
For $0\le b\le n$, the key sets of the two prefixes of
length $b$ are
\[
    K(\gamma(v_1\cdots v_b))
    =\{(h_q,s(q)):T_q\le b\},\quad
    K(\gamma(v'_1\cdots v'_b))
    =\{(h_q,s(q)):T'_q\le b\}.
\]

Let $a$ be the largest entry with $p_a(T)\ne p_a(T')$.
Since $T'$ precedes $T$, Definition~\ref{def:filling-order}
gives $p_a(T')>p_a(T)$. All entries larger than $a$ occupy
the same boxes in the two fillings, so the key sets agree
for $b\ge a$. For $b=a-1$, the key of $u_{p_a(T)}$ belongs
only to the second set, and the key of $u_{p_a(T')}$ only
to the first. These are the only two keys in the symmetric
difference. As $h_{p_a(T)}<h_{p_a(T')}$, the smaller key
belongs to the second set. Hence $v'\lhd v$ by
Definition~\ref{def:word-keys}.

\textup{(2)} Suppose $D(T')<D$. Let $i$ be the least element
of $D\triangle D(T')$ and let $p=r_i$. By
Definition~\ref{def:tableau-D}, $i\in D$ and $i\notin D(T')$.
Thus $u_i$ is the bottom box of its segment in $T$, and $u_p$
is the top box of the next segment in the same column. In
particular, $s(p)=p$ and $T'_i<T'_p$.

Let $v'$ be given by \eqref{eq:earlier-word-construction}.
For each letter $k$ occurring in $v'$, the boxes with
$\ell_q=k$ are consecutive in one column, starting at $u_k$.
Indeed, for $k>p$ the only such box is $u_k$, and $p$ does
not occur in $v'$. For $k<p$ we take the boxes of the segment
starting at $u_k$ whose indices are less than $p$. For
$k=s(i)$ we also include $u_p$, just below $u_i$.

We claim that the entries of $T'$ increase down each of these
sequences of boxes. For $u_i,u_p$ this follows from $T'_i<T'_p$.
Any other two consecutive boxes are $u_m,u_{r_m}$ with
$m\notin D$ and $r_m<p=r_i$. By \eqref{eq:rectangle}, $m<i$.
Since $i=\min(D\triangle D(T'))$, we also have $m\notin D(T')$,
so $T'_m<T'_{r_m}$.

If $u_q$ lies $c$ boxes below $u_{\ell_q}$, the letter
$v'_{T'_q}$ is therefore the $(c+1)$-st occurrence of $\ell_q$.
Hence
\[
\begin{alignedat}{2}
    \psi(x_{T'_q}(v'))
    &=\psi(\tau^c z_{\ell_q})
       &&\quad\text{(by \eqref{eq:word-values})}\\
    &=\tau^{B(u_{\ell_q})+c}=\tau^{B(u_q)}
       &&\quad\text{(by \eqref{eq:specialization})}\\
    &=x_{T'_q}(T')
       &&\quad\text{(by \eqref{eq:filling-coordinates})}.
\end{alignedat}
\]

It remains to compare the key sets of $v$ and $v'$. The key
of $v_{T_q}$ is $(h_q,s(q))$. By the construction of $v'$
and \eqref{eq:rectangle}, the key of $v'_{T'_q}$ is
\[
    \begin{cases}
        (h_q,s(q)),&q<p,\\
        (h_p,s(i)),&q=p,\\
        (y_q,q),&q>p.
    \end{cases}
\]
For $q>p$ we have $y_q\ge h_q>h_p$. Thus the two key sets
agree on all pairs with first coordinate less than $h_p$.
At $q=p$ we have
\[
    (h_p,s(i))<(h_p,p)=(h_p,s(p)),
\]
since $s(i)\le i<p$. The least element of
$K(\gamma(v'))\triangle K(\gamma(v))$ therefore belongs to
$K(\gamma(v'))$. Hence $\gamma(v')\lhd\gamma(v)$ and
$v'\lhd v$.
\end{proof}

\begin{proof}[Proof of Proposition~\ref{prop:separating}]
Fix $T\in\Omega$ and let $v=v(T)$. Apply
Lemma~\ref{lem:word-interpolation} with $b=n$ and the integers
$y_k$ of Definition~\ref{def:segments}. Choose a homogeneous
polynomial $G\in R[x_1,\ldots,x_n]$ of degree $\deg\Delta_v$
such that
\[
    F_v(w)=G(x_1(w),\ldots,x_n(w))\quad(w\in[n]^n).
\]
Let $f_T$ be obtained by applying $\psi$ to the coefficients
of $G$. Since specialization cannot increase the degree in
$x_1,\ldots,x_n$, Lemma~\ref{lem:word-degree} gives
$\deg f_T\le\deg G=\deg\Delta_v=d(T)$.
Moreover,
\[
\begin{alignedat}{2}
    f_T(\mathbf x(T))
    &=\psi(F_v(v))
       &&\quad\text{(by \eqref{eq:values-specialize})}\\
    &=\psi(\Delta_v)
       &&\quad\text{(by Lemma~\ref{lem:word-interpolation})}\\
    &\ne0
       &&\quad\text{(by Lemma~\ref{lem:word-degree})}.
\end{alignedat}
\]
For $T'$ preceding $T$, Lemma~\ref{lem:earlier-words} gives
a word $v'\lhd v$ with $\psi(x_a(v'))=x_a(T')$ for every $a$.
Thus
\[
    f_T(\mathbf x(T'))=\psi(F_v(v'))=0
    \quad\text{(by Lemma~\ref{lem:word-interpolation})}. 
\]
\end{proof}

\begin{example}\label{ex:segments-continued}
We continue Example~\ref{ex:segments}. For $v=2312$ we have
$S_1(v)=S_2(v)=S_4(v)=\{1\}$ and $S_3(v)=\emptyset$. Before the
last letter, $1$ and $2$ have each occurred once, with next keys
$(3,1)$ and $(4,2)$. Thus
\[
    \Delta_v=(z_2-z_1)(z_3-z_1)(\tau z_2-\tau z_1),
\]
and $\deg\Delta_v=3=d(T)$. With
$(B(u_1),\ldots,B(u_4))=(4,1,5,2)$, we obtain
\[
    \psi(\Delta_v)
    =(\tau-\tau^4)(\tau^5-\tau^4)(\tau^2-\tau^5)\neq0.
\]
The filling $T'=1423$ has $D(T')=\{2\}<\{1\}$, so it precedes $T$.
Here $i=\min(D(T)\triangle D(T'))=1$, $s(i)=1$ and $p=r_i=3$.
By \eqref{eq:earlier-word-construction}, the boxes $u_1,\ldots,u_4$
receive the letters $1,2,1,4$. This gives $v'=1142$. The least element of
$K(\gamma(v'))\triangle K(\gamma(v))$ is $(3,1)$, which
belongs to $K(\gamma(v'))$. Hence $v'\lhd v$.
Finally,
\[
    \psi\bigl(z_1,\tau z_1,z_4,z_2\bigr)
    =(\tau^4,\tau^5,\tau^2,\tau)
    =\mathbf x(T').
\]
\end{example}

\section*{AI disclosure}

These results emerged from a collaboration between the authors
and various versions of ChatGPT (GPT-5.6 Sol, GPT-6 Astra,
GPT-6.2 Astra, and GPT-6.3 Astra) that began in July 2026,
with both the authors and the AI contributing key ideas.
The authors have read, understood, and rewritten all the
arguments and take full responsibility for this work.
We plan to further improve the exposition of the proofs,
especially in the appendix, and to post an updated version
in the near future.

\providecommand{\bysame}
{\leavevmode\hbox to3em{\hrulefill}\thinspace}

\end{document}